%% file: local-robustness-metric.tex
\documentclass[11pt]{article}

\usepackage[utf8]{inputenc}

\usepackage{macros}

\usepackage{mathrsfs}
\usepackage[numbers]{natbib}
\usemedgeometry
\bluehyperref

\newcommand{\loss}{\ell}
\newcommand{\poploss}{L}

\newcommand{\prn}[1]{\left(#1\right)}

\begin{document}

\begin{center}
  \LARGE{\textsc{Population Robustness and Uncertainty Quantification under Local Tilts}} \\
  \vspace{.5cm}

  \large{Chen Cheng$^1$ ~~~~ Dmitriy Drusvyatskiy$^2$
    ~~~~ John Duchi$^{3,4}$ ~~~~ Rohith Kuditipudi$^5$} \\
  \vspace{.25cm}
  \large{$^1$Department of Statistics, University of Illinois Urbana-Champaign \\
    $^2$Halıcıoğlu Data Science Institute, University of California San Diego \\
    Departments of $^3$Statistics, $^4$Electrical Engineering,
    and $^5$Computer Science \\
    Stanford University}
  \\
  \vspace{.2cm}
  \large{December 2026}
\end{center}

\input{abstract}

\input{introduction}
\input{preliminaries}

\input{population-perturbations}
\input{estimation-consistency}
\input{inference}
\input{examples}
\input{experiments}
\input{discussion}

\subsection*{Acknowledgments}

D.\ Drusvyatskiy was supported by NSF DMS-2306322, NSF DMS-2023166, and AFOSR
FA9550-24-1-0092 awards. C.\ Cheng was partially supported by the William
R.\ Hewlett Stanford Graduate Fellowship.

\subsection*{Statement of AI use}
The authors completed main parts of the manuscript in 2025. In the final revision
rounds, we used generative AI to audit and polish the paper, and improve
numerical experiments.

\input{local-robustness-metric.bbl}
\newpage
\appendix
\input{GC-Donsker}
\input{proof-population-perturbations}
\input{proof-estimation}
\input{proof-inference}
\input{proof-examples}

\end{document}

%% file: abstract.tex
\begin{abstract}
	We study robustness and stability in statistical estimation that deviates from conventional sampling error due to outliers, missing data or adversarial corruption of the samples. Previous works primarily study the consequences of removing portions of the samples, while we focus on robustness quantification in statistical inferential questions when there is a potential \textit{population tilt}. We provide generic approaches to identify consequences of the tilts, estimate the most influential tilt direction, infer problem-specific parameters and build confidence sets for them.

	Our methodology amounts to studying local tilts through the influence functional, which---unlike usual influence functions that measure the variation in the parameter due to removal of a sample---maps arbitrary distributional tilts to parameter shifts. Existing approaches often provide conservative worst-case guarantees and fall short of providing inferential power to population-level stability. We address these two limitations in the local sense---that is, when the distribution shift is infinitesimal. Our way of quantifying robustness provides consistency and inferential guarantees, with applications to hypothesis testing and generating confidence sets. We apply this framework to both simulated data and real-world datasets to evaluate the impact of distribution shifts with uncertainty quantification.
\end{abstract}

%% file: introduction.tex
\section{Introduction}

\newcommand{\normalcone}{\mc{N}}

While the difference between a sample and its population is a central concern
of statistics, uncertainty in inference can arise in other ways.
Datasets, for example, may differ idiosyncratically from their populations,
with certain sub-populations over-represented, or decisions may be sensitive
to small shifts in the underlying groups in a study.
This motivates a focus on
``stability'' in statistical questions, where we seek estimates
that reflect uncertainty beyond sampling~\cite{Yu13}.
For example, we might
ask for the conclusions of an fMRI study to hold beyond the lab conducting
the research, since replication efforts can frequently
fail~\cite{Ioannidis05, KraftZeIo09, Yu13}.
More broadly, we wish to have confidence in our discoveries beyond the
sampling error-focused uncertainty measures---$p$-values and confidence sets
based on likelihood estimators---that are central to statistics.

Taking this renewed focus on stability as inspiration, we
develop a family of influence measures that directly evaluate the effects of
changing samples and populations.
Our focus is to quantify population-level robustness of a statistical
problem, building a methodology via perturbation analysis through population
\textit{tilts}.
For an integrable direction $h$ and a shift size $t$, we tilt the
population $P$ by reweighting with $1+t h$. After normalization, the
tilted population $P_{th}$ satisfies
\[
  dP_{th}(z) = \frac{1+t h(z)}{1+tPh}\,dP(z),
\]
where $Ph = \E_P[h(Z)]$. The tilts satisfy $1+t h \ge 0$ and $1+tPh > 0$.
These tilts model distribution shifts, allowing us to make three main
contributions:
\begin{enumerate}[1.]
\item \emph{Population robustness.} We give a notion of population-level sensitivity for an estimator by local tilts, or small distribution shifts.
\item \emph{Extremal tilts.} We consider estimating the most influential tilt among a given tilt family, and provide consistency guarantees.
\item \emph{Uncertainty quantification.} We consider statistical inference for our estimates and use the bootstrap to quantify uncertainty across tilt directions.
\end{enumerate}

By treating distribution shifts locally, we can express any differentiable
change in density relative to $P$ to first order as a linear tilt of the form above.
For an estimand $\theta$ of interest, our main object of study is the map
that assigns to each tilt direction the perturbation of $\theta$ along the tilt.
We call this map the \emph{influence functional} and
define it formally in Eq.~\eqref{eqn:limiting-derivative} later. This formulation
builds on classical robustness theory~\cite{HampelRoRoSt86, HuberRo09}
and perturbation analysis~\cite{BonnansSh00}. We estimate this
functional and quantify the sampling uncertainty in our estimates.

\subsection{A glimpse of our approach}

\newcommand{\mse}{_{\textup{mse}}}

Our main idea is relatively simple to describe: for a population
distribution $P$ and a parameter
\begin{equation*}
  \theta = \theta(P)
\end{equation*}
of this population, we wish to estimate the effect of distribution shifts of
the population $P$ on the parameter.
Specifically, we study the
sensitivity of $\theta(h) = \theta(P_h)$ to such shifts.
By allowing $h$ to vary across different sub-populations of interest, we can
more carefully investigate the robustness of parameter estimates beyond
sampling error.

To motivate our approaches, consider an example of a randomized controlled
trial:
\begin{example}[Treatment effect estimation]
  \label{example:rct}
  Consider a randomized controlled trial (RCT), with
  data triples $(x, y, w) \in \R^d \times \R \times \{0, 1\}$, where
  $x$ consists of covariates, $y$ a response of interest, and $w = 1$
  indicating treatment and $w = 0$ control.
  In an RCT, a common objective~\cite{ImbensRu15} is to estimate the average
  treatment effect $\tau\opt \defeq \E[Y \mid W = 1] - \E[Y \mid W = 0]$,
  assuming $W$ is fully randomized.
  Classical results~\cite{ImbensRu15} show that the regression estimates
  \begin{equation*}
    (\beta\mse, \tau\mse, \alpha\mse)
    \defeq \argmin_{\beta,\tau, \alpha} \E\left[(Y - X^\top \beta - W \tau
      - \alpha)^2 \right]
  \end{equation*}
  are consistent, in that $\tau\mse = \tau\opt$,
  and the empirical versions of these estimators are consistent.
  Under a covariate tilt $h$,
  we may wish to estimate
  $\tau\opt(h) \defeq \E_{P_h}[Y \mid W = 1] - \E_{P_h}[Y \mid W = 0]$,
  where $h$ increases weights on a sub-population of
  interest, say, individuals over 50, to identify groups where treatment
  effects differ.
  In this case, if feature $x_j$ corresponds to the age
  of a study participant, the choice $h(x) = \indic{x_j > 50}$ corresponds
  to this upweighting.

  We will study local versions of this tilting, defining
  \begin{equation*}
    \dot{\tau}[h] \defeq \lim_{t \downarrow 0}
    \frac{\tau\opt(t h) - \tau\opt(0)}{t}
  \end{equation*}
  Using the empirical process notation $P_n Z \defeq \frac{1}{n} \sum_{i = 1}^n
  Z_i$
  and letting $(\beta_n, \tau_n, \alpha_n) = \argmin
  P_n(Y - X^\top \beta - W \tau - \alpha)^2$,
  our main results will show that empirical versions of these tilts
  enjoy a number of consistency guarantees.

  In particular, we can calculate the empirical influence functional $\dot{\tau}_n[h]$
  using the explicit formula in Eq.~\eqref{eqn:rct-empirical-influence},
  which we derive when we revisit this example.
  We will show that $\dot{\tau}_n[h]$ is consistent for
  $\dot{\tau}[h]$, uniformly in $h$, and we can identify
  the most perturbing tilts $h \in \argmax_{h \in \mc{H}} \dot{\tau}[h]$.
  For the age group above, we can test $H_0:\dot{\tau}[h]=0$.
  This asks whether upweighting participants over 50 changes the average
  treatment effect to first order.
\end{example}

\begin{figure}[htb]
  \centering
  \includegraphics[width=\linewidth]{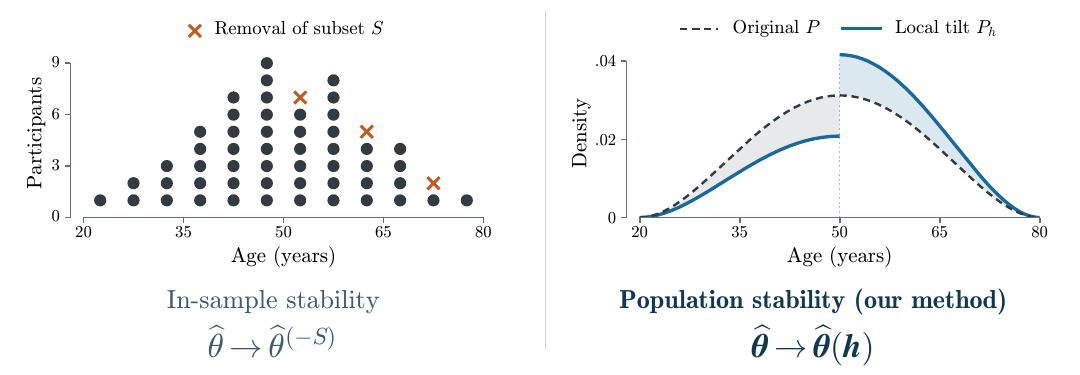}
  \renewcommand{\figurename}{Fig}
  \caption{An illustration of the classical influence function analysis of in-sample stability vs.\ our
    local-tilt analysis of population stability.}
  \label{fig:case-deletion-and-local-tilts}
\end{figure}

Abstracting away particulars, we develop a calculus of such tilts.
Our calculus reposes on classical influence functions~\cite{Huber81,
  HampelRoRoSt86, HuberRo09} and sensitivity measures in
optimization~\cite{BonnansSh00, DontchevRo14}.
For a class $\mc{H}$ of shifts of interest, we will study both
$[\theta(h)]_{h \in \mc{H}}$ and, letting $t > 0$, the local behavior of
$\theta(th) = \theta(P_{th})$, usually via the limits
\begin{equation}
  \label{eqn:limiting-derivative}
  \nabla \theta_0[h] \defeq \lim_{t \downarrow 0}
  \frac{\theta(th) - \theta(0)}{t},
\end{equation}
assuming they exist
(we will provide conditions for the existence of these
limits~\eqref{eqn:limiting-derivative}).
Section~\ref{sec:inference} develops tests and confidence sets for
functions of $(\nabla\theta_0[h])_{h\in\mc{H}}$.

We organize the rest of our paper as follows.
\begin{enumerate}[1.]
\item In Section~\ref{sec:population}, we study the population-level behavior of
$\{(\theta(th) - \theta(0)) / t\}_{h \in \mc{H}}$.
The influence functional $\nabla \theta_0$ characterizes this behavior and
gives us a notion of population robustness.
\item We then continue our discussion for estimation of $\nabla
\theta_0$ and the test statistic $\varphi$ given a finite sample of data in
Section~\ref{sec:estimation}, providing consistency guarantees.
\item Next, we study
inferential problems under this setup, addressing hypothesis testing and
constructing confidence sets for $\varphi$ in Section~\ref{sec:inference}.
\end{enumerate}
Finally, we put our methods to the test in numerical experiments
(Section~\ref{sec:experiments}). Our findings corroborate both our theory and our methodology.

\subsection{Related work}

Conventional approaches to robustness typically provide worst-case
guarantees under sample perturbations; our shift-focused approaches, as we
shall see, provide something different.
Huber's robust statistics~\cite{Huber81} investigate taking a true
population $P$ and perturbing it via a mixture $(1 - t) P + t Q$ with an
alternative distribution $Q$, then asking for estimands that are worst-case
optimal (e.g., over all $Q$), or which do not suffer catastrophic breakdown
at finite $t > 0$.
By connecting with the asymptotic theory of M-estimation, researchers
developed \emph{influence functions}~\cite{HuberRo09, HampelRoRoSt86,
  VanDerVaart98}, which provide an asymptotically linear
approximation to a statistic $\theta(P)$ of interest around the population
$P$.
The \emph{influence} $\dot{\theta}(z)$ of $z$ for the population $P$
satisfies $\theta(P + t (Q - P)) = \theta(P) + t (\E_Q[\dot{\theta}(Z)] -
\E_P[\dot{\theta}(Z)]) + o(t)$ for ``appropriate'' distributions $Q$ (see,
e.g., \cite[Ch.~25]{VanDerVaart98}), and one takes $\E_P[\dot{\theta}(Z)] =
0$ with no loss of generality.
When $Q$ is a point mass $\delta_z$, then these provide something like the
effect of replacing a single observation, in that typically $\theta(P_n +
\frac{1}{n} (\delta_z - P_n)) \approx \theta(P_n) + \frac{1}{n}
\dot{\theta}(z)$.

In modern machine learning, this has led to a line of work on estimating the
effects of individual data points and leveraging them, for example, for
explaining predictions or identifying important data points~\cite{KohLi17,
  IlyasPaEnLeMa22, ParkGeIlLeMa23}.
Particularly motivating for us is the work of
\citeauthor*{GiordanoMeBr26a}~\citep{GiordanoMeBr26a,GiordanoMeBr26b}, who
ask when removing a few worst-case data points can substantially change a
study's conclusions.
\citeauthor{GiordanoMeBr26a} ask whether one can change the sign of an
estimated effect by removing a small fraction of the dataset, and use the
classical influence function to identify the worst observations to remove by
choosing those with the largest influence on the parameter of interest.
Assuming temporarily that an estimator $\theta(P_n)$ of $\theta(P) \in \R$
is positive and indexing the sample $Z_1, \ldots,
Z_n$ by the order statistics $\dot{\theta}(Z_{(1)}) \ge
\dot{\theta}(Z_{(2)}) \ge \dots \ge \dot{\theta}(Z_{(n)})$, for a downward perturbation their definition gives the
\emph{approximate maximum influence perturbation (AMIP)}
\begin{equation*}
  \what{\Delta}_\alpha(P_n) \defeq
  -\frac{1}{n} \sum_{i=1}^{\lfloor\alpha n\rfloor} \dot{\theta}(Z_{(i)})
  \cdot \indic{\dot{\theta}(Z_{(i)}) > 0},
\end{equation*}
which (approximately) most shrinks $\theta(P_n)$.
They then term an estimator non-robust at a given level $\alpha$ if
$\theta(P_n) + \what{\Delta}_\alpha(P_n) \le 0$, when $\theta(P_n) > 0$
(adjusting signs as necessary).
Their approach is satisfying in that strongly significant effects remain
significant, and they provide some asymptotic analysis of this effect.

We ask instead to \emph{identify} the types of perturbations that most
corrupt an estimator of interest, i.e., in what
ways it may be robust, and investigate whether the
perturbations that modify an estimand can be consistently estimated.
This allows us to perform inference on the various types of perturbations we
might consider; in contrast, the approach~\cite{GiordanoMeBr26a} of removing
all the \emph{most extreme} examples from a study may be unfairly
pessimistic, and as \citet[\S~4(b)(v)]{GiordanoMeBr26b} note, ``statistical
non-significance is always... non-robust'' for their metric.
As a fairly contrived example, imagine one observes data $(X_i, Y_i) \simiid
P$ where marginally $Y_i \simiid \normal(\theta, 1)$, and wishes to estimate
$\E[Y]$.
Letting $Y_{(1,n)} \ge Y_{(2,n)} \ge \dots \ge Y_{(n,n)}$ be the order statistics
of a sample of size $n$, one has
$Y_{(\lceil\alpha n\rceil,n)} - \theta - \Phi^{-1}(1-\alpha) = O_P(1/\sqrt{n})$
and $Y_{(k,n)} - \theta - \sqrt{2 \log \frac{n}{k}} \cas 0$ for $k = o(n)$.
Thus, no matter the true mean $\theta$ of $Y$, if $0<|\theta| <
\phi(\Phi^{-1}(\alpha))/(1-\alpha)$, where $\phi=\Phi'$,
it is trivial to modify the sign of the estimate
$\theta(P_n) = \frac{1}{n} \sum_{i = 1}^n Y_i$ with probability tending to one by deleting at most an $\alpha$ fraction of the sample, though it is a perfectly
reasonable estimate of the mean.
(The median suffers a related fate.)
On the other hand, if $\mc{H}$ is a class of functions $h : \mc{X} \to \{0,
1\}$ with finite VC-dimension, then the process $W_n(h) \defeq \frac{1}{n}
\sum_{i = 1}^n h(X_i) Y_i$ indexed by $h$ is asymptotically Gaussian and can
even be bootstrapped~\cite{VanDerVaartWe96}.
Then because
\begin{equation*}
  \sqrt{n} (W_n(h) - \E[h(X) Y])_{h \in \mc{H}} \cd \mathbb{G}
\end{equation*}
for a Gaussian process $\mathbb{G}$ with covariance kernel $K(g, h) = \cov(Y
g(X), Y h(X))$, whenever $\sup_{h \in \mc{H}} W_n(h) \gg
\frac{1}{\sqrt{n}}$, we are confident there exists a population $\{x \mid
h(x) = 1\} \subset \mc{X}$ for which the mean $\E[Y \mid h(X) = 1] > 0$, and
on the other hand, we may also validly test whether $\E[Y \mid h(X) = 1] =
0$ for each $h \in \mc{H}$.
More evocatively, in the latter case, we can really say that we have
discovered something: either that we have identified a population that
meaningfully changes $\E[Y]$, or that (with high probability) no such
population exists in those populations that $\mc{H}$ identifies.

Our work also draws inspiration from perturbation and stability theory in
optimization~\cite{BonnansSh00}.
Particularly relevant is \emph{tilt-stability}, which investigates
the behavior of tilted solutions $\argmin_\theta \{f(\theta) - \<v, \theta\>\}$
to optimization problems~\cite{PoliquinRo98, DrusvyatskiyLe13},
and we adapt the techniques and ideas there to (effectively)
infinite dimensional tilts of sub-populations.
Areces, Duchi, and Sommers use randomized proximal steps to
find an approximately stationary point of a fixed convex population
risk~\citep{ArecesDuSo26a}. In subsequent work, they add a random linear
term to the regularized empirical risk and bound the population stationarity
residual of its minimizer~\citep{ArecesDuSo26b}.
In another related vein, distributionally robust optimization
(DRO)~\cite{DelageYe10, GohSi10, Ben-TalDeDeMeRe13, BertsimasGuKa18,
  Shapiro17, VanParysMoKu21, MohajerinEsfahaniKu18, DuchiNa21} considers ambiguity
sets of distributions around either an observed sample or some base
population distribution, minimizing objectives of the form $\sup_{P \in
  \mc{P}} \E_P[\loss_\theta(Z)]$, where $\mc{P}$ is the ambiguity set.
This line of work focuses either on guaranteeing that the
true distribution $P$ generating data $Z$ belongs to $\mc{P}$ with a
prescribed probability, allowing a certificate of optimization
performance~\cite{Ben-TalElNe09}, or
providing worst-case guarantees over a set $\mc{P}$ around
the population.
We give an alternative perspective to DRO, where instead of the
worst-case perspective natural there, we investigate the
consequences of different potential data shifts.

\subsection{Notation}

We
let $B_r^p(x) \defeq \{y \mid \norm{y - x}_p \le r\}$ denote the
$\ell_p$-ball of radius $r$ around $x$,
using the shorthand $B_r(x) \defeq B_r^2(x)$
for $\ell_2$ balls.
For vectors $x, y$, we write $x \leq y$ if $x_i
\leq y_i$ for each $i$.
For matrices $A, B$, we write $A \preceq B$ if $B - A$ is positive
semidefinite.
By $a_n \lesssim b_n$, we mean there exists a
numerical constant $C$ such that $|a_n| \leq Cb_n$ for all sufficiently
large $n$; for real-valued functions $f$ and $g$ on $x \in \R_{\geq 0}$,
we similarly write $f(x) \lesssim g(x)$ to mean that
$|f(x)| \le C g(x)$ for large enough $x$.
We use $\normalcone_{\Theta}(\theta_0)$ to denote the usual
normal cone to $\Theta$ at the point $\theta_0$,
\begin{equation*}
  \normalcone_\Theta(\theta) = \left\{v \mid
  \limsup_{u \to \theta, u \in \Theta}
  \frac{\<v, u - \theta\>}{\norm{u - \theta}} \le 0 \right\}
\end{equation*}
in the sense of variational analysis (cf.~\cite{RockafellarWe98}
or~\cite[Sec.~4.3]{DontchevRo14}).

For a sample space $\mc{Z}$ and $z \in \mc{Z}$, we use the standard
empirical process notation $Pf = \int f(z) dP(z)$ and that for a sample $Z_1,
\ldots, Z_n$ and associated empirical distribution $P_n$, we write $P_n f =
\frac{1}{n} \sum_{i = 1}^n f(Z_i)$.
We let $\mathbb{G}_n \defeq \sqrt{n}(P_n -P)$ be the associated empirical
process~\cite[cf.][]{VanDerVaartWe96}.
For a class of functions $f \in \mc{F}$, we also write
$\norm{P_n-P}_{\mc{F}} \defeq \sup_{f \in \mc{F}} |P_n f - Pf|$.
For $1 \leq p < \infty$ and a
probability measure $P$ on $\mc{Z}$, let $\Lpspace := \{f : \mc{Z} \to \R
\mid \|f\|_\Lp := (P|f|^p)^{1/p}< \infty\}$.
For $p=\infty$, we use the $P$-essential supremum norm.
Appendix~\ref{appendix:background} contains necessary background on
empirical process theory.

%% file: preliminaries.tex
\section{Preliminaries}

To address the three questions we raise in the introduction, let
us consider the classical M-estimation setting: for a sample space $\mc{Z}$
and parameter space $\Theta$, a compact convex subset of
$\R^d$, the loss $(\theta, z) \mapsto \loss_\theta(z)$
measures the performance of $\theta \in \Theta$ on
observation $z \in \mc{Z}$.
We assume that $\theta\mapsto\loss_\theta(Z)$ is convex on $\Theta$
$P$-almost surely.
We seek to minimize, over $\theta \in \Theta$, the convex population loss
\begin{equation}
  \label{eqn:population-problem}
  \poploss(\theta) \defeq P \loss_\theta(Z) = \int \loss_\theta(z) dP(z).
\end{equation}

Two concepts form the
building blocks of our analysis:

\paragraph{Distribution shifts through tilts.}
We are interested in distribution shifts characterized by \textit{tilting
  functions} $h : \mc{Z} \to \R$ for which $P |h(Z)\loss_\theta(Z)| <
\infty$ for all $\theta \in \Theta$.
We define the \emph{tilted loss}
\begin{equation}
  \label{eqn:tilted-loss}
  \poploss_h(\theta)
  \defeq P[(1+h(Z))\loss_{\theta}(Z)], \qquad  h\in \mc{H},
\end{equation}
where $\mc{H}$ is the collection of tilting functions of interest.
When $1+h\geq 0$ $P$-a.s.\ and $1+Ph>0$, the normalized tilt
$dP_h=(1+h)\,dP/(1+Ph)$ satisfies
$\poploss_h(\theta)=(1+Ph)P_h\loss_\theta$, so both losses have the same minimizers.
We write
\begin{equation}
  \label{eqn:basic-problem}
  \theta(h) \defeq \argmin_{\theta\in \Theta} \poploss_h(\theta).
\end{equation}
Here $\theta_0:=\theta(0)$ denotes the unperturbed minimizer.
Our analysis centers around inference for collections of
distribution-shifted parameters: for a set $\mc{H}$ of potential
perturbations, we investigate the set
\begin{equation*}
  \theta(\mc{H}) \defeq \{\theta(h)\}_{h \in \mc{H}}.
\end{equation*}
We assume $\mc{H} \subset \Lpspace$.
We also use the notation $\mc{H}^p_b \defeq
\{h \in \mc{H} \mid \|h\|_\Lp \leq b \}$ for  $b > 0$.
We can study the weighted loss for every $h\in\mc H_b^p$.
To interpret $\theta(th)$ as a parameter of $P_{th}$ along a direction $h$,
we require $1+th\geq 0$ $P$-a.s.\ and $1+tPh>0$ for all sufficiently small $t>0$.

\paragraph{Local distribution shifts through the influence functional.}
We also consider \emph{local perturbations} of $\theta$, defining
(when they exist) the directional derivatives
\begin{equation*}
  \nabla \theta_0 [h]
  \defeq \lim_{t \downarrow 0} \frac{\theta(th) - \theta(0)}{t},
\end{equation*}
giving general sufficient conditions for the existence of these derivatives
using tools from variational analysis.\footnote{
Smooth tilts give the same first-order change in density as our linear tilt.
To see this, take a bounded, nonnegative $C^2$ function $\phi$ with
$\phi(0)=\phi'(0)=1$ and reweight $P$ by $\phi(th)/P[\phi(th)]$.
Differentiating this weight at $t=0$ gives $h-Ph$, exactly as for
$(1+th)/(1+tPh)$. Thus, for a pathwise differentiable estimand, both tilts
give the same directional derivative (see \citep[Sec.~25.3]{VanDerVaart98}
and \citep{DuchiRu21}).}
The influence functional $\nabla \theta_0 : \mc{H} \to \R^d$ constitutes
the main object of study of influential tilt estimation,
and population-level uncertainty quantification and inference.

%% file: population-perturbations.tex
\section{Population robustness: the influence functional of tilts} \label{sec:population}

Before we move into the development of sampling methodology and associated
estimators, we first describe the population-level behavior of minimizers of
the population loss~\eqref{eqn:population-problem}, its
tilts~\eqref{eqn:tilted-loss}, and their local
behavior~\eqref{eqn:basic-problem}.
More precisely, we will investigate the behavior of the minimizers of the
problem \eqref{eqn:basic-problem} near a critical point $\theta_0$ for the
unperturbed problem, which for the normal cone $\normalcone_\Theta(\theta_0)$
to $\Theta$ at $\theta_0$ satisfies
\begin{equation*}
  0\in \nabla L(\theta_0)
  + \normalcone_{\Theta}(\theta_0).
\end{equation*}

\subsection{The influence functional and extremal tilts}

We first develop an abstract theory of the implicit mapping theorem for the
tilted optimization problem, with most of the contents following
\cite[Ch.~3]{DontchevRo14}.
We will presently apply the results to understand the stability of the base
problem~\eqref{eqn:basic-problem} around $h = 0$.

A set-valued map $G\colon \mc{X} \rightrightarrows \mc{Y}$ takes points $x\in \mc{X}$ to subsets $G(x)\subset \mc{Y}$.
The graph of $G$ is ${\rm gph }~G:=\{(x,y)\in \mc{X} \times \mc{Y}: y\in
G(x)\}$, while its domain is $\dom G=\{x: G(x)\neq
\emptyset\}$.
The inverse of $G$ is the map $G^{-1}(y):=\{x\in \mc{X}: y\in
G(x)\}$.
We say that $G$ is {\em at most single-valued} if $G(x)$ is either
empty or a singleton for every $x\in \mc{X}$.
If $G(x)$ is a singleton for
every $x\in \mc{X}$, then we call $G$ {\em single-valued}. A map $H$ is
called a {\em localization} of $G$ around $(\bar x,\bar y)\in {\rm gph}~G$
if there exist neighborhoods $U$ of $\bar x$ and $V$ of $\bar y$ satisfying
$(U\times V)\cap {\rm gph}~G= (U\times V)\cap {\rm gph}~H$. We will be
primarily interested in single-valued localizations of set-valued maps. For
any map $\sigma\colon\R^d\to \R^m$, the directional derivative is
\begin{equation*}
  \nabla\sigma(x; v)=\lim_{t\downarrow 0}
  \frac{\sigma(x+tv)-\sigma(x)}{t},
\end{equation*}
as long as the limit exists. We say that
$\sigma$ is directionally differentiable if $\nabla\sigma(x; v)$ is
well-defined for all $x$ and $v$.
Those maps $\sigma$ that are directionally differentiable and Lipschitz
continuous automatically satisfy the approximation property
\begin{equation}\label{eqn:approx}
  \sigma(y)=\sigma(x)+\nabla \sigma(x; y-x)+o_x(\|y-x\|)\qquad \textrm{as }y\to x.
\end{equation}
An elementary observation is that if $\sigma(\cdot)$ is locally Lipschitz
around $x$, then $\nabla \sigma(x;\cdot)$ is Lipschitz
continuous.
Whenever $\sigma(\cdot)$ is differentiable at $x$, equality
$\nabla \sigma(x;v)=\nabla \sigma(x)v$ holds.

The next concept is crucial for the implicit mapping theorem to hold: a
mapping $F: \R^{d} \rightrightarrows \R^{m}$ with $(\bar x, \bar y) \in {\rm
  gph}~F$ whose inverse $F^{-1}$ has a Lipschitz continuous single-valued
localization around $\bar y$ for $\bar x$ is {\em strongly metrically
  regular} at $\bar x$ for $\bar y$ (cf.~\cite[Ch.~3G]{DontchevRo14})

\begin{assumption}[Strong metric regularity]
  \label{assump:lipinv}
  The map $\nabla L + \normalcone_{\Theta}$ is strongly metrically regular on
  $B_{\delta}(\theta_0)\times B_{\epsilon}(0)$ for some
  $\epsilon,\delta>0$.
  Let $\sigma(\cdot)$ denote the corresponding
  localization with Lipschitz constant $M_{\sigma}<\infty$.
\end{assumption}

Nonlinear programming provides our most important and concrete example:

\begin{example}[Nonlinear programming]\label{ex:nlp}
  Consider the problem
  \begin{equation}\label{eqn:nlp}
    \begin{array}{rl}
      \minimize_{\theta} &L_0(\theta)  \\
      \subjectto &g_i(\theta)\leq 0\qquad \textrm{for }i=1,\ldots,m\\
      &g_i(\theta)= 0\qquad \textrm{for }i=m+1,\ldots,m+n,
    \end{array}
  \end{equation}
  where $L_0$ and $g_i$ are $C^p$-smooth ($p\geq 2$) functions on
  $\R^d$. Let $\Theta$ denote the set of all feasible points to the problem.
  Letting $\textup{Sol}(v) \defeq \{\theta \mid v \in \nabla \poploss_0(\theta)
  + \normalcone_\Theta(\theta)\}$ denote the set of tilted critical points,
  that is, critical points to problem~\eqref{eqn:nlp} with
  loss $\poploss_v(\theta) \defeq \poploss_0(\theta) - \<v, \theta\>$,
  so that $\textup{Sol}(\cdot) = (\nabla \poploss_0
  + \normalcone_\Theta)^{-1}$, we may
  consider a \emph{localization} $\sigma$ near a particular
  critical point $\theta_0 \in \textup{Sol}(0)$,
  $\sigma(v) = \textup{Sol}(v) \cap B_\delta(\theta_0)$.

  Under classical conditions, the localization $\sigma$ is unique
  and smooth.
  To recapitulate these, define the Lagrangian function
  \begin{equation*}
    \mathscr{L}(\theta, \lambda)
    \defeq L_0(\theta)+\sum_{i=1}^{n+m} \lambda_i g_i(\theta),
  \end{equation*}
  and the active index
  set $\mathcal{I}=\{i: g_i(\theta_0)=0\}$.
  Under the classical \emph{linear independence constraint qualification}
  (LICQ) that the active gradients $\{\nabla g_i(\theta_0)\}_{i\in
    \mathcal{I}}$ are linearly independent, there exists a unique Lagrange
  multiplier $\wb{\lambda} \in \R^m_+ \times \R^n$ satisfying $\nabla_\theta
  \mathscr{L}(\theta_0, \wb{\lambda}) = 0$ and $\wb{\lambda}_i = 0$ for $i \not
  \in \mc{I}$.
  Under the additional
  \emph{strict complementarity} condition that $\wb{\lambda}_i>0$ for all $i\in
  \mathcal{I}\cap \{1,\ldots, m\}$,
  the active set
  $M=\{\theta: g_i(\theta)=0, \text{ for } i\in \mathcal{I}\}$
  is a $C^p$-smooth manifold locally around $\theta_0$ with tangent space
  \begin{equation*}
    \mc{T}_{M}(\theta_0)=\{u: \langle \nabla g_i(\theta_0),u\rangle=0 \text{ for all } i\in \mathcal{I}\}.
  \end{equation*}
  We will let $\Pi_{\mc{T}_{M}(\theta_0)}$ denote the orthogonal projection onto
  $\mc{T}_{M}(\theta_0)$.

  It is classical~\cite[Thm.~2G.3]{DontchevRo14} that the map
  $\nabla L+\normalcone_{\Theta}$ is strongly metrically regular on a
  neighborhood $B_{\delta}(\theta_0)\times B_{\epsilon}(0)$ if and only if
  the matrix
  \begin{equation*}
    \Sigma:=\Pi_{\mc{T}_{M}(\theta_0)}\nabla^2_{\theta\theta}\mathscr{L}(\theta_0,\wb{\lambda})\Pi_{\mc{T}_{M}(\theta_0)}
  \end{equation*}
  is nonsingular on the tangent space $\mc{T}_{M}(\theta_0)$, where
  $\Pi_{\mc{T}_{M}(\theta_0)}$ denotes the orthogonal projection onto
  $\mc{T}_{M}(\theta_0)$.
  In this case, the localization $\sigma$ is $C^{p-1}$-smooth with
  $\sigma(v) = \theta_0 + \Sigma^\dagger v + o(\norm{v})$ and
  Jacobian $\nabla
  \sigma(0)=\Sigma^{\dagger}$, where $\dagger$ denotes the Moore-Penrose
  pseudoinverse.
\end{example}

Our immediate goal is to show that the perturbed
problems~\eqref{eqn:basic-problem} corresponding to $h\approx 0$ admit a
unique solution near $\theta(h)$ on a neighborhood of $\theta_0$.
We will actually show a stronger stability guarantee: each perturbed problem
corresponding to $h\approx 0$ is $M$-strongly metrically regular on a
neighborhood $B_{\delta}(\theta_0)\times B_{\epsilon}(0)$, where $M$,
$\epsilon$, and $\delta$ are fixed constants independent of $h$.
To this end, we will impose the following mild smoothness assumptions.
To simplify notation, we set
\begin{equation*}
  J_h(\theta)
  \defeq P [\ell_\theta( Z)h(Z)]
  = \int \loss_\theta(z) h(z) dP(z).
\end{equation*}

\begin{assumption}[$\Lp$-Smoothness]\label{assump:smoothness}
  Fix $1 \leq p \leq \infty$. Then for $h$ with $\norm{h}_\Lp$ small, the
  function $J_h(\cdot)$ is differentiable on $B_{\delta}(\theta_0)$ and
  satisfies
  \begin{align*}
    \sup_{\theta\in B_{\delta}( \theta_0)}\|\nabla J_h(\theta)\|&=O(\|h\|_\Lp),\qquad\qquad
    \sup_{\theta_1,\theta_2\in B_{\delta}(\theta_0)} \frac{\|\nabla J_h(\theta_1)-\nabla J_h(\theta_2)\|}{\|\theta_1-\theta_2\|}= O(\|h\|_\Lp).
  \end{align*}
\end{assumption}

Extending Example~\ref{ex:nlp}, we then have the following result, whose
proof we provide in Appendix~\ref{proof:smooth-expand}.

\begin{theorem}[Existence, uniqueness, and variation of the solutions]
  \label{thm:smooth-expand}
  Let Assumptions~\ref{assump:lipinv} and~\ref{assump:smoothness} hold
  for some $1 \le p < \infty$.
  Then for all $M_{\sigma}' \in (M_{\sigma},\infty)$ and sufficiently small $b >
  0$, the following holds after shrinking $\delta,\epsilon$ independently of $h$.
  \begin{enumerate}[(i)]
  \item For every $h$ with $\norm{h}_\Lp \le b$, the map $\nabla
    L_h(\cdot)+\normalcone_{\Theta}$ is $M_{\sigma}'$-strongly metrically
    regular on $B_{\delta}(\theta_0) \times B_{\epsilon}(0)$.
  \item If in addition the localization $\sigma(\cdot)$ is directionally
    differentiable, we have the expansion
    \begin{equation*}
      \theta(h)= \theta(0) + \nabla \sigma(0;-\nabla J_h(\theta_0))
      +o(\|h\|_\Lp).
    \end{equation*}
  \item If the localization $\sigma(\cdot)$ is $C^2$, then
    \begin{equation*}
      \theta(h)= \theta(0) + \nabla \sigma(0;-\nabla J_h(\theta_0))
      + O(\|h\|^2_\Lp).
    \end{equation*}
  \end{enumerate}
  Parts (ii) and (iii) assume $1+h\geq 0$ $P$-a.s.
\end{theorem}

We highlight that the influence functional from Theorem~\ref{thm:smooth-expand}(ii),
$\nabla\theta_0[h]=\nabla\sigma(0;-\nabla J_h(\theta_0))$,
is generally only positively homogeneous in $h$
because of the normal cone constraint, and it can fail to be additive.

We wish to characterize, quantify, and infer the most influential
directions of perturbation, and while
we claim no universal quantification of influence strength,
Theorem~\ref{thm:smooth-expand} allows an easy characterization
of the worst perturbations for $\Ltwospace$-distances.
In the particular case where $\mathcal{H}$ contains a neighborhood of the
origin of $\Ltwospace$, the extremal tilts are built from the eigenvectors
of the sensitivity matrix $\nabla\sigma(0)\cov(\nabla
\loss_{\theta_0}(Z))\nabla\sigma(0)^{\top}$, which reduces to the inverse Fisher
information matrix in maximum likelihood estimation.
\begin{lemma}[$\Ltwo$-extremal tilts and the sensitivity matrix] \label{lem:extremal-tilts}
  Let the conditions of Theorem~\ref{thm:smooth-expand} hold
  and assume also that $\sigma$ is differentiable at zero,
  $\ell_\theta(z)$ is $C^1$-smooth in $\theta$ for $P$-a.e.\ $z$, and
  that $\mathcal{H}$ contains a neighborhood of zero.
  Then the Jacobian of the
  map $\theta(h)$ as a map from $L^p(P)$ to $\R^d$ is
  \begin{equation*}
    \nabla \theta_0[h]=-\nabla \sigma(0)P[h(Z)\nabla \ell_{\theta_0}(Z)].
  \end{equation*}
  When $p=2$, the ($\Ltwospace \to \ell_2(\R^d)$) operator norm is
  \begin{equation*}
    \|\nabla \theta_0\|_{\rm op}=\sqrt{\|\nabla\sigma(0)\cov(\nabla \loss_{\theta_0}(Z))\nabla \sigma(0)^{\top}\|_{\rm op}},
  \end{equation*}
  and this is achieved by the (unnormalized) eigenfunction
  \begin{equation*}
    h(z)=\langle \nabla
    \sigma(0)\nabla \ell_{\theta_0}(Z),w\rangle,
  \end{equation*}
  where $w$ is an eigenvector of the matrix $\nabla\sigma(0)\cov(\nabla
  \ell_{\theta_0}(Z)) \nabla\sigma(0)^{\top}$ corresponding to its maximal
  eigenvalue.
\end{lemma}
\noindent
See Appendix~\ref{proof:extremal-tilts} for a proof.
We point out that the $L^2$-maximizing eigenfunction above defines a proper
tilting function for all sufficiently small $t>0$ only when it has a finite lower bound $P$-a.s.

\subsection{Explicit expansion at an interior minimizer}

The abstract characterization of local tilts under strong metric regularity
in Theorem~\ref{thm:smooth-expand} admits clean expansions in special cases,
which help to elucidate it.
To get a better sense of the result, suppose that $\theta_0$ is in the
interior of $\Theta$, i.e. $\normalcone_\Theta(\theta) = \{0\}$
near $\theta_0$.
To
obtain an explicit formula of $\nabla \sigma(0)$, we require smoothness of
$L(\theta)$ around $\theta_0$.
In particular, if $\nabla L$ is continuously differentiable around
$\theta_0$ with nonsingular Jacobian (the population Hessian) $\nabla^2
L(\theta_0) \succ 0$, Assumption~\ref{assump:lipinv} holds with
\begin{align*}
  \nabla \sigma(0) = \nabla^2 L(\theta_0)^{-1}
\end{align*}
by the inverse function theorem.
The theorem immediately implies that $\sigma\in C^1$ near $0$. We deduce
the following corollary. We give the proof in Appendix~\ref{proof:if-tilts}.
\begin{corollary}[Influence functional for tilts]
  \label{cor:if-tilts}
  Let Assumption~\ref{assump:smoothness} hold
  and assume $\nabla L$ is
  continuously differentiable on $B_\delta(\theta_0)$ for some $\delta > 0$
  with $\nabla^2 L(\theta_0) \succ 0$.
  \begin{enumerate}[(i)]
  \item Then
    \begin{align*}
      \theta(h)= \theta_0 - \nabla^2 L(\theta_0)^{-1}P[h(Z)\nabla
        \ell_{\theta_0}(Z)]+o(\|h\|_\Lp).
    \end{align*}
  \item If additionally $\nabla^2 \poploss$ is Lipschitz continuous at $\theta_0$, then
    \begin{equation*}
      \theta(h)= \theta_0 - \nabla^2 L(\theta_0)^{-1}P[h(Z)\nabla
        \ell_{\theta_0}(Z)] + O(\|h\|_\Lp^2).
    \end{equation*}
  \end{enumerate}
\end{corollary}

\subsection{Exact localization via tilted Hessians under self-concordance}

\newcommand{\concordloss}{\phi}
\newcommand{\concordconst}{C}

As an extended example, we here show how the calculus we have developed
applies to self-concordant and quasi-self-concordant losses,
which allows more explicit constants.
We consider
generalized linear model losses, where the data $z = (x, y)$ consists of
covariates $x \in \R^d$ and a response $y$, and the losses take the form
\begin{equation}
  \label{eqn:glm-loss}
  \loss_{\theta}(x, y) = \concordloss(\<\theta, x\>, y)
\end{equation}
for a scalar function $\concordloss(\cdot, y)$, convex in its first
argument. Letting $\concordloss', \concordloss'', \concordloss'''$ denote
derivatives with respect to the first argument of $\concordloss$, we recall
that $\concordloss$ is \emph{self-concordant} or, respectively,
\emph{$\concordconst$-quasi-self-concordant} if
\begin{equation*}
  |\concordloss'''(t, y)| \le 2 \concordloss''(t, y)^{3/2}
  ~~ \mbox{or} ~~
  |\concordloss'''(t, y)| \le \concordconst \concordloss''(t, y)
\end{equation*}
for all $t \in \R$ and $y$ (cf.~\cite{BoydVa04, NesterovNe94,
  OstrovskiiBa21}).
By homogeneity, the constant $2$ in self-concordance is
immaterial and chosen for convenience; the constant $\concordconst$ in
quasi-self-concordance matters.
This self-bounding behavior allows more
precise control over the Hessian $\nabla^2 \loss(\theta, z)$.
We begin with a standard lemma (we include a proof in
Appendix~\ref{proof:basic-self-concordance} for completeness).
\begin{lemma}
  \label{lemma:basic-self-concordance}
  If $\concordloss$ is self-concordant, then for all $\delta \ge 0$, $t$ and
  $y$,
  \begin{equation*}
    \frac{1}{(1 + \delta \sqrt{\concordloss''(t, y)})^2}
    \concordloss''(t,y)
    \le \concordloss''(t + \delta, y)
    \le \frac{1}{\hinges{1 - \delta \sqrt{\concordloss''(t, y)}}^2}
    \concordloss''(t,y).
  \end{equation*}
  If $\concordloss$ is $\concordconst$-quasi-self-concordant, then
  for all $\delta \ge 0$,
  \begin{equation*}
    e^{-\concordconst \delta} \concordloss''(t,y) \le \concordloss''(t + \delta,y)
    \le e^{\concordconst \delta} \concordloss''(t,y).
  \end{equation*}
\end{lemma}

A standard self-concordant loss is of course the square
loss $\loss_{\theta}(x, y) = \half (y - x^\top \theta)^2$.
Quasi-self-concordant losses include
binary logistic regression, where for $y \in \{\pm 1\}$ we
have $\loss_{\theta}(x, y) = \log(1 + e^{-y \theta^\top x})$,
so that $\concordloss(t, y) = \log(1 + e^{-t y})$,
and a quick calculation shows that $|\concordloss'''(t, y)| \le
\concordloss''(t, y)$.
Similarly, for robust regression with loss $\concordloss(t, y)
= \log(1 + e^{t - y}) + \log(1 + e^{y - t})$, we have $|\concordloss'''(t,
y)| \le \concordloss''(t, y)$ by algebraic manipulation.
It is then possible to give more quantitative guarantees than
Theorem~\ref{thm:smooth-expand} given self-concordance, as it provides
direct control on the perturbation of $\nabla \sigma(0)$.
In this case, we will say that a loss $\loss$ is a
($\concordconst$-quasi-)self-concordant (q.s.c.) GLM loss if it has the
form~\eqref{eqn:glm-loss}, where $\concordloss$ is
($\concordconst$-quasi-)self-concordant,
and we prove the following
proposition in Appendix~\ref{proof:tilts-self-concordance}.

\providecommand{\solmap}{\sigma}
\providecommand{\lambdamax}{\lambda_{\max}}

\begin{proposition}
  \label{proposition:tilts-self-concordance}
  Let $\loss$ be a $\concordconst$-q.s.c.\ GLM-loss and $h$ satisfy
  $\linf{h} \le \half$.
  Let $\theta_0
  = \argmin \poploss(\theta)$ and
  $t(h) \defeq 4 e \norms{P [h(Z) \nabla \loss_{\theta_0}( Z)]}
  / \lambdamin(\nabla^2 \poploss(\theta_0))$.
  By rescaling the bounded covariates, we may assume that $\sup_{x \in \mc{X}}\ltwo{x} = 1$.
  Then so long as $t(h) \le (2\concordconst)^{-1}$ and
  $B_{t(h)}(\theta_0) \subset \operatorname{int}\Theta$, we have
  \begin{equation*}
    \norm{\theta(h) - \theta_0}
    \le t(h) =
    \frac{4 e \norms{P [h(Z) \nabla \loss_{\theta_0}( Z)]}}{\lambdamin(
      P \nabla^2 {\loss}_{\theta_0} ( Z))}.
  \end{equation*}
  Additionally, define $\gamma(h) \defeq (1 + \frac{4}{3} \concordconst
  t(h)) \linf{h} + \frac{4}{3} \concordconst t(h)$.
  Then for a matrix $H$ satisfying
  \begin{equation*}
    (1 - \gamma(h)) \nabla^2 \poploss(\theta_0)
    \preceq H \preceq (1 + \gamma(h)) \nabla^2 \poploss(\theta_0)
  \end{equation*}
  we have
  \begin{equation*}
    \theta(h) - \theta_0
    = -H^{-1} P [h(Z) \nabla \loss_{\theta_0}( Z)].
  \end{equation*}
\end{proposition}
\noindent
As a trivial consequence of the proposition, uniformly in $h$ with
$\linf{h}$ bounded,
\begin{equation*}
  \theta(h) = \theta_0 -
  (P \nabla^2 {\loss}_{\theta_0}( Z))^{-1}P [h(Z) \nabla \loss_{\theta_0}( Z)]
  + O(\linf{h}^2).
\end{equation*}
The proposition allows us to make the error term
much more quantitative for small $h$.
Indeed, in Section~\ref{subsec:nonlocal-tilts}, we will use this
Hessian bound to control $\norm{\theta_n(h)-\theta(h)}$.

%% file: estimation-consistency.tex
\section{Estimation of extremal tilts} \label{sec:estimation}

Having described the population-level behavior of tilts and consequent
perturbed solutions, we turn to estimating this effect.
Forming the empirical analogues of the tilted risk~\eqref{eqn:tilted-loss}
and perturbed minimizer~\eqref{eqn:basic-problem}
via
\begin{align*}
  L_{n,h}(\theta) := P_n[(1+h(Z)) \loss_\theta(Z)],
\end{align*}
and
\begin{align}
  \label{eqn:nonlocal-h-estimate}
  \theta_n(h) := \argmin_{\theta \in \Theta} L_{n,h}(\theta),
\end{align}
we first investigate the consistency and rates of convergence of
$\theta_n(h)$ as $h$ varies, potentially over large classes $\mc{H}$.
The estimator~\eqref{eqn:nonlocal-h-estimate} provides a global
understanding of perturbations and population shifts,
and when it satisfies the consistency guarantee of Section~\ref{subsec:nonlocal-tilts}
that $\norm{\theta_n(h) - \theta(h)}_{\mc{H}} \cp 0$, it in principle
allows us to identify the shifts $h$ that most modify the estimand, provided the maximizer is unique and well separated.

Nonetheless, uncertainty quantification and computational challenges make
investigating a more local approach attractive, since it may be computationally
hard to find, for example, the $h \in \mc{H}$ maximizing the change
$\norm{\theta_n(h) - \theta_n(0)}$.
To that end, we consider plug-in estimates of the influence functional $\nabla
\theta_0$ as a linear operator
$L^p(P) \to \R^d$,
defining
\begin{equation}
  \label{eqn:local-h-estimate}
  \nabla \theta_n [h] := -H_n^{-1} \cdot P_n[h(Z)\nabla \ell_{\theta_n}(Z)].
\end{equation}
Here we slightly abuse notation, using $\theta_n \defeq \theta_n(0)$ and
$\nabla \theta_n$ as estimates for $\theta_0$ and $\nabla \theta_0$,
respectively, and $H_n$ estimates the Hessian $\nabla^2 \poploss(\theta_0)$.
The mapping $\nabla \theta_n$ is linear and, as we shall see, its estimation
requires little more than solving the original optimization
problem~\eqref{eqn:nonlocal-h-estimate} with $h = 0$, and
our analysis will focus on its estimation in Section~\ref{subsec:influence-estimation}
and inference in Section~\ref{sec:inference}, allowing
explicit hypothesis tests.

In the following discussion, we will use Glivenko-Cantelli
(GC) and Donsker classes in analyses of relevant empirical processes,
which underpin our consistency arguments and the construction of
valid confidence sets.
We recapitulate some background in
Appendix~\ref{appendix:background}.

\subsection{Warm-up: non-local tilts}\label{subsec:nonlocal-tilts}

\newcommand{\Ltilted}{\mc{L}_{\textup{tilt}}}

We begin with a basic uniform consistency guarantee for
$\theta_n(h)$.
Because our main focus will be on local behavior and inference,
we give only a bare-bones result, leaving others to future work.
We also provide a simple rate analysis reposing on the growth of
$\poploss(\theta)$ near $\theta_0$, i.e., under strong
metric regularity (Assumption~\ref{assump:lipinv}).

The next prototypical result holds when the losses $\loss_\theta$ are convex
in $\theta$ and $\poploss$ is $C^2$ near $\theta_0$, with $\nabla^2
\poploss(\theta_0) \succ 0$.
Fix $0<b\le\half$. For each $h\in\mc{H}_b^\infty$, we take a version satisfying $|h(z)|\le b$ for all $z\in\mc{Z}$. We define the tilted loss class (keeping dependence on $\mc{H}_b^\infty$ and
$\Theta$ tacit)
\begin{equation*}
  \Ltilted \defeq \{(1+h)\loss_\theta \mid h
  \in \mc{H}_b^\infty, \theta \in \Theta\} \subset \mc{Z} \to \R,
\end{equation*}
and say that $\Ltilted$ is \emph{$c_n$-locally tilt regular} in probability
if, uniformly for sufficiently small $r>0$,
\begin{equation}
  \sup_{h\in\mc{H}_b^\infty}
  \sup_{\substack{\theta\in\Theta\\\|\theta-\theta(h)\|\le r}}
  \left|(P_n-P)(1+h)(\loss_\theta-\loss_{\theta(h)})\right|
  = O_p(c_n) \cdot r \norm{P_n - P}_{\Ltilted}.
  \label{eqn:local-tilt-probability}
\end{equation}

\begin{lemma}[Uniform consistency of $\theta_n(h)$]
  \label{lem:consistency-nonlocal}
  In addition to the conditions above,
  let Assumption~\ref{assump:smoothness} hold for $p=\infty$.
  For sufficiently small fixed $b>0$, assume the tilted loss class $\Ltilted$ is Glivenko-Cantelli.
  Then
  \begin{align*}
    \sup_{h \in \mc{H}_b^\infty}
    \|\theta_n(h) - \theta(h)\| = O_p\left(
    \sqrt{\norm{P_n - P}_{\Ltilted}}\right).
  \end{align*}
  If additionally $\Ltilted$ is $c_n$-locally tilt
  regular~\eqref{eqn:local-tilt-probability}, then
  \begin{equation*}
    \sup_{h \in \mc{H}_b^\infty}
    \|\theta_n(h) - \theta(h)\| = O_p(c_n) \norm{P_n - P}_{\Ltilted}.
  \end{equation*}
\end{lemma}
\noindent
See  Appendix~\ref{proof:consistency-nonlocal} for a proof.

\begin{remark}[Quasi-self-concordant losses]
In the setting of Proposition~\ref{proposition:tilts-self-concordance}, choose $R$ so that
$\theta(h)\in B_{R/2}(\theta_0)$ for all $h\in\mc{H}_b^\infty$.
By Lemma~\ref{lem:consistency-nonlocal}, all $\theta_n(h)$ lie in $B_R(\theta_0)$
with probability tending to one. On this event, the Hessian lower bound from
Lemma~\ref{lemma:basic-self-concordance} and the optimality conditions would then yield
\[
  \|\theta_n(h)-\theta(h)\|
  \le \frac{2e^{CR}}{\lambdamin(\nabla^2 L(\theta_0))}\,G_{n,R}(h),
  \qquad
  G_{n,R}(h)\defeq\sup_{\theta\in\Theta\cap B_R(\theta_0)}
  \|(P_n-P)[(1+h)\nabla\ell_\theta]\|.
\]
Let $\mc{L}'_{\textup{tilt}}$ consist of the unit-direction projections of $(1+h)\nabla\ell_\theta$
over the same $h$ and $\theta$. Since $\sup_{h\in\mc{H}_b^\infty}G_{n,R}(h)
=\norm{P_n-P}_{\mc{L}'_{\textup{tilt}}}$, the uniform error bound is linear in
$\norm{P_n-P}_{\mc{L}'_{\textup{tilt}}}$ without assuming local tilt regularity.
\end{remark}

If $\Ltilted$ is Donsker, then $\norm{P_n-P}_{\Ltilted}=O_p(n^{-1/2})$.
Lemma~\ref{lem:consistency-nonlocal} alone implies that
$\|\theta_n(h)-\theta(h)\|=O_p(n^{-1/4})$ uniformly over $h\in\mc{H}_b^\infty$.
Under Eq.~\eqref{eqn:local-tilt-probability} with $c_n=O(1)$, the rate improves to $O_p(n^{-1/2})$.
It is worth pointing out that we do not expect a better convergence rate than
$\alpha=\frac{1}{2}$ by the central limit theorem. While $\|\theta(h) -
\theta_0\| = O(\|h\|_\Linf)$, this puts an inherent lower bound on the size
of $h$ with which we can reasonably well quantify the effect of local
distribution shift through $\theta_n(h) - \theta_n$. Therefore, when $h$ is small,
finite-sample fluctuations in $\theta_n(h)$ can overwhelm the first-order shift $\nabla\theta_0[h]$.

\subsection{Consistent estimation through the influence functional}\label{subsec:influence-estimation}
This motivates us to estimate the influence functional directly, as our primary objective
is to identify \textit{extremal tilts}. We achieve
this by seeking a uniformly consistent estimator of $\nabla\theta_0[h]$ in Eq.~\eqref{eqn:limiting-derivative}
over $h\in\mc H$.

Lemma~\ref{lem:extremal-tilts} gives one example: substituting the empirical quantities from Eq.~\eqref{eqn:local-h-estimate} into its eigenfunction formula gives a plug-in estimate of an $L^2$-extremal tilt. In other problems, our target may require revising the definition of ``extremal''. To that end,
let us formally define extremal tilts. Let $\varphi: \R^d \to \R$ be a continuous objective function; we seek
a $\varphi$-extremal tilt
\begin{align*}
	h^\varphi \in
	\argmax_{h \in \mc{H}} \varphi(\nabla \theta_0[h]).
\end{align*}
When $\mc H$ is the $L^2(P)$ unit ball and $\varphi = \|\cdot\|_2$, we recover the setting of
Lemma~\ref{lem:extremal-tilts}. Our focus is consistent estimation of the influence functional
and the set of $\varphi$-extremal tilts in this section.

\subsubsection{Uniform consistency of the empirical influence functional}

Under a few $L^p$-smoothness conditions on the gradients
$\nabla \loss_\theta$, we establish
the consistency of the plug-in estimate~\eqref{eqn:local-h-estimate}.
Fix $b>0$ and work with $\mc{H}_b^p \subset L^p(P)$. Let
$\mc{G}_r \defeq
\{\nabla \ell_\theta \mid \theta \in B_r(\theta_0)\}$; we shall
require the following assumptions.
\begin{assumption}
  \label{assumption:prod-gc-classes}
  Let $1 \le q \le \infty$ and $\frac{1}{p} + \frac{1}{q} = 1$.
  The class $\mc{G}_r$ is \emph{$L^q(P)$-continuous}, meaning
  that $\mc{G}_r \subset L^q(P)$ and that
  $\norm{\nabla \loss_\theta - \nabla \loss_{\theta'}}_{L^q} \to 0$ as
  $\theta - \theta' \to 0$.
  Additionally, $\mc{G}_r$ and $\mc{G}_r \cdot \mc{H}_b^p = \{h \nabla
  \loss_{\theta}\}_{h \in \mc{H}_b^p, \theta \in B_r(\theta_0)}$ are
  Glivenko-Cantelli.
\end{assumption}
\noindent
We must check whether Assumption~\ref{assumption:prod-gc-classes} holds on a
case-by-case basis, and we provide a number of explicit examples in
Section~\ref{sec:examples}, including robust regression-like problems
even with non-smooth losses such as
$\loss_\theta(x, y) = |\theta^\top x - y|$.
Postponing this discussion, we provide our main uniform consistency
building block:
\begin{theorem}
  \label{thm:consistency-local}
  Assume the conditions of Corollary~\ref{cor:if-tilts}
  and let Assumption~\ref{assumption:prod-gc-classes} hold.
  Suppose $\nabla^2 L(\theta) \succ 0$ for $\theta \in B_r(\theta_0)$, and
  that the Hessian estimates $H_n \cp \nabla^2 L(\theta_0)$.
  Then the empirical influence functional~\eqref{eqn:local-h-estimate}
  satisfies
  \begin{align*}
    \sup_{h \in \mc{H}_b^p} \| \nabla \theta_n[h] - \nabla \theta_0[h] \| \cp 0.
  \end{align*}
\end{theorem}
\noindent
See Appendix~\ref{proof:consistency-local} for a proof.

In Theorem~\ref{thm:consistency-local}, we present no explicit
procedure to  estimate the population Hessian, deferring more
dedicated discussion to Section~\ref{subsec:hessian-estimator}.
An example, however, may clarify some of the consequences of the theorem.

\begin{example}[Example~\ref{example:rct}, continued]
  \label{example:rct-continued}
  Recall the treatment effect estimation problem, in which
  we wish to estimate $\dot{\tau}[h]$.
  Then the empirical estimate $\what{\tau}_n$ of the treatment effect
  is consistent, assuming a fully randomized trial.
  Let us derive the estimate of $\dot{\tau}_n$ in Example~\ref{example:rct},
  making a (trivial) reparameterization of the problem (cf.~\cite{ImbensRu15}):
  replace $x$ with $x - \E[X]$ and the treatment indicator
  $w$ with $w - \E[W]$, and solve instead
  \begin{equation*}
    \minimize_{\beta, \tau, \alpha}\quad
    \frac{1}{2}\E[(Y - (X - \E[X])^\top \beta - (W - \E[W]) \tau - \alpha)^2],
  \end{equation*}
  which simply reparameterizes the problem via the intercept $\alpha$.
  Then letting
  $z_i = (x_i - P_n x, w_i - P_n w, 1)$,
  the trivial Hessian estimator $H_n \defeq \frac{1}{n}
  \sum_{i = 1}^n z_i z_i^\top$ is consistent.
  Taking $e_\tau$ to be the unit vector with a single 1 in the
  position associated to $\tau$,
  \begin{equation}
    \label{eqn:rct-empirical-influence}
    \dot{\tau}_n[h] =
    -e_\tau^\top H_n^{-1} P_n\!\left[
    h(X, W, Y) \big(\alpha_n + \beta_n^\top (X - P_n X)
    + \tau_n (W - P_n W) - Y\big)
    \begin{pmatrix} X - P_n X \\ W - P_n W \\ 1 \end{pmatrix}
    \right].
  \end{equation}

  Assuming the class $\mc{H}_b^p$ is small enough that the functions
  \begin{equation*}
    (x, w, y) \mapsto
    h(x, w, y)\,(x^\top \beta + \alpha + \tau w - y)\,(x^\top, w, 1)^\top
  \end{equation*}
  form a Glivenko-Cantelli class,
  Theorem~\ref{thm:consistency-local} implies that
  \begin{equation*}
    \dot{\tau}_n[h] = \dot{\tau}[h] + o_P(1) ~~ \mbox{uniformly~in}~
    h \in \mc{H}_b^p.
  \end{equation*}
  Moreover, $\sup_{h \in \mc{H}_b^p} \dot{\tau}_n[h] \cp \sup_{h \in \mc{H}_b^p}
  \dot{\tau}[h]$, and similarly for $\inf_h$.
  The expansion of $\dot{\tau}_n$ can be used as a model-checking device:
  if the linear model of treatment effects holds, then
  $\dot{\tau}[h] = 0$ for all functions $h$ only of $x$, and
  so $\dot{\tau}_n[h] \cp 0$ uniformly.
  On the other hand, if we can identify tilts $h(x)$ for which
  $\dot{\tau}_n[h]$ has large magnitude, this may identify populations for
  which potential treatment effects are substantially different
  from the gross population.
\end{example}

\subsubsection{Consistency of extremal tilts}

In addition to knowing \emph{how} sensitive a particular estimand $\theta$
is to tilts, for example, the value $\sup_{h \in \mc{H}}
\norms{\nabla\theta_0[h]}$, we also wish to identify those shifts $h$ to which
the estimand \emph{is} particularly sensitive.
As in Example~\ref{example:rct-continued} on randomized trials and treatment
effects, by identifying those groups $h$ for which treatment
effects may change substantially, we may identify more and
less effective treatment regimes.

Defining consistency in this case is somewhat non-trivial, as we make
no identifiability assumptions, and so
we require a small amount of set-valued analysis~\cite{RockafellarWe98}.
For a sequence of sets $A_n$, we say
that $\limsup_n A_n$ consists of those points that
are cluster points of elements of $A_n$, that is,
$a_\infty$ for which there exists a subsequence $m(n)$ for which
$a_{m(n)} \to a_\infty$.
If $\limsup_n A_n \subset A$ and $A_n \subset \mc{H}$, where $\mc{H}$ is a
compact metric space with metric $\rho$, then all sequences $a_n \in A_n$
satisfy $\rho(a_n, A) = \inf_{a \in A} \rho(a_n, a) \to 0$ by a standard
topological argument, and even more,
$\sup_{a_n \in A_n} \rho(a_n, A) \to 0$.

With this background, define the empirical and population optimal sets
\begin{equation*}
  \what{\mc{H}}_n \defeq \argmax_{h \in \mc{H}} \varphi(\nabla \theta_n[h])
  ~~ \mbox{and} ~~
  \mc{H}\opt_\varphi \defeq \argmax_{h \in \mc{H}}
  \varphi(\nabla \theta_0[h]),
\end{equation*}
where the sets are non-empty whenever $\varphi$ is continuous and
$h \mapsto \bigl(\nabla \theta_0[h], \nabla \theta_n[h]\bigr)$ is continuous as a mapping
from a compact $\mc{H} \subset L^p$ to $\R^{2d}$.
Then we have the following consistency result, whose proof we provide in
Appendix~\ref{proof:extremal-tilts-general}.

\begin{lemma}[Consistency of $\varphi$-extremal tilts]
  \label{lem:extremal-tilts-general}
  Let the conditions of  Theorem~\ref{thm:consistency-local} hold, and
  assume that $\varphi : \R^d \to \R$ is continuous
  and $\mc{H}$ is compact as a subset of $L^p$.
  Define $\dist(h, A) = \inf_{g \in A} \norm{h - g}_{L^p}$.
  Then for all $\epsilon > 0$,
  \begin{align*}
    \P\bigg(
    \sup_{h \in \what{\mc{H}}_n} \dist(h, \mc{H}_\varphi\opt) \ge \epsilon
    \bigg) \to 0.
  \end{align*}
\end{lemma}
\noindent
In a fairly general sense, then, empirical extremal tilts converge to those
tilts that most modify (at least locally) the associated population
quantities.

\subsubsection{Estimating the population Hessian}
\label{subsec:hessian-estimator}

To compute the empirical influence functional~\eqref{eqn:local-h-estimate},
we require a consistent estimate $H_n$ of the Hessian $\nabla^2
\poploss(\theta)$, which in many cases is easy---for example,
when $\nabla^2 \loss_\theta$ is continuous in $\theta$---but may be
somewhat non-trivial when $\loss$ is not differentiable.
\paragraph{Empirical Hessian.}
We begin with the simplest case that $\loss_\theta(z)$ is twice
differentiable in $\theta$ for $P$-a.e.\ $z$,
making the plug-in estimate
\begin{align*}
  H_n = P_n [\nabla^2 \loss_{\theta_n}(Z)]
\end{align*}
natural.
The following more or less standard result then
holds~\cite[Example~19.8]{VanDerVaart98}.

\begin{corollary}[Empirical Hessian estimator]
  \label{cor:Hessian-est-naive}
  Let $r > 0$ and the following conditions hold:
  \begin{enumerate}[i.]
  \item $\theta_n \to \theta_0$ almost surely or in probability
  \item \label{item:continuous-second-deriv}
    The population Hessian $\nabla^2 \poploss(\theta)=P[\nabla^2 \loss_\theta(Z)]$ is continuous in $\theta$ near
    $\theta_0$
  \item for each $\theta \in B_r(\theta_0)$,
    $\loss_\theta(z)$ is twice differentiable at $\theta$ for $P$-a.e.\
    $z$,
  \item \label{item:hessian-gc}
    the class $\{\nabla^2 \loss_\theta\}_{\theta \in B_r(\theta_0)}
    \subset \mc{Z} \to \R^{d \times d}$
    is Glivenko-Cantelli.
  \end{enumerate}
  Then the plug-in estimate $H_n$ is consistent for $\nabla^2
  \poploss(\theta_0)$.
  In particular, if there exists $v \in L^1(P)$ for which $\norm{\nabla^2
    \loss_\theta(z)} \le v(z)$ and $\nabla^2 \loss_\theta(z)$ is continuous
  in $\theta$ for $P$-a.e.\ $z$,
  then~\ref{item:continuous-second-deriv}--\ref{item:hessian-gc} hold.
\end{corollary}

\paragraph{Hessian estimation by sample splitting.}
In cases, such as the absolute loss
$\loss_\theta(x, y) = |\theta^\top x - y|$ or quantile regression,
the empirical Hessian simply does not exist, though
(e.g.) if $y$ has a density, $\nabla^2 \poploss(\theta)$ is perfectly
well-behaved.
To address this, we consider an estimator based on sample splitting.
Assume the M-estimator $\theta_n$ has the standard
asymptotic normality~\cite[e.g.][Example~19.25]{VanDerVaart98}
\begin{align*}
  \sqrt{n}(\theta_n - \theta_0) \cd \normal
  \left(0, \Sigma\right)
  ~~ \mbox{for} ~~
  \Sigma \defeq \nabla^2 \poploss(\theta_0)^{-1}
  \cov(\nabla \loss_{\theta_0}(Z)) \nabla^2 \poploss(\theta_0)^{-1}.
\end{align*}
If we can construct a consistent estimator $\Sigma_n$ for the asymptotic
covariance $\Sigma$ without directly using second-order information on the loss, we can define $H_n$ by solving
\begin{align}
  \label{eqn:Hessian-estimator-sandwich-equation}
  H_n^{-1}
  \underbrace{P_n[\nabla \loss_{\theta_n}(Z) \nabla \loss_{\theta_n}(Z)^\top ]}_{
    =:C_n} H_n^{-1} = \Sigma_n
\end{align}
to obtain
\begin{equation}
  \label{eqn:Hessian-estimator-sandwich-solution}
  H_n  = C_n^{\half}
  \left(  C_n^{\frac{1}{2}} \Sigma_n C_n^{\frac{1}{2}}\right)^{-\half}
  C_n^{\half},
\end{equation}
and this $H_n$ should be consistent for $\nabla^2 L(\theta_0)$.
Uniqueness, existence, and consistency of $H_n$ follow straightforwardly
from the continuous mapping theorem (see
Appendix~\ref{proof:Hessian-sandwich-equation}):
\begin{lemma}
  \label{lem:Hessian-sandwich-equation}
  Let $\Sigma \succ 0$.
  Assume for the sequence of
  estimators $\theta_n$ and covariance
  estimator $\Sigma_n$, we have
  \begin{align*}
    C_n & \cp \cov(\nabla \ell_{\theta_0}(Z)) , \qquad	\Sigma_n \cp \Sigma.
  \end{align*}
  Then with probability tending to one, $H_n$ is the unique positive-definite solution and
  $H_n \cp \nabla^2 \poploss(\theta_0)$.
\end{lemma}

Assuming the consistency of $C_n$,
we need only establish a consistent estimator for the
asymptotic covariance $\Sigma$.
Convergence of $\Sigma_n$ to $\Sigma$ via
bootstrapping or resampling methods is subtle.
\citet[Ch.~3]{ShaoTu95} present several convergence results for variance
estimators, but generally, these require somewhat stringent conditions, such
as~\citep[Sec.~3.2.2]{ShaoTu95} uniform integrability of the statistic of
interest as well as Fr\'{e}chet-differentiability of the covariance
$\Sigma(P)$ relative to the Kolmogorov distance, which we may not even have
(as the space $\mc{Z}$ is general).

Here we propose a method for asymptotic covariance estimation via
sample-splitting.
Assume $n = bk$ where $b, k$ are both positive integers to be specified.
For $1 \leq i \leq k$ define
\begin{align*}
  \theta_b^i = \argmin_{\theta \in \Theta} P_b^i [\loss_\theta(Z)],
  \qquad \text{where } \,
  P_b^i f= \frac{1}{b}\sum_{l=b(i-1)+1}^{bi} f(Z_l)
  \, \text{ for }f : \mc{Z} \to \R.
\end{align*}
We then define the asymptotic covariance estimator
\begin{align}
  \label{eqn:asymp-cov-est}
  \Sigma_n := \frac{b}{k}\sum_{i=1}^k (\theta_b^i - \theta_n)(\theta_b^i - \theta_n)^\top.
\end{align}
That this should work is intuitive: in classical cases~\cite{VanDerVaart98},
we expect $\theta_n - \theta_0 = -\nabla^2 \poploss(\theta_0)^{-1} P_n
\nabla \loss_{\theta_0} + o_p(n^{-1/2})$,
so that the estimator~\eqref{eqn:asymp-cov-est}
heuristically approaches
\begin{equation*}
  \Sigma_n =
  \nabla^2 \poploss(\theta_0)^{-1}
  \bigg(\frac{b}{k} \sum_{i = 1}^k \left((P_n - P_b^i)
  \nabla \loss_{\theta_0}\right)
  \left((P_n - P_b^i)
  \nabla \loss_{\theta_0}\right)^\top\bigg)
  \nabla^2 \poploss(\theta_0)^{-1} + o_P(1),
\end{equation*}
whose convergence is a simple exercise.

Under a moment (uniform integrability) condition on the sample-splitting
estimator, the procedure described above indeed provides a consistent
estimator, once we restrict our loss functions slightly.
\begin{assumption}
  \label{assumption:near-differentiability}
  The loss $\loss_\theta(z)$ is differentiable at $\theta_0$ for
  $P$-a.e.\ $z$, and
  $\theta \mapsto \loss_\theta(z)$ is $M(z)$-Lipschitz in a neighborhood
  of $\theta_0$, where $P M^2 < \infty$.
\end{assumption}
\noindent
For example, the loss $\loss_\theta(x, y) = |\theta^\top x - y|$ satisfies
Assumption~\ref{assumption:near-differentiability}
if $P(Y=X^\top\theta_0)=0$ and $P\|X\|^2<\infty$.

\begin{lemma}[Sample-splitting covariance estimator]
  \label{lem:Hessian-est-split}
  In addition to the conditions of Theorem~\ref{thm:consistency-local},
  assume that $q \ge 2$ in Assumption~\ref{assumption:prod-gc-classes}, that
  $\limsup_{n \to \infty} \E[\|\sqrt{n}(\theta_n - \theta_0)\|^4] < \infty$,
  and let Assumption~\ref{assumption:near-differentiability} hold.
  Then if $n = bk$ and $b, k \to \infty$, the
  estimator~\eqref{eqn:asymp-cov-est}
  satisfies
  \begin{align*}
    \Sigma_n \cp \Sigma.
  \end{align*}
\end{lemma}
\noindent
We defer the proof to Appendix~\ref{proof:Hessian-est-split}.

%% file: inference.tex
\section{Statistical inference and uncertainty quantification} \label{sec:inference}

In the previous section, we provide an estimator for the influence functional $\nabla \theta_0$ that governs the behavior of local distribution shift. Theorem~\ref{thm:consistency-local} shows the consistency of the functional estimator $\nabla \theta_n$ uniformly over the perturbation class. It is then of greater statistical interest to ask how we quantify uncertainty in this procedure. In particular, how do we perform hypothesis testing, infer the extremal tilts and provide confidence intervals? In this section, we will start from a simple null hypothesis test of no effect under local population shift, and move to the general setup where we provide a confidence set for the following problem---without giving explicit forms, we consider a test function $\varphi: (Q, \mc{F}) \to \R^K$, where $Q$ is some measure on $\mc{Z}$, and let $\varphi(P, \cdot)$ be continuous under $\ell_\infty(\mc{F})$ (the exact topology depends on our requirements for the Donsker class, e.g.,~$\mc{F} = \mc{H}_b^p \cdot \mc{G}_r^q$). Given a nominal confidence level $1-\alpha$, we seek confidence sets $I_n^{1-\alpha} : \mc{Z}^n \to 2^{\R^K}$ such that
\begin{align} \label{eqn:general-confidence-set-problem}
	\P[\varphi(P, \mc{F}) \in I_n^{1-\alpha}] = 1- \alpha + o_n(1),
\end{align}
where $\P$ is the probability measure on i.i.d.\ samples $\{Z_i\}_{i=1}^\infty$ from $P$. As we will see in Section~\ref{sec:confidence-intervals}, the exact $\varphi$ we will use concerns our central quantity of interest: the influence functional for tilts $\nabla \theta_0$.

\subsection{Simple null hypothesis} \label{sec:null-test}
We begin our discussion from a simple null hypothesis test problem: given a tilting function $h$, is there no effect measured by all test directions? Namely, consider
\begin{align*}
	H_0: \nabla \theta_0[h] = 0 \qquad \text{vs.} \qquad H_1: \nabla \theta_0[h] \neq 0.
\end{align*}
If the Hessian at $\theta_0$ is nonsingular, it is also equivalent to
\begin{align} \label{eqn:simple-null-test}
	H_0: P[h(Z) \nabla \loss_{\theta_0}(Z)] = 0 \qquad \text{vs.} \qquad H_1: P[h(Z) \nabla \loss_{\theta_0}(Z)] \neq 0.
\end{align}
We make the following assumption for the hypothesis test problem.
\begin{assumption} \label{asmp:simple-null-test}
	Let $\theta \in \Theta = B_r(\theta_0)$, $\mc{H} = \mc{H}_b^p$, $\mc{G} = \mc{G}_r^q$ and $\mc{J} = \mc{J}_r^q := \{\nabla^2 \loss_\theta(z) \in \Lqspace \mid \theta \in B_r(\theta_0)\}$ be the function classes for the tilts, gradients and Hessians, where $2 \leq p, q \leq \infty$, $\frac{1}{p} + \frac{1}{q} = \frac{1}{2}$ and $1 \in \mc{H}_b^p$. Let the following hold.
	\begin{enumerate}[i.]
		\item \emph{(Loss function smoothness).} At any fixed $\theta$, let $\loss_\theta(z)$ be twice differentiable for a.e.\ $z \sim P$. For a.e.\ $z \sim P$, let $\loss_\theta(z)$ be convex. There exists an envelope function $m(z)\in \Lqspace$ such that $\|\nabla \ell_\theta(z)\| \vee \|\nabla^2 \ell_\theta(z)\| \leq m(z)$. By the dominated convergence theorem, this implies $L(\theta)$ and $J_h(\theta)$ are twice differentiable. We also assume $\Ltwospace$-seminorm continuity\footnote{Note that this is different from $\Ltwospace$-H\"{o}lder continuity later in Assumption~\ref{asmp:uniform-smoothness}.} for $h \nabla \loss_\theta$ and  $\nabla \loss_\theta$ around $\theta_0$, i.e.
		\begin{align*}
			\lim_{\delta \downarrow 0} \sup_{\|\theta - \theta_0\| \leq \delta} \|h \nabla \loss_{\theta} - h \nabla \loss_{\theta_0}\|_\Ltwo \vee \|\nabla \loss_{\theta} - \nabla \loss_{\theta_0}\|_\Ltwo  = 0.
		\end{align*}
		\item \emph{(Population-level regularity).} Let $\nabla^2 L(\theta) $ and $\nabla^2 J_h(\theta)$ be continuous at $\theta_0$ and $\nabla^2 L(\theta) \succ 0$ for all $\theta$ in $B_r(\theta_0)$.
		\item \emph{(Glivenko-Cantelli and Donsker properties).} Let $\mc{J}_r^q$ be Glivenko-Cantelli and $\mc{H}_b^p \cdot \mc{G}_r^q$ be Donsker.
	\end{enumerate}
\end{assumption}

As is common in hypothesis testing, we take the test statistic $T_n := \sqrt{n} P_n h \nabla \loss_{\theta_n}$ and study its asymptotic distribution under the null hypothesis (which is $\normal(0, \Sigma)$ for some covariance matrix $\Sigma$), and reject when the likelihood of $T_n$ under this distribution is low. We therefore explicitly define the estimators (and population-level quantities which they estimate) for the asymptotic covariance
\begin{align*}
	V_n & := - (P_n[\nabla^2 \loss_{\theta_n}(Z)])^{-1} \cdot P_n[h(Z) \nabla^2 \loss_{\theta_n}(Z)], \\
	V & := - \nabla^2 L(\theta_0)^{-1} \cdot \nabla^2 J_h(\theta_0),
\end{align*}
and
\begin{align*}
	\Sigma_n & : = \begin{bmatrix}
		I \\
		V_n
	\end{bmatrix}^\top \cdot P_n \begin{bmatrix}
		h^2 \nabla \loss_{\theta_n}\nabla \loss_{\theta_n}^\top & h \nabla \loss_{\theta_n} \nabla \loss_{\theta_n}^\top \\
		h \nabla \loss_{\theta_n} \nabla \loss_{\theta_n}^\top & \nabla \loss_{\theta_n} \nabla \loss_{\theta_n}^\top
	\end{bmatrix} \cdot   \begin{bmatrix}
		I \\
		V_n
	\end{bmatrix} \\
	\Sigma & :=  \begin{bmatrix}
		I \\
		V
	\end{bmatrix}^\top \cdot P \begin{bmatrix}
		h^2 \nabla \loss_{\theta_0}\nabla \loss_{\theta_0}^\top & h \nabla \loss_{\theta_0} \nabla \loss_{\theta_0}^\top \\
		h \nabla \loss_{\theta_0} \nabla \loss_{\theta_0}^\top & \nabla \loss_{\theta_0} \nabla \loss_{\theta_0}^\top
	\end{bmatrix} \cdot   \begin{bmatrix}
		I \\
		V
	\end{bmatrix}
\end{align*}
We then have the following hypothesis testing procedure for Eq.~\eqref{eqn:simple-null-test} at asymptotic level $\alpha$. See its proof in Appendix~\ref{proof:simple-null-test}.

\begin{lemma}[Simple null hypothesis test] \label{lem:simple-null-test} Let Assumption~\ref{asmp:simple-null-test} hold and $\Sigma \succ 0$. Under $H_0$, we have $V_n \cp V, \Sigma_n \cp \Sigma$, and
\begin{align*}
	T_n := \sqrt{n} P_n h \nabla \loss_{\theta_n} & = \begin{bmatrix}
		I \\
		V
	\end{bmatrix}^\top \cdot \mathbb{G}_n \left\{\begin{bmatrix}
	 h \nabla \loss_{\theta_0} \\
	  \nabla \loss_{\theta_0}
	\end{bmatrix}\right\} + o_p(1) \cd \normal(0, \Sigma),
\end{align*}
Consequently, let a continuity set (i.e., a set whose boundary has zero Lebesgue measure) $R_{1-\alpha} \subset \R^d$ satisfy $\P(Z \in R_{1-\alpha}) = 1-\alpha$ for $Z \sim \normal(0, I_d)$. Then for the hypothesis testing problem~\eqref{eqn:simple-null-test}, the criterion rejecting $H_0$ if $T_n \not \in \Sigma_n^{\frac{1}{2}} R_{1-\alpha}$ achieves significance level $\alpha$ asymptotically. Namely, as $n \to \infty$,
\begin{align*}
	\P(T_n \in \Sigma_n^{\frac{1}{2}} R_{1-\alpha} \mid H_0) \to 1 - \alpha.
\end{align*}
\end{lemma}

\subsection{Uniform asymptotic normality}
In this section, we establish the uniform asymptotic normality for the empirical influence functional $\nabla \theta_n : \mc{H} \to \R^d$. It will serve as the main statistical tool that we will use for statistical inference and building confidence sets. Before presenting specifics of our result, we define notation for third-order tensors that we will use in the following discussion.

\begin{definition}[Symmetric third-order tensors] Let $T \in \R^{d \times d \times d}$ be a third-order tensor as a multilinear mapping, i.e. there are real numbers $T_{ijk}$ for $1 \leq i,j,k \leq d$ such that for any $u,v,w \in \R^d$, $T: (u,v,w) \mapsto T[u,v,w]$ where
\begin{align*}
	T[u,v,w] = \sum_{1 \leq i,j,k\leq d} T_{ijk} u_i v_j w_k.
\end{align*}
We say $T$ is symmetric if additionally at any $1 \leq i, j, k \leq d$, $T_{ijk} = T_{i'j'k'}$ for all $(i,j,k)$'s permutations $(i',j',k')$. It is then easy to check for symmetric $T$ and any $u \in \R^d$, $T[u,\cdot, \cdot] = T[\cdot, u, \cdot] = T[\cdot, \cdot, u]$ is a symmetric bilinear mapping in $\R^{d \times d}$, and we use $T[u]$ for its matrix representation. $T[u]$ is symmetric.
\end{definition}
For a function $f : \theta \mapsto f(\theta) \in \R$ that is three times continuously differentiable in $\theta$, we denote by $\nabla^3 f(\theta)$ the symmetric tensor where $[\nabla^3 f(\theta)]_{ijk} = \frac{\partial^3 f}{\partial\theta_i \partial\theta_j \partial\theta_k} (\theta)$. We use the norm $\|\nabla^3 f(\theta)\| := \sup_{\|u\|=\|v\|=\|w\|=1} |\nabla^3 f(\theta)[u,v,w]|$. Now we are ready to set up assumptions for uniform asymptotic normality of $\nabla \theta_n$.
\begin{assumption} \label{asmp:if-uniform-clt}
	Let Assumption~\ref{asmp:simple-null-test} hold. Additionally, we have the following.
	\begin{enumerate}[i.]
		\item \emph{(Loss function smoothness).} At any fixed $\theta$, let $\loss_\theta(z)$ be three times continuously differentiable for a.e.\ $z \sim P$. There exists an envelope function $m(z)\in \Lqspace$ such that $\|\nabla \ell_\theta(z)\| \vee \|\nabla^2 \ell_\theta(z)\| \vee \|\nabla^3 \ell_\theta(z)\| \leq m(z)$. By the dominated convergence theorem, this implies $L(\theta)$ and $J_h(\theta)$ are three times differentiable. Assume $\Ltwospace$-seminorm continuity for $\nabla^2 \loss_\theta$ around $\theta_0$,
		\begin{align*}
			\lim_{\delta \downarrow 0} \sup_{\|\theta - \theta_0\| \leq \delta} \|\nabla^2 \loss_{\theta} - \nabla^2 \loss_{\theta_0}\|_\Ltwo  = 0.
		\end{align*}
		\item \emph{(Glivenko-Cantelli and Donsker properties).} Let $\mc{H}_b^p \cdot \mc{J}_r^q$ be Glivenko-Cantelli and $\mc{J}_r^q$ be Donsker.
	\end{enumerate}
\end{assumption}
For the next asymptotic normality statement, define the covariance kernel
\begin{align*}
	V[h] & :=  \nabla^2 L(\theta_0)^{-1}	\nabla J_h(\theta_0), \\
	W[h] & :=  \nabla^2 L(\theta_0)^{-1}	\left(\nabla^2 J_h(\theta_0) - \nabla^3 L(\theta_0) [V[h]]\right) \nabla^2L(\theta_0)^{-1} , \\
	\Sigma[h, h'] & :=   \begin{bmatrix}
		\nabla^2 L(\theta_0)^{-1}  \\
		-\nabla^2 L(\theta_0)^{-1}  \\
		W[h] \\
	\end{bmatrix}^\top \cov \left\{\begin{bmatrix}
	\nabla^2 \loss_{\theta_0} V[h] \\
	h \nabla \loss_{\theta_0} \\
	\nabla \loss_{\theta_0}
	\end{bmatrix}, \begin{bmatrix}
	\nabla^2 \loss_{\theta_0} V[h'] \\
	h' \nabla \loss_{\theta_0} \\
	 \nabla \loss_{\theta_0}
	\end{bmatrix} \right\}  \begin{bmatrix}
	\nabla^2 L(\theta_0)^{-1} \\
	-\nabla^2 L(\theta_0)^{-1} \\
	W[h'] \\
	\end{bmatrix},
\end{align*}
and we then have the following:
\begin{theorem}[Uniform asymptotic normality of $\nabla \theta_n$] \label{thm:if-uniform-clt}
Let Assumption~\ref{asmp:if-uniform-clt} hold. Then for the empirical influence functional $\nabla \theta_n$ in Eq.~\eqref{eqn:local-h-estimate} with the plug-in inverse Hessian estimate $\Omega_n = (P_n [\nabla^2 \loss_{\theta_n}(Z)])^{-1}$, it holds that
\begin{align}
	&\sqrt{n}(\nabla \theta_n[h]-\nabla \theta_0[h])  =  \begin{bmatrix}
		\nabla^2 L(\theta_0)^{-1} \\
		-\nabla^2 L(\theta_0)^{-1} \\
	   W[h] \\
	\end{bmatrix}^\top \cdot \mathbb{G}_n  \left\{\begin{bmatrix}
	\nabla^2 \loss_{\theta_0} V[h] \\
	h \nabla \loss_{\theta_0} \\
	  \nabla \loss_{\theta_0}
	\end{bmatrix} \right\} + o_p(1), \label{eqn:if-empirical-expansion}
\end{align}
where the $o_p(1)$ term is uniform in $\mc{H}_b^p$. In particular, we have asymptotic normality $\sqrt{n}(\nabla \theta_n[h]-\nabla \theta_0[h]) \cd \normal(0, \Sigma[h,h])$ and the uniform convergence to a Gaussian process indexed by $\mc{H}_b^p$
\begin{align*}
	\left\{\sqrt{n}(\nabla \theta_n-\nabla \theta_0)\right\}_{\mc{H}_b^p} \cd \mathbb{G}(0, \Sigma), \qquad \text{in }\ell_\infty(\mc{H}_b^p; \R^d, \|\cdot\|).
\end{align*}
Here $\|\cdot\|$ is the usual Euclidean norm in $\R^d$, and the $\ell_\infty$ topology means for $g, g' : \mc{H}_b^p \to \R^d$, $\|g-g'\|_\infty := \sup_{h \in \mc{H}_b^p} \|g[h] - g'[h]\|$.
\end{theorem}
See its proof in Appendix~\ref{proof:if-uniform-clt}.

\subsection{Confidence sets} \label{sec:confidence-intervals}
Now we are finally ready to describe building confidence sets for the general problem~\eqref{eqn:general-confidence-set-problem} when $$\varphi(P_n, \mc{F}) = \varphi(\nabla\theta_n[\mc{H}_b^p]).$$

The crux of our construction process relies on translating the convergence of $\sqrt{n}(\nabla \theta_n - \nabla \theta_0) \cd \mathbb{G}(\mc{H}_b^p)$ in $\ell_\infty(\mc{H}_b^p)$ into the weak convergence of $\sqrt{n}(\varphi(\nabla\theta_n) - \varphi(\nabla\theta_0))$ to a Gaussian vector through a functional delta method. To serve this purpose, we require the following definition of functional derivative for $\varphi$.

\begin{definition}[Hadamard differentiability] The function $\varphi: \ell_\infty(\mc{H}_b^p; \mathbb{R}^d, \|\cdot\|) \to \R^K$ is Hadamard-differentiable at $\nabla \theta_0$ if there exists a continuous linear mapping $\varphi'_0 :  \ell_\infty(\mc{H}_b^p; \mathbb{R}^d, \|\cdot\|) \to \R^K$ such that for any sequence of real numbers $t_n \to 0$ and $\eta_n \to \eta \in \ell_\infty(\mc{H}_b^p; \mathbb{R}^d, \|\cdot\|)$, it holds
	\begin{align*}
		\frac{\varphi(\nabla \theta_0 + t_n \eta_n) - \varphi(\nabla {\theta_0})}{t_n} \to \varphi'_0(\eta).
	\end{align*}
\end{definition}
We then have the following functional delta method.
\begin{lemma}[Functional delta method~{\cite[Thm.~3.9.4]{VanDerVaartWe96}}] Suppose $\varphi$ is Hadamard-differentiable at $\nabla \theta_0$, and let the assumptions for Theorem~\ref{thm:if-uniform-clt} hold. Then for the Gaussian process $\mathbb{G}(0, \Sigma)$ to which $\sqrt{n}(\nabla \theta_n - \nabla \theta_0)$ converges weakly, we have
\begin{align*}
	\sqrt{n}(\varphi(\nabla\theta_n) - \varphi(\nabla\theta_0)) \cd \varphi_0'(\mathbb{G}(0, \Sigma)).
\end{align*}
\end{lemma}
The functional delta method provides us with two potential strategies for constructing confidence sets for the test function of interest. We can estimate the Gaussian process kernel $\Sigma$ to approximate the limiting law, or we can use the bootstrap method to circumvent the delicate estimating procedure that is often specific to the problem. We will discuss the two strategies in turn.

\begin{example}[Estimation-based confidence sets] In view of Theorem~\ref{thm:if-uniform-clt}, as we derived an explicit formula for the covariance kernel, it is not hard to construct empirical versions of the functionals $V_n[h], W_n[h]$ and the kernel function $\Sigma_n[h,h']$ following the same strategy in our discussion for the simple null hypothesis test in Section~\ref{sec:null-test}.

Instead of figuring out the exact technical details and minimal assumptions, we assume there is a sequence of empirical kernels $\Sigma_n$ such that (i) $\mc{H}_b^p$ is totally bounded and $\|\Sigma_n - \Sigma\|_{\mc{H}_b^p} \cp 0$; (ii) $\Sigma_n$ is uniformly continuous in $\Ltwospace$-seminorm; (iii) for every $\delta_n\downarrow 0$,
\[
  \int_0^{\delta_n}\sqrt{\log N(u,\mc{H}_b^p,d_n)}\,du \cp 0,
  \qquad
  d_n(h,h')^2 := \tr\bigl(\Sigma_n[h,h]+\Sigma_n[h',h']-2\Sigma_n[h,h']\bigr).
\]
For the empirical plug-in kernel, condition (i) holds, for example, when $\mc{Z}$ is compact, the tilts in $\mc{H}_b^p$ are uniformly bounded and equicontinuous on $\mc{Z}$, and the loss satisfies the smoothness and envelope assumptions of Theorem~\ref{thm:if-uniform-clt}.

The first condition (i) provides us with weak convergence of the finite-dimensional distributions of $\mathbb{G}(0,\Sigma_n)$ to those of $\mathbb{G}(0, \Sigma)$. By (ii) and the uniform convergence in (i), $\sup_{\|h-h'\|_2\leq\delta_n}d_n(h,h')\cp 0$ for every $\delta_n\downarrow 0$. Applying Dudley's entropy bound conditional on the data~\citep[Thm.~2.3.8]{GineNi21} with (iii), we obtain
\begin{align*}
	\lim_{\delta \downarrow 0} \limsup_{n \to \infty} \mathbb{P} \left\{\sup_{\|h-h'\|_2 \leq \delta} \|\eta_n[h] - \eta_n[h']\| > \epsilon \right\} = 0.
\end{align*}
This allows us to invoke Theorem~\cite[Thm.~3.7.23]{GineNi21} and conclude that $\mathbb{G}(0,\Sigma_n) \cd \mathbb{G}(0, \Sigma)$ in $\ell_\infty(\mc{H}_b^p)$.

Now, we further assume we have the test function derivative handle $\varphi'_0$. It is then feasible to compute $R_n^{1-\alpha} > 0$ such that $\mathbb{P}(\varphi'_0(\eta_n) \in B_{R_n^{1-\alpha}}(0) \mid P_n) = 1-\alpha$, where $\eta_n \sim \mathbb{G}(0,\Sigma_n)$---either analytically or by Monte Carlo simulation to arbitrary precision. By convergence in law, it is then easy to see $R_n^{1-\alpha} \cp R^{1-\alpha}$, such that $\mathbb{P}(\varphi'_0(\mathbb{G}(0,\Sigma)) \in B_{R^{1-\alpha}}(0)) = 1-\alpha$, and our confidence set of asymptotic significance level $\alpha$ for $\varphi(\nabla \theta_0)$ will exactly be
\begin{align*}
	I_n^{1-\alpha} := \varphi(\nabla \theta_n) + \frac{1}{\sqrt{n}} B_{R_n^{1-\alpha}}(0).
\end{align*}
Of course, the isotropic ball shape in $\R^K$ for the confidence set is not necessary.
\end{example}

The previous estimation-based procedure requires much technical delicacy and, except in the few cases where the set has a closed-form definition, is also difficult sampling-wise. The next bootstrap procedure deals with these drawbacks and provides a simple and universal way to construct confidence sets.

\begin{example}[Bootstrap confidence sets] \label{example:bootstrap}
	We consider the simplest empirical bootstrap (other versions of bootstrap should have similar set construction and theoretical guarantees), where we sample $n$ i.i.d. $\what{Z}_i$'s from the empirical distribution $P_n$ and compute $\nabla\what{\theta}_n$ from their empirical distribution $\what{P}_n$. Suppose the bootstrap analogue of Eq.~\eqref{eqn:if-empirical-expansion} holds uniformly in $h$ with the same leading functions and the bootstrap empirical process $\sqrt n(\what{P}_n-P_n)$. Then, conditionally on the data, we have weak convergence in probability
	\begin{align*}
		\sqrt{n}(\nabla\what{\theta}_n-\nabla\theta_n) \cd \mathbb{G}(0,\Sigma).
	\end{align*}
	The bootstrap delta method now applies to $\varphi$ by Hadamard differentiability at $\nabla\theta_0$~\citep[Thm.~3.9.11]{VanDerVaartWe96}. We can then set $\what{R}_n^{1-\alpha}$ such that $\mathbb{P}(\varphi(\nabla \what{\theta}_n) \in \varphi(\nabla \theta_n) + n^{-1/2}  B_{\what{R}_n^{1-\alpha}}(0) \mid P_n) = 1-\alpha + o_n(1)$, which can also be done by Monte Carlo simulation, defining the confidence sets
	\begin{align*}
		\what{I}_n^{1-\alpha} := \varphi(\nabla \theta_n) + \frac{1}{\sqrt{n}} B_{\what{R}_n^{1-\alpha}}(0).
	\end{align*}
	Note that the bootstrap method does not require direct access to the Hadamard derivative of $\varphi$.
\end{example}

Now we are ready to return to and discuss more formally the motivating RCT setup in Example~\ref{example:rct}.
\begin{corollary} \label{cor:rct} Under the setup of Example~\ref{example:rct}, with $p=P(W=1)\in(0,1)$, we have
	\begin{align*}
		\dot \tau_0[h] & = \frac{1}{p(1-p)} P[h(x)(w-p)(y - x^\top \beta_0 - (w-p)\tau_0 - b_0 )],
	\end{align*}
	and therefore if the distribution $P$ satisfies the conditions of Lemma~\ref{lem:extremal-tilts-general}, any maximizer of $\dot{\tau}_n[h]$ consistently estimates the maximizer of $\dot{\tau}_0[h]$, provided the latter is unique. Under the conditions of Example~\ref{example:bootstrap}, $\what{I}_n^{1-\alpha}$ is an asymptotic $1-\alpha$ confidence set for $\varphi(\dot{\tau}_0)$.
\end{corollary}

\begin{proof}
	It is only instructive to show $\dot \tau_0[h] = \frac{1}{p(1-p)} P[h(x)(w-p)(y - x^\top \beta_0 - (w-p)\tau_0 - b_0 )]$ and the rest follows from the theoretical results we have already established. Note that the population Hessian has the following form
	\begin{align*}
		P \nabla^2 \loss_\theta(z) = P \begin{bmatrix}
			xx^\top & x (w - p) & x\\
			(w - p) x^\top & (w-p)^2 & w-p \\
			x^\top & w-p & 1
		\end{bmatrix} = \begin{bmatrix}
		P[xx^\top] & 0 & P[x]\\
		0 & p(1-p) & 0 \\
		P[x^\top] & 0  & 1
		\end{bmatrix},
	\end{align*}
	where we use that $W$ and $X$ are independent in the completely randomized trial. Taking into account the fact
	\begin{align*}
		\nabla \ell_{\theta_0}(z) = & \begin{bmatrix}
		  -x(y- x^\top \beta_0 - (w-p)\tau_0 - b_0) \\
			-(w-p)(y- x^\top \beta_0 - (w-p)\tau_0 - b_0) \\
			-(y- x^\top \beta_0 - (w-p)\tau_0 - b_0)
		\end{bmatrix},
	\end{align*}
	we see
	\begin{align*}
		\dot\tau_0[h] & = -\left[(P \nabla^2 \loss_\theta(z))^{-1} P[h(x) \nabla \ell_{\theta_0}(z)] \right]_{\tau} \\
		& = \frac{1}{p(1-p)} P[h(x)(w-p)(y - x^\top \beta_0 - (w-p)\tau_0 - b_0 )]
	\end{align*}
	completing the proof.
\end{proof}

%% file: examples.tex
\section{Examples for function classes} \label{sec:examples}

Before presenting concrete examples for classes of tilting functions and loss functions, we introduce some useful simplifying lemmas that would help us to reduce determining the Glivenko-Cantelli or Donsker property of a pairwise product set $\mc{A} \cdot \mc{B}$ to properties of $\mc{A}$ and $\mc{B}$ respectively.

The next lemmas provide conditions for $\mc{A} \cdot \mc{B}$ to be Glivenko-Cantelli or Donsker, and we postpone the proofs to Appendices~\ref{proof:GC-product} and \ref{proof:Donsker-product}.

\begin{lemma} \label{lem:GC-product}
	For function classes $\mc{A}$ and $\mc{B}$ such that $\|P\|_\mc{A}, \|P\|_\mc{B} < \infty$, their pairwise product set $\mc{A} \cdot \mc{B} = \{fg \mid f \in \mc{A}, g \in \mc{B}\}$ is Glivenko-Cantelli in probability, i.e.~$\|P_n - P\|_{\mc{A} \cdot \mc{B}} \cp 0$, if either of the following is true:
	\begin{enumerate}[i.]
		\item $\mc{A}$ is Glivenko-Cantelli with finite uniform covering number (i.e.~Eq.~\eqref{eqn:GC-condition-covering} holds), and $\mc{B} \subseteq \{g \mid \|g\|_\infty \leq M\}$ for some $M > 0$ and $|\mc{B}| < \infty$;
		\item $\mc{A}$ and $\mc{B}$ are Donsker.
	\end{enumerate}
\end{lemma}

\begin{lemma} \label{lem:Donsker-product}
	For function classes $\mc{A}$ and $\mc{B}$ such that $\|P\|_\mc{A}, \|P\|_\mc{B} < \infty$, their pairwise product set $\mc{A} \cdot \mc{B} = \{fg \mid f \in \mc{A}, g \in \mc{B}\}$ is Donsker if any of the following holds:
	\begin{enumerate}[i.]
		\item $\mc{A}$ is Donsker, and $\mc{B} \subseteq \{g \mid \|g\|_\infty \leq M\}$ for some $M > 0$ satisfies $|\mc{B}| < \infty$;
		\item $\mc{A}$ and $\mc{B}$ are Donsker, and $\mc{A}, \mc{B} \subseteq \{g \mid \|g\|_\infty \leq M\}$ for some $M > 0$;
		\item $\mc{A}$ and $\mc{B}$ are Donsker with finite uniform entropy (i.e.~Eq.~\eqref{eqn:Donsker-condition-covering} holds), and their associated envelope functions $F, G$ satisfy $PF^2G^2 < \infty$.
	\end{enumerate}
\end{lemma}

\subsection{Tilting function class $\mc{H}_b^p$}
We begin our discussion on the tilting function class. Although in most of our experiments and applications in Section~\ref{sec:experiments}, we only consider the case of a finite tilting class $|\mc{H}| < \infty$, which will certainly be both Glivenko-Cantelli and Donsker, we give two specific examples that are potentially interesting beyond finite perturbation directions. The first one concerns the renowned complexity measure of VC dimension.

\begin{example}[Vapnik-Chervonenkis (VC) class~{\cite[Lemma~19.15]{VanDerVaart98}}] \label{example:VC-class-functions} For the sample space $\mc{Z}$, consider $\mc{C}$ a collection of subsets of $\mc{Z}$. We say $\mc{C}$ shatters $\{z_1,\dots, z_n\} \subset \mc{Z}$ if for any (one of $2^n$ subsets) $D \subset \{z_1,\dots, z_n\}$, there is some $C \in \mc{C}$ such that $D = C \cap \{z_1, \dots, z_n\}$. The VC index $VC(\mc{C})$ of $\mc{C}$ is the smallest $n$ such that $\mc{C}$ shatters no set of size $n$. If $VC(\mc{C}) < \infty$, we say $\mc{C}$ is a VC class. The tilting function class $\mc{H}_b^p$ is a VC class if the collection of subgraphs $\{\{(z,t): t < h(z)\} \mid h \in \mc{H}_b^p\} \subset 2^{\mc{Z} \times \R}$ is a VC class.

If $\mc{H}_b^p$ is a VC class with an $L^2(P)$ envelope, it is both Glivenko-Cantelli and Donsker.
\end{example}

The next example provides a description of $\mc{H}_b^p$ whose elements are in a Hilbert space, described by a sequence of orthogonal basis functions.

\begin{example}[Elliptical class~{\cite[Thm.~2.10.3 \& Thm.~2.13.2]{VanDerVaartWe96}}] \label{example:elliptical-class} Let $\{f_i\}_{i=1}^\infty$ be a sequence of measurable functions on $\mc{Z}$ with $\sum_{i=1}^\infty Pf_i^2 < \infty$. If $\mc{H} \subset \{h = \sum_{i=1}^\infty c_i f_i \mid \sum_{i=1}^\infty |c_i| \leq 1 \text{ and the series converges pointwise}\}$, $\mc{H}$ is Glivenko-Cantelli; if in addition $Pf_i f_j = 0$ for all $i \neq j$ and $\mc{H} \subset \{h = \sum_{i=1}^\infty c_i f_i \mid \sum_{i=1}^\infty c_i^2 \leq 1 \text{ and the series converges pointwise}\}$, $\mc{H}$ is Donsker.
\end{example}

\subsection{Gradient function class $\mc{G}_r^q$}
In this section we give some specific examples where the gradient function class $\mc{G}_r^q$ is Glivenko-Cantelli or Donsker. We will start from a standard uniform Lipschitz parametric class, and then move to potentially discontinuous gradients. Beyond Lemma~\ref{lem:GC-Donsker-main-conditions}, \citet[Theorems 5.5--5.6]{Koltchinskii97} gives alternative
characterizations to ours that are sufficient to demonstrate
uniform central limit theorems for subgradient processes, but we present ours here as it provides assumptions easier to verify. We first give a simple sufficient condition for $\mc{G}_r^q$ to be a GC class.

\begin{example}[Pointwise compact class~{\cite[Example~19.8]{VanDerVaart98}}] \label{example:gradient-pointwise-compact} Suppose $q \geq 1$, and there is an envelope function $m(z) \in \Lonespace$ such that $\|\nabla \loss_\theta(z)\| \leq m(z)$. For every $z \in \mc{Z}$, $\theta \mapsto \nabla \loss_\theta(z)$ is continuous. Then $\mc{G}_r^q$ is Glivenko-Cantelli.
\end{example}

We will require more regularity on $\mc{G}_r^q$ for it to be Donsker, and one of the standard assumptions for a parametric class is the following uniform Lipschitz condition.

\begin{example}[Lipschitz parametric class~{\cite[Example~19.7]{VanDerVaart98}}] \label{example:Lipschitz-uniform} Suppose for any $\theta_1, \theta_2 \in B_r(\theta_0)$, there exists an integrable function $\dot{m}(z)$ such that
\begin{align*}
	\|\nabla \loss_{\theta_1}(z) - \nabla \loss_{\theta_2}(z) \| \leq \dot{m}(z) \|\theta_1 - \theta_2\|.
\end{align*}
Let $\dot{m}(z) \in L^{q'}(P)$ for $q' \geq 1$, then $\mc{G}_r^q$ is Glivenko-Cantelli; and if $q' \geq 2$, $\mc{G}_r^q$ is Donsker.
\end{example}

Examples~\ref{example:gradient-pointwise-compact} and \ref{example:Lipschitz-uniform} provide easily verifiable assumptions for $\mc{G}_r^q$ to be GC or Donsker. However, both of them require $\nabla \loss_\theta$ to be continuous and in cases such as quantile regression, we need to deal with discontinuous gradients.

We will still assume for every $\theta$, $\nabla \loss_\theta(z)$ exists a.e.\ in $P$; however, the mapping $\theta \mapsto \nabla \loss_\theta(z)$ is not necessarily continuous. For points of $\theta$ when $\loss_\theta$ is not differentiable or only subgradients exist, we assign for the $i$-th coordinate $\nabla \loss_\theta^{(i)}(z)$ an arbitrary value in $$\big[\liminf_{\theta' \to \theta} \nabla \loss_{\theta'}^{(i)}(z), \limsup_{\theta' \to \theta} \nabla \loss_{\theta'}^{(i)}(z)\big].$$ The exact value of assignment does not affect the assumption we will introduce in the following.

\begin{assumption}
	\label{asmp:uniform-smoothness}
	Let $1 \le q' \le q$.
	The class $\mc{G}_r^q$ is $L^{q'}$-H\"{o}lder continuous
	at $\theta \in B_r(\theta_0)$
	if there exist $C < \infty$ and $0 < \alpha \le 1$ such that
	for a rate function $\smoothfunc(\delta) \defeq C \delta^\alpha$,
	\begin{equation*}
		P\Big[\sup_{\norm{\theta - \theta'} \le \delta, \theta' \in B_r(\theta_0)}
		\norm{\nabla \loss_\theta(Z) - \nabla \loss_{\theta'}(Z)}^{q'} \Big]^{1/{q'}} \leq \smoothfunc(\delta)
	\end{equation*}
	for all $\delta \ge 0$. The
	class $\mc{G}_r^q$ is $L^{q'}$-H\"{o}lder continuous if the preceding
	bound holds simultaneously for all $\theta \in B_r(\theta_0)$. Assume $\mc{G}_r^q$ is $L^{q'}$-H\"{o}lder continuous.
\end{assumption}

This assumption does not require $\nabla \loss_\theta(z)$ to be continuous in $\theta$ everywhere, as we shall see very soon. Before presenting examples, we have the following lemma providing the Donsker property under $L^{q'}$-H\"{o}lder continuity. A proof is in Appendix~\ref{proof:subgradient-donsker}.

\begin{lemma}
	\label{lem:subgradient-donsker}
	Let Assumption~\ref{asmp:uniform-smoothness} hold. Then the class $\mc{G}_r^q$ has finite $L^{q'}$-bracketing entropy integral (cf.~Eq.~\eqref{eqn:Donsker-condition-bracketing}). Thus if $q' \geq 1$, $\mc{G}_r^q$ is Glivenko-Cantelli; and if $q' \geq 2$, $\mc{G}_r^q$ is Donsker.
\end{lemma}

It is instructive to continue our working examples of non-differentiable classes of interest to see how they allow application of
Lemma~\ref{lem:subgradient-donsker}. Essentially,
the examples show that we require the data vector $Z$ to have a density.
We develop four examples of increasing complexity: finding medians (using an absolute value loss), robust regression
via quantile-type losses, minimizing norms, and piecewise linear
functions, which are common in structured prediction.

\begin{example}[Absolute values]
	The simplest example is for the one-dimensional absolute values, where we
	wish to estimate a median, so that $\loss_\theta(z) = |\theta - z|$, and $\nabla \loss_\theta$
	corresponds to the sign-process
	\begin{equation*}
		\nabla \loss_\theta(z) = \begin{cases} 1 & \mbox{if~} \theta > z \\
			-1 & \mbox{if} ~ \theta < z \\
			\text{any } s \in [-1, 1] & \mbox{if~} \theta = z.
		\end{cases}
	\end{equation*}
	We state our guarantee as a lemma:
	\begin{lemma}
		\label{lemma:absolute-value-smooth}
		Assume $Z$ has a
		density $f$ with respect to Lebesgue measure, and that
		$\linf{f} = \sup_{z} f(z) < \infty$. Then for any $q' \ge 1$,
		the
		choice $\smoothfunc(\delta) = 2(2 \linf{f} \delta)^{1/q'}$ satisfies
		Assumption~\ref{asmp:uniform-smoothness}.
	\end{lemma}
	\begin{proof}
		Fix $\theta \in \R$ and let $\theta' \ge \theta$. Then
		\begin{equation*}
			|\sign(\theta' - z) - \sign(\theta - z)|
			\le 2\ind\{\theta \le z \le \theta'\},
		\end{equation*}
		and similarly, if $\theta' \le \theta$ then
		$|\sign(\theta' - z) - \sign(\theta - z)| \le 2\ind\{\theta' \le z \le \theta\}$. Thus
		\begin{equation*}
			P\left[\sup_{|\theta' - \theta| \le \delta}
			|\nabla \loss_{\theta'}(Z) - \nabla \loss_\theta(Z)|^{q'} \right]
			\le 2^{q'}P(|\theta - Z| \le \delta)
			= 2^{q'}\int_{\theta - \delta}^{\theta + \delta} f(z) dz.
		\end{equation*}
		Recognize that $\int_{\theta - \delta}^{\theta + \delta} f(z) dz \le
		2 \linf{f} \delta$ and take $q'$-th roots.
	\end{proof}

	Similar guarantees hold for estimating quantiles, where
	losses take the form
	$\loss_\theta(z) = \alpha \hinge{\theta - z} +
	(1 - \alpha) \hinge{z - \theta}$ for $\alpha \in (0, 1)$, which estimates
	the $(1 - \alpha)$-quantile of $Z$, that is, the $\theta$
	satisfying $\P(Z \le \theta) = 1 - \alpha$.
\end{example}

\begin{example}[Quantile and least-absolute-deviation (LAD) regression]
	In quantile and least-absolute-deviation regression, we have
	data $z = (x, y) \in \R^d \times \R$, and for a parameter
	$\alpha \in (0, 1)$, define the loss
	$\loss_\theta(z) = \alpha \hinge{y - \<\theta, x\>}
	+ (1 - \alpha) \hinge{\<\theta, x\> - y}$. In this case,
	if we assume that $Y$ always has a density conditional on $X$,
	then (excepting a measure zero set) we have
	\begin{equation*}
		\nabla \loss_\theta(z) = \nabla \loss_\theta(x,y) = (1 - \alpha)x
		- x \ind \{y \ge \<\theta, x\>\}.
	\end{equation*}
	Let $F_Y(\cdot \mid X)$ denote the conditional c.d.f.\ of $Y$ given
	$X$. Then a calculation completely analogous to that in
	Lemma~\ref{lemma:absolute-value-smooth} shows that for any $q' > 0$,
	we have
	\begin{align*}
	\lefteqn{P\Big[\sup_{\norm{\theta' - \theta} \le \delta}
		\norm{\nabla \loss_\theta(Z) - \nabla \loss_{\theta'}(Z)}^{q'}\Big]} \\
	& \le P\left[\norm{X}^{q'} (F_Y(\<\theta, X\>
	+ \delta \norm{X} \mid X) -
	F_Y(\<\theta, X\> - \delta \norm{X} \mid X))\right]
\end{align*}
	So under the assumption that the c.d.f.\ $F_Y(\cdot \mid X = x)$ is
	Lipschitz (uniformly in $x$) and that $X$ has $q' + 1$ moments, the choice
	$M(\delta) = O\big(\E[\norm{X}^{q' + 1}]^{1/q'}\delta^{1/q'}\big)$ satisfies
	Assumption~\ref{asmp:uniform-smoothness}.
\end{example}

\begin{example}[$\ell_2$-norms]
	In higher dimensions, we may analogize the median by minimizing a norm.
	Consider losses of the form
	$\loss_\theta(z) = \ltwo{\theta - z}$, so that
	\begin{equation*}
		\nabla \loss_\theta (z) = \begin{cases}
			\frac{\theta - z}{\ltwo{\theta - z}} & \mbox{if~} \theta \neq z, \\
			\text{any }s \in B_1(0) & \mbox{if~} \theta = z.
		\end{cases}
	\end{equation*}
	A similar argument to Lemma~\ref{lemma:absolute-value-smooth} gives
	the following sufficient condition for $L^{q'}$-H\"older continuity
	of $\mc{G}_r^q$ in this case.
	\begin{lemma}
		\label{lem:two-norms-smooth}
		Assume $Z$ has a bounded density, and let $q' \ge 1$.
		Then for $\loss_\theta(z) = \norm{\theta - z}$
		the choice $\smoothfunc(\delta) = O(\delta^{d/2q'} + \sqrt{\delta})$
		satisfies Assumption~\ref{asmp:uniform-smoothness}.
	\end{lemma}
	\noindent
	The proof offers limited innovations beyond
	Lemma~\ref{lemma:absolute-value-smooth}, so we defer it to
	Appendix~\ref{proof:two-norms-smooth}.
\end{example}

As a final example, we consider piecewise linear functions,
which frequently arise in more complex prediction problems, such as
predicting structured objects such as matchings, graphs, trees, or rankings.

\begin{example}[Structured prediction]
	Structured prediction problems~\cite{Taskar05, RatliffBaZi06,
		Nowak-VilaBaRu20} arise when we have a label space $\mc{Y}$, such as parse trees or
	rankings, loss $h : \mc{Y} \times \mc{Y} \to \R_+$ so that $h(y, \what{y})$
	measures the error in predicting $\what{y}$ instead of a true label $y$, and
	a feature mapping $\phi : \mc{X} \times \mc{Y} \to \R^d$; the goal is to
	find parameters $\theta$ such that $\<\theta, \phi(x, y)\> \ge \<\theta,
	\phi(x, \what{y})\> + h(y, \what{y})$ for all $\what{y}$ on example
	pairs $(x, y)$, giving piecewise linear loss
	\begin{equation*}
		\loss_\theta(x, y) \defeq \max_{\what{y} \in \mc{Y}}
		\left(h(y, \what{y}) + \<\phi(x, \what{y}) - \phi(x, y), \theta\>\right).
	\end{equation*}
	More abstractly, we can consider any collection of piecewise linear functions,
	indexed by a finite set $A$, where
	\begin{equation}
		\label{eqn:piecewise-linear}
		\loss_\theta(z) = \max_{a \in A} \{\<\phi_a(z), \theta\> + h_a(z)\}.
	\end{equation}
	Defining the maximizing sets
	\begin{equation*}
		A(\theta, z) \defeq \argmax_{a \in A} \{\<\phi_a(z), \theta\> + h_a(z)
		\}
	\end{equation*}
	we see that
	\begin{equation*}
		\nabla \loss_\theta(z) \in \conv\left\{\phi_a(z) \mid a \in A(\theta, z)\right\}.
	\end{equation*}

	In this case, we can again develop an $L^{q'}$-H\"{o}lder continuity result
	under appropriate conditions on the data $Z$. In particular, we assume we
	have a bounding function $\lipobj : \mc{Z} \to \R$ such that $\max_{a \in
		A} \norm{\phi_a(z)} \le \lipobj(z)$ for each $z$. We also assume that
	the data $Z$ are sufficiently noisy (relative to this scale $\lipobj$)
	that for some $C$ and $\beta > 0$,
	\begin{equation}
		\label{eqn:piecewise-linear-uniqueness}
		P\left(|\<\phi_a(Z), \theta\> + h_a(Z) - \<\phi_{a'}(Z), \theta\>
		- h_{a'}(Z)| \le \lipobj(Z) \delta \right) \le C \delta^\beta
	\end{equation}
	for all $\delta > 0$ and $a \neq a'$. In the structured prediction
	example, such a condition arises from an assumption that
	for the independent variables $X$ in the pairs $(X, Y)$,
	$\<\phi(X, y) - \phi(X, Y), \theta\>$ and
	$\<\phi(X, y') - \phi(X, Y), \theta\>$ have a joint density
	that is not concentrated for each pair $y \neq y'$.
	We can state this as a lemma.
	\begin{lemma}
		\label{lemma:piecewise-linear}
		Let the condition~\eqref{eqn:piecewise-linear-uniqueness} hold
		at the point $\theta$ and assume that $P[\lipobj^{q' + \gamma}(Z)] < \infty$
		for some $\gamma > 0$. Then
		the functions~\eqref{eqn:piecewise-linear} are $L^{q'}$-H\"{o}lder at $\theta$ with bounding function
		$\smoothfunc(\delta) = O(\delta^{\frac{\beta \gamma}{q'(q' + \gamma)}})$.
	\end{lemma}
	See Appendix~\ref{sec:proof-piecewise-linear} for its proof.
\end{example}

%% file: experiments.tex
\section{Numerical experiments} \label{sec:experiments}

We test our theory and methodology with three experiments: (i) tilts on one or two intervals in a
simulated mean estimation problem, (ii) age-interval tilts in logistic regression on the Pima diabetes data,
and (iii) class tilts in multinomial logistic regression on CIFAR-10 with pretrained ResNet18 features.
Code is available in the \href{https://github.com/Moriartycc/population-influence-functional-by-local-tilts}{public repository}.

\subsection{Simulated mean estimation: extremal tilts}

We begin with a toy example of mean estimation from simulated data. In this case, we can assess the explicit population
$\varphi$-extremal tilts explicitly and evaluate bootstrap coverage. We draw $(X_i, Y_i)$ independently for $i=1,\dots,n$
with $Y_i=X_i^2$ and $X_i$ i.i.d.\ with density $p(x) \propto |x|$ on $[-\kappa, 1]$, for some $0 < \kappa < 1$. For the squared loss $\ell_\theta(z)=(y-\theta)^2$, the population minimizer is
\begin{align*}
	\theta_0 & = \E[X^2] = \int_{-\kappa}^1 \frac{2|x|^3}{1+\kappa^2} dx = \frac{1+\kappa^4}{2(1+\kappa^2)}.
\end{align*}

Consider the tilting function class on $\mc{X} = [-\kappa,1]$ such that $\mc{H}_\gamma^1 = \mc{H}_{\gamma, 1}^1 \cup \mc{H}_{\gamma, 2}^1$ consisting of indicator functions of one or two intervals. To be specific,
\begin{align*}
	\mc{H}_{\gamma, 1}^1 &:= \{h=\ind\{[a,b]\} \mid -\kappa \leq a \leq b \leq 1, Ph(Z) \leq \gamma\}, \\
	\mc{H}_{\gamma, 2}^1 &:= \{h=\ind\{[a,b] \cup [c,d]\} \mid -\kappa \leq a \leq b < c \leq d \leq 1, Ph(Z) \leq \gamma\}.
\end{align*}
As a remark, we move the left endpoint slightly inward ($\kappa<1$) because at $\kappa=1$ the two tails tie for the one-interval maximum, giving it a nonlinear directional derivative that precludes the usual functional delta method.  We consider the following $\varphi$-extremal tilts, by collecting the maximal influence over one and two intervals in the statistic
\begin{align*}
	\varphi(\nabla \theta_0) = \varphi_\gamma(\nabla \theta_0) := \begin{bmatrix}
		\max_{h \in \mc{H}_{\gamma, 1}^1} \nabla \theta_0[h] \\ \max_{h \in \mc{H}_{\gamma, 2}^1} \nabla \theta_0[h]
	\end{bmatrix}.
\end{align*}
We explain how we explicitly compute the extremal tilts. Since $\nabla\theta_0[h]=P[h(X)(X^2-\theta_0)]$, a single interval attains its maximum on the right tail. With two intervals, we recover the maximizing tilt by taking the largest values of $X^2$ until we exhaust the mass budget or reach $X^2=\theta_0$. Thus
\begin{align*}
	\argmax_{h \in \mc{H}_{\gamma, 1}^1} \nabla \theta_0[h] &\ni \ind\{[\alpha(\gamma), 1]\}, \qquad
	\argmax_{h \in \mc{H}_{\gamma, 2}^1} \nabla \theta_0[h] \ni \ind\{[-\kappa, -\wt{\beta}(\gamma)] \cup [\beta(\gamma), 1]\},
\end{align*}
with cutoffs
\begin{align*}
	\alpha(\gamma) & =  \sqrt{\max\{\theta_0,\,1-(1+\kappa^2)\gamma\}},\\
	\beta(\gamma) & = \sqrt{\max\{\alpha(\gamma)^2,\,(1+\kappa^2)(1-\gamma)/2\}},
	\qquad \wt{\beta}(\gamma) = \min\{\kappa,\beta(\gamma)\}.
\end{align*}
Note that for the two interval case, the left interval has positive mass precisely when $\beta(\gamma)<\kappa$. Integrating $x^2-\theta_0$ over the maximizing intervals allows us to evaluate $\varphi_\gamma$ at extremal tilts.

\begin{figure}[ht!]
  \centering
  \begin{minipage}[t]{.485\linewidth}
    \centering
    \includegraphics[width=\linewidth]{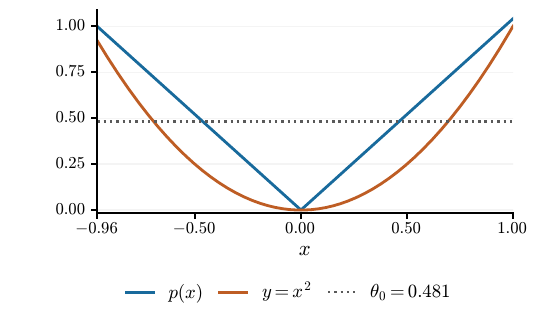}
    \par\vspace{.1em}
    \parbox{\linewidth}{\centering \footnotesize \textbf{(a)} Population distribution and the minimizer.}
  \end{minipage}\hfill
  \begin{minipage}[t]{.485\linewidth}
    \centering
    \includegraphics[width=\linewidth]{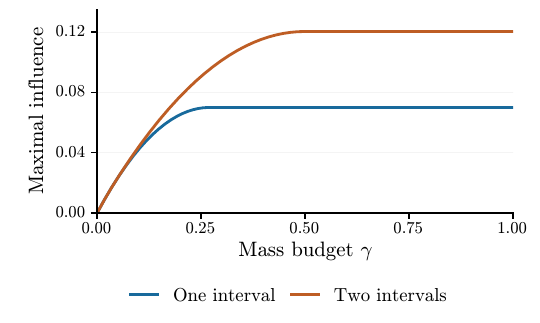}
    \par\vspace{.1em}
    \parbox{\linewidth}{\centering \footnotesize \textbf{(b)} Population $\varphi$-maxima for one and two intervals.}
  \end{minipage}

  \par\vspace{.7em}
  \begin{minipage}[t]{.485\linewidth}
    \centering
    \includegraphics[width=\linewidth]{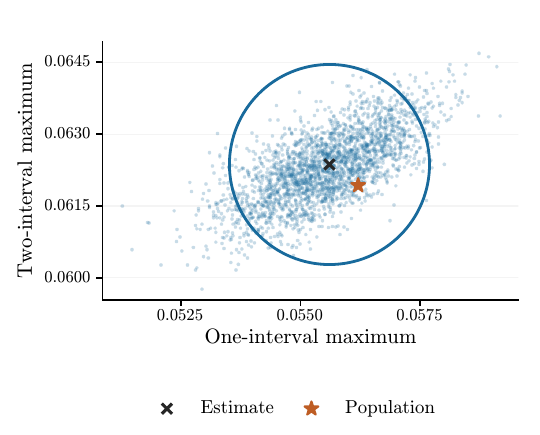}
    \par\vspace{.1em}
    \parbox{\linewidth}{\centering \footnotesize \textbf{(c)} Bootstrap confidence set at $n=2{,}500$, $\gamma=0.15$.}
  \end{minipage}\hfill
  \begin{minipage}[t]{.485\linewidth}
    \centering
    \includegraphics[width=\linewidth]{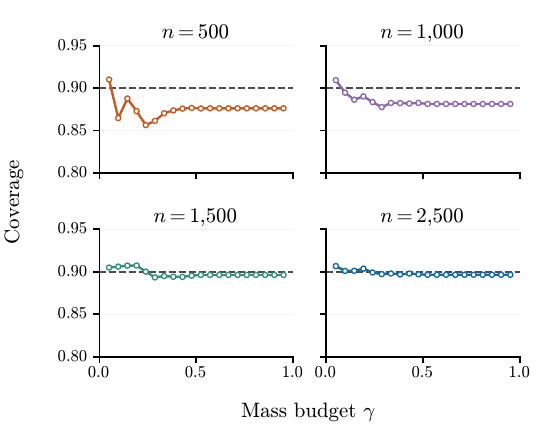}
    \par\vspace{.1em}
    \parbox{\linewidth}{\centering \footnotesize \textbf{(d)} Empirical coverage at nominal level $90\%$.}
  \end{minipage}

  \par\vspace{.5em}
  \caption{Extremal tilts for mean estimation at $\kappa=0.96$. Each joint $90\%$ confidence set uses $n$ bootstrap resamples of size $n$. For panel~(d), we run $10{,}000$ independent Monte Carlo repetitions at each $n$. Within each repetition, we use the same sample and resamples for all $20$ equally spaced $\gamma$ from $0.05$ to $0.95$.}
  \label{fig:mean-estimation}
\end{figure}

In the first row of Figure~\ref{fig:mean-estimation}, we show the case of population behaviors when $\kappa=0.96$. In the
second row, we construct the confidence sets for $\varphi_\gamma$ following the bootstrap procedure in Example~\ref{example:bootstrap}.
Note that $\nabla \theta_n [h] = P_n h(X)(X^2 - P_nX^2)$, and $\nabla \what{\theta}_n [h] = \what{P}_n h(X)(X^2 - \what{P}_nX^2)$.
We use the empirical budget, i.e.\ maximizing over intervals satisfying $P_nh\leq\gamma$ in the original sample and $\what{P}_nh\leq\gamma$ in each bootstrap resample.

We observe our bootstrap confidence set coverage converges to the nominal level as $n$ grows. For example, in Figure~\ref{fig:mean-estimation}.(d), at $\gamma=0.95$, coverage is $87.63\%$, $88.14\%$, $89.62\%$, and $89.64\%$ for $n=500$, $1{,}000$, $1{,}500$, and $2{,}500$, respectively.

\subsection{Diabetes database: age-interval tilts}
For our second experiment, we revisit the Pima Indians diabetes database, originally from the National Institute of Diabetes and Digestive and Kidney Diseases~\cite{SmithEvDiKnJo88}. The objective of the dataset is to diagnostically predict whether or not a patient has diabetes, based on certain diagnostic measurements included in the dataset. All patients in the database are females at least 21 years old of Pima Indian heritage.

The database consists of data from $n=768$ patients, with a total of eight medical predictor variables: the number of pregnancies the patient has had, plasma glucose concentration, blood pressure, and so on. The outcome is a zero-one variable $y_i$ indicating whether the $i$-th patient has diabetes (positive being $1$) or not (negative being $0$). The dataset has missing entries, and for simplicity, we impute the dataset by the sample median of the corresponding predictor among all other patients with a recorded value; we also standardize all prediction variables, forming the covariate $x_i \in \R^8$. We treat zeros in the five physiological measurements as missing and keep preprocessing fixed in all refits. We use the $\ell_2$ regularized logistic regression to fit the data, with the parameter $\theta = (b, \beta)$ where $b \in \R, \beta \in \R^8$. The loss function is then for $z=(x,y)$,
\begin{align*}
	\loss_\theta (z) = \log(1 + \exp(-(2y-1)(b + x^\top \beta))) + \frac{\lambda}{2n} \|\theta\|^2.
\end{align*}

In this experiment, we will investigate distribution shifts on age intervals $[a,b]$ and their influence on \textit{classification} and \textit{calibration}, following the primary interests of binary classification raised by~\citet{ChengAsDu26} in the context of label aggregation. In particular, we consider the tilting function class
\begin{align*}
	\mc{H}_{\gamma}^1 &:= \{h=\ind\{\text{age} \in [a,b]\} \mid P h(Z) \leq \gamma\}.
\end{align*}
Let the (local) angular and radial sensitivity statistics (let $u_0 = \theta_0 / \norm{\theta_0}$) be
\begin{align*}
	\varphi_h(\nabla \theta_0) := \frac{1}{\norm{\theta_0}}
	\begin{bmatrix}
		\norm{\nabla \theta_0[h] - \<\nabla \theta_0[h], u_0 \> u_0} \\[2pt]
		\bigl|\<\nabla \theta_0[h], u_0 \>\bigr|
	\end{bmatrix},
\end{align*}
as they measure the projection of $\nabla \theta_0[h] / \|\theta_0\|$ onto $\mathrm{span}\{\theta_0\}^\perp$ and $\mathrm{span}\{\theta_0\}$ respectively. We explain their connection to the classification error and calibration errors considered in~\citet{ChengAsDu26}. Here the primary quantities of interest are $\|u(h) - u_0\|$ and $\big|\|\theta(h)\|-\|\theta_0\|\big|/\|\theta_0\|$, with $u(h) = \theta(h) / \|\theta(h)\|$. The first error (the angular error) measures the change in the coefficient direction that determines the classification rule, and the second error (the radial error) measures the relative change in the coefficient norm, which sets the scale of the fitted log odds. It is then an algebraic exercise to verify that locally we have
\begin{align*}
	\lim_{t \downarrow 0} \frac{1}{t} \begin{bmatrix}
		\|u(th) - u_0\| \\[5pt]
		\dfrac{\bigl|\,\|\theta(th)\| - \|\theta_0\|\,\bigr|}{\norm{\theta_0}}
	\end{bmatrix} = \varphi_h(\nabla \theta_0).
\end{align*}

\begin{figure}[!ht]
	\centering
  \begin{minipage}[t]{.485\linewidth}
    \centering
    \includegraphics[width=\linewidth]{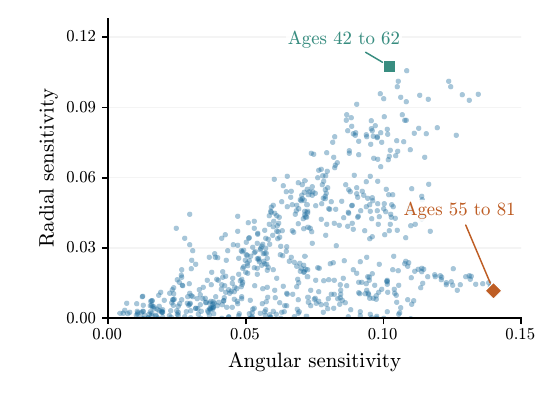}
    \par\vspace{.1em}
    \parbox{\linewidth}{\centering \footnotesize \textbf{(a)} Angular and radial sensitivities by age interval.}
  \end{minipage}\hfill
  \begin{minipage}[t]{.485\linewidth}
    \centering
    \includegraphics[width=\linewidth]{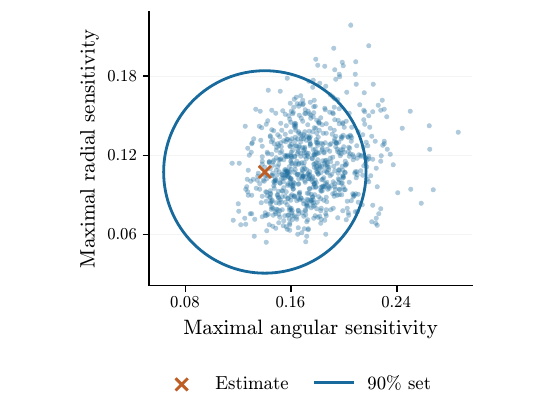}
    \par\vspace{.1em}
    \parbox{\linewidth}{\centering \footnotesize \textbf{(b)} Joint confidence set for the maximal sensitivities.}
  \end{minipage}

  \par\vspace{.7em}
  \includegraphics[width=\linewidth]{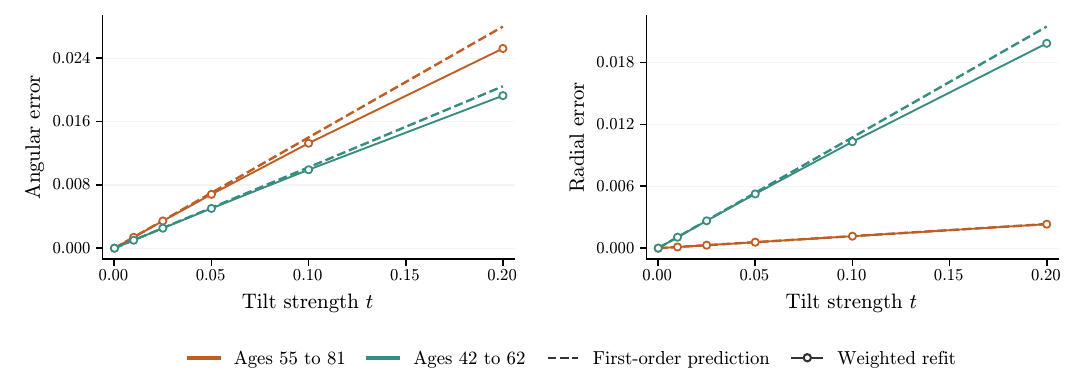}
  \par\vspace{.1em}
  \parbox{\linewidth}{\centering \footnotesize \textbf{(c)} Angular error (left) and radial error (right) for the two maximizing intervals.}
  \par\vspace{.5em}
	\caption{Age-interval tilts on the Pima diabetes data. Panel~(b) shows a bootstrap confidence set for the extremal angular and radial sensitivities at nominal coverage $90\%$, centered at $\varphi_\gamma(\nabla \theta_n)$ (cross), with $n=768$ dots representing $n$ independent bootstrapped estimates $\varphi_\gamma(\nabla \what{\theta}_n)$.} \label{fig:pima-indians-bootstrap}
\end{figure}

Our numerical results are in Figure~\ref{fig:pima-indians-bootstrap}. We set $\lambda = 1/8$ and $\gamma = 0.2$ for estimating the extremal angular and radial sensitivities. The estimates indicate that the age group $42 \leq \mathrm{age} \leq 62$ induces the largest radial sensitivity, while the group $55 \leq \mathrm{age} \leq 81$ induces the largest angular sensitivity. Let the extremal statistic be
\begin{align*}
	\varphi_\gamma(\nabla \theta_0) := \frac{1}{\norm{\theta_0}}
	\begin{bmatrix}
		\displaystyle\max_{h \in \mc{H}_{\gamma}^1} \norm{\nabla \theta_0[h] - \<\nabla \theta_0[h], u_0 \> u_0} \\[5pt]
		\displaystyle\max_{h \in \mc{H}_{\gamma}^1} \bigl|\<\nabla \theta_0[h], u_0 \>\bigr|
	\end{bmatrix}.
\end{align*}
In Figure~\ref{fig:pima-indians-bootstrap}.(b), we show a bootstrap confidence set for $\varphi_\gamma (\nabla \theta_0)$ at nominal coverage $1-\alpha = 0.9$, and in Figure~\ref{fig:pima-indians-bootstrap}.(c) we show that the first-order predictions closely track the angular and radial errors of the refits with weights $(1+th(Z_i))/(1+tP_nh)$ for small $t$, corroborating our methodology of estimating and inferring directly on the influence functional.

\subsection{CIFAR-10 transfer learning: class tilts}
In our third experiment, we revisit the original CIFAR-10~\cite{Krizhevsky09} dataset. We take the training set with $5,000$ images of $32 \times 32$ pixels from each of $k=10$ classes (with labels belonging to one of ``plane'', ``car'', ``bird'', ``cat'', ``deer'', ``dog'', ``frog'', ``horse'', ``ship'' or ``truck''), totaling $n = 50,000$ images. Taking a pretrained ResNet18 model~\cite{HeZhReSu16}, we use the frozen second-to-last layer $\wb{x}_i = \Phi(x_i) \in \R^{d}$ as our feature mapping, with $d = 512$. Then the dataset consists of feature-label pairs $z = (x, y) \in \R^d \times [k]$, and we perform a multinomial logistic regression with the loss function (without the intercept term)
\begin{align*}
	\loss_\theta (z) = \sum_{i=1}^k \ind \{y = i\} \cdot \left\{ -x^\top \theta_i + \log\left(\sum_{j=1}^k \exp(x^\top \theta_j)\right)  \right\}+ \frac{\lambda}{2n} \sum_{i=1}^k\|\theta_i\|^2,
\end{align*}
where $\lambda=1/8$ and the parameter $\theta = [\theta_1, \dots, \theta_k] \in \R^{d \times k}$.

\begin{figure}[!ht]
  \centering
  \begin{minipage}[t]{.485\linewidth}
    \centering
    \includegraphics[width=\linewidth]{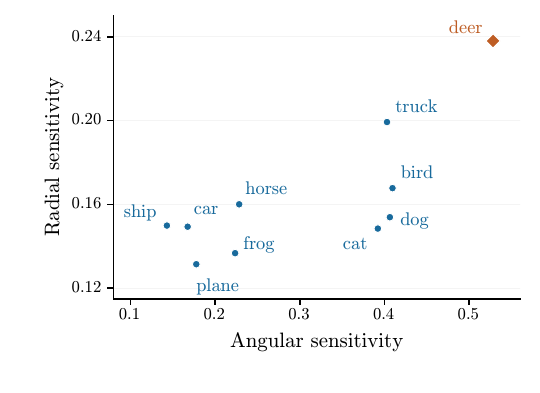}
    \par\vspace{.1em}
    \parbox{\linewidth}{\centering \footnotesize \textbf{(a)} Angular and radial sensitivities by class.}
  \end{minipage}\hfill
  \begin{minipage}[t]{.485\linewidth}
    \centering
    \includegraphics[width=\linewidth]{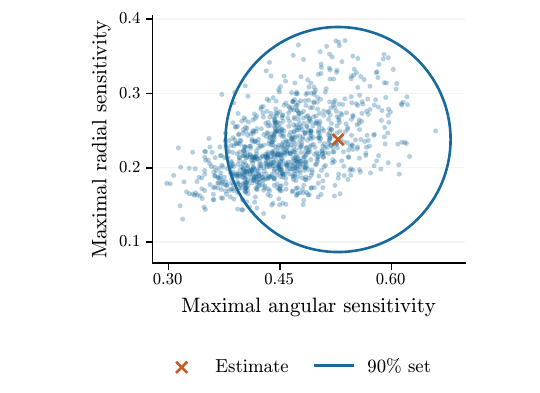}
    \par\vspace{.1em}
    \parbox{\linewidth}{\centering \footnotesize \textbf{(b)} Joint confidence set for the maximal sensitivities.}
  \end{minipage}

  \par\vspace{.7em}
  \begin{minipage}[t]{.485\linewidth}
    \centering
    \includegraphics[width=\linewidth]{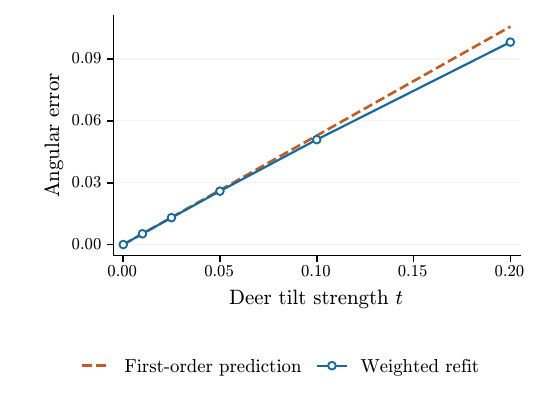}
    \par\vspace{.1em}
    \parbox{\linewidth}{\centering \footnotesize \textbf{(c)} Angular error under the deer tilt.}
  \end{minipage}\hfill
  \begin{minipage}[t]{.485\linewidth}
    \centering
    \includegraphics[width=\linewidth]{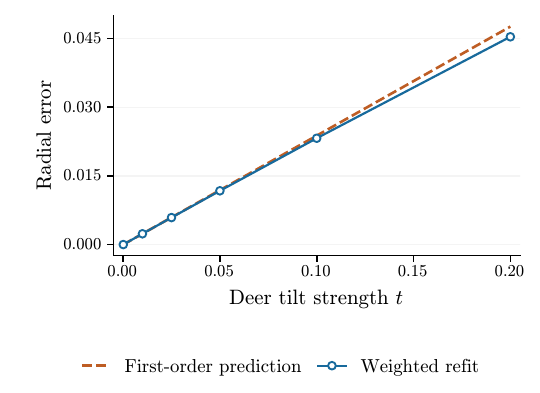}
    \par\vspace{.1em}
    \parbox{\linewidth}{\centering \footnotesize \textbf{(d)} Radial error under the deer tilt.}
  \end{minipage}
  \par\vspace{.5em}
  \caption{Class tilts on CIFAR-10. For panel~(b), we draw $1{,}000$ bootstrap samples of $n=50{,}000$ images with replacement, refit the classifier, and maximize each sensitivity over the ten classes in each sample. The circle gives the nominal $90\%$ joint confidence set around the full-sample estimate (cross).}
  \label{fig:cifar10-estimation}
\end{figure}

In this dataset, we consider group distribution shift for the $k$ individual classes, namely
\begin{align*}
	\mc{H} &:= \{h_i=\ind\{y = i\} \mid i \in [k]\}.
\end{align*}
Similar to the Pima Indians diabetes database, we define the multiclass local (aggregated) angular and radial sensitivity statistic
\begin{align*}
	\varphi_h(\nabla \theta_0) := \frac{1}{\sqrt{k}}\sum_{i=1}^k
	\frac{1}{\norm{(\theta_0)_i}}
	\begin{bmatrix}
		\norm{(\nabla \theta_0[h])_i-\<(\nabla \theta_0[h])_i,(u_0)_i\>(u_0)_i} \\[3pt]
		\bigl|\<(\nabla \theta_0[h])_i,(u_0)_i\>\bigr|
	\end{bmatrix},
\end{align*}
where $(u_0)_i=(\theta_0)_i/\norm{(\theta_0)_i}$. The statistic measures the aggregating effects on classification and calibration shifts from the $k$ multinomial logistic parameters.

We estimate these statistics for the $k$ group shifts, with experiment results shown in Figure~\ref{fig:cifar10-estimation}. In the full training sample, the ``deer'' images induce the largest angular and radial sensitivities ($0.528$ and $0.238$, respectively). We again verify that for small $t$, the angular and radial errors of the refits with weights $(1+th)/(1+t/k)$ closely track their first-order predictions.

%% file: discussion.tex
\section{Discussion}

Our methods by studying the influence functional serve as only the initial step to quantify population robustness. The knowledge we have from tilting functions, providing many favorable statistical guarantees, is still local at best. It is of great interest to ask next how we can generalize our findings to nonlocal distribution shifts, i.e. when $\|h\|=O(1)$. Computing the influence functional can also be expensive as it involves approximating the inverse Hessian at $\theta_0$, which can be infeasible in very large machine learning models. It will be interesting to develop an efficient algorithm to estimate the influence functional $\nabla \theta_0$. Finally, how to employ the knowledge from the robustness quantification to guide the data collection process and online learning remains another interesting direction to explore.

On the bright side, our approach also sheds light on protecting datasets from harmful data poisoning, protecting sensitive information and minority groups in datasets, as well as detecting distribution shifts in the real world. Although distribution shifts serve more as means instead of ends in our paper, our work also shows potential in addressing the impact of distribution shifts in modern machine learning. Practitioners seek to produce and procure a model that can generalize, and one potential setback that it could face after publishing is the failure to generalize to distribution shifts. Intriguingly, empirical findings on large datasets such as CIFAR-10 and ImageNet~(\citet{RechtRoScSh19}) suggest that accuracies on the new test sets were lower but varied approximately linearly with the original accuracies across models. This regularity motivates a related question: how does a fitted parameter change under a specified population tilt? Our influence functional describes that change to first order. Our methodology, capable of testing stability along specific shift directions, can be potentially helpful in quantifying effects of distribution shifts in real life and explaining model stability, instead of a worst-case guarantee under arbitrary shifts. In particular, being able to identify the most influential shift direction will also be meaningful in downstream procurement, and may serve as guidance for model retraining. It would be interesting to see more follow-up empirical works adopting this method.

%% file: GC-Donsker.tex
\section{Background on empirical processes} \label{appendix:background}

In the paper, we delve into finite-sample analysis, and the behavior of the empirical measure $P_n$ and the empirical process $\mathbb{G}_n$ indexed by a function class $\mc{F}$. It is of our crucial interest to quantify consistency of statistical estimation and uncertainty in inference. These boil down to establishing uniform convergence and weak convergence analyses, and often in the form of a uniform law of large numbers
\begin{subequations}
	\begin{align} \label{eqn:def-GC}
		\|P_n - P\|_{\mc{F}} \to 0, \qquad \text{in (outer) probability or almost surely,}
	\end{align}
	or in the form of a uniform central limit theorem (given the assumption that $\sup_{f \in \mc{F}} |f(z)-Pf| < \infty$ for every $z \in \mc{Z}$)
	\begin{align} \label{eqn:def-Donsker}
		\mathbb{G}_n = \sqrt{n}(P_n - P) \cd \mathbb{G}(\mc{F}), \qquad \text{in }\ell_\infty(\mc{F})
	\end{align}
\end{subequations}
where $\mathbb{G}$ is a Gaussian process indexed by $\mc{F}$, and is a tight Borel measurable element in $\ell_\infty(\mc{F})$. Following the cornerstone work of \citet{VanDerVaartWe96}, we introduce some key concepts that will be important in the following. We say the function class $\mc{F}$ is $P$-Glivenko-Cantelli (GC) if Eq.~\eqref{eqn:def-GC} holds, and $P$-Donsker (Donsker) if Eq.~\eqref{eqn:def-Donsker} holds. To have GC or Donsker properties, the function class $\mc{F}$ should have ``low complexity'', and a useful way to measure the size of $\mc{F}$ is through covering numbers and entropy.

\begin{definition}[Covering numbers, bracketing numbers and entropy] Suppose $(\mc{F}, \|\cdot\|)$ is a normed space. Let the covering number $N(\epsilon, \mc{F}, \|\cdot\|)$ denote the minimal number of balls $B_\epsilon(f) := \{g \in \mc{F} \mid \|g - f\| \leq \epsilon\} $ to cover $\mc{F}$, and the bracketing number $N_{[\,]}(\epsilon, \mc{F}, \|\cdot\|)$ be the minimal number of brackets $B_{\epsilon}[l,u]:= \{g \in \mc{F} \mid l \leq g \leq u, \|u - l\| \leq \epsilon\} $ to cover $\mc{F}$. We call the logarithms of the above quantities entropy of $\mc{F}$.

\end{definition}

The next result gives relatively simple conditions for Glivenko-Cantelli and Donsker properties. The proofs are based on symmetrization and chaining arguments.

\begin{lemma}[Ch.~2 of \citet{VanDerVaartWe96}] \label{lem:GC-Donsker-main-conditions} $\mc{F}$ is GC if either
	\begin{subequations}
		\begin{align} \label{eqn:GC-condition-bracketing}
			N_{[\,]}(\epsilon, \mc{F}, \|\cdot\|_{\Lonespace}) < \infty, \quad\text{for all }\epsilon > 0,
		\end{align}
		or there exists an envelope function $F$ such that $\sup_{f \in \mc{F}} |f(z)| \leq F(z)$, $PF < \infty$ and for all measures $Q$ on $\mc{Z}$ such that $QF<\infty$,
		\begin{align} \label{eqn:GC-condition-covering}
			\sup_Q N(\epsilon \|F\|_{L^1(Q)}, \mc{F}, \|\cdot\|_{L^1(Q)}) < \infty, \quad\text{for all }\epsilon > 0.
		\end{align}
		For the Donsker property of $\mc{F}$, we consider the entropy integrals. It is Donsker if either
		\begin{align} \label{eqn:Donsker-condition-bracketing}
			\int_0^\infty \sqrt{\log N_{[\,]}(\epsilon, \mc{F}, \|\cdot\|_{\Ltwospace})} d\epsilon < \infty,
		\end{align}
		or there exists an envelope function $F$  with $PF^2 < \infty$ and for all measures $Q$ on $\mc{Z}$ such that $QF^2 < \infty$,
		\begin{align} \label{eqn:Donsker-condition-covering}
			\int_0^\infty \sup_Q \sqrt{\log N(\epsilon \|F\|_{L^2(Q)}, \mc{F}, \|\cdot\|_{L^2(Q)})}d \epsilon < \infty.
		\end{align}
	\end{subequations}
\end{lemma}
We point out that these are only sets of sufficient conditions for $\mc{F}$ to be GC or Donsker. Some other more special structured classes also preserve such properties through different complexity quantifiers, including in VC classes and elliptical classes. We refer the readers to \citet{VanDerVaartWe96} for details.

%% file: proof-population-perturbations.tex
\section{Proofs for Section~\ref{sec:population}}

\subsection{Proof of Theorem~\ref{thm:smooth-expand}} \label{proof:smooth-expand}

The following is a robust inverse function theorem, which slightly extends the result in \citet[Thm~3G.3]{DontchevRo14}. It essentially says that if $F^{-1}$ admits a single-valued localization, then so does the perturbed map $(g+F)^{-1}$ under small Lipschitz perturbations $g$. Moreover, the neighborhoods in the definition of the localizations can be made uniform with respect to all such $g$.

\begin{lemma}[Stable inverse function theorem]\label{lem:inverse_func_thm}
	Consider a set-valued map $F\colon \R^d\rightrightarrows \R^m$ and a point $\bar x$ satisfying $0\in F(\bar x)$. Suppose that $F^{-1}$ admits a single-valued localization around  $(0,\bar x)$: there exist $\epsilon, \delta>0$ such that the map
	$$\sigma(y):=F^{-1}(y)\cap B_{\delta}(\bar x)\qquad \textrm{is single-valued and } M_{\sigma}{\rm -Lipschitz ~on}~ B_{\epsilon}(0).$$
	Let $g\colon  \R^d\to \R^m$ be a map satisfying $g(B_{r}(\bar x))\subset B_{\epsilon/2}$ for some $r\in (0,\delta)$, and suppose that $g$ is $M_g$-Lipschitz continuous on $B_{r}(\bar x)\cap {\rm dom}~F$.
	Define the perturbed solution map $\phi\colon B_{\epsilon/2}\rightrightarrows B_r(\bar x)$ by
	$$\phi(y):= (g+F)^{-1}(y)\cap B_{r}(\bar x).$$
	Then the following are true under the assumption $M_g M_\sigma<1$.
	\begin{enumerate}
		\item\label{it1} {\bf (Uniqueness and regularity)}
		The map $\phi$ is at most single-valued and Lipschitz continuous on $B_{\epsilon/2}\cap {\rm dom}~ \phi$ with constant $\frac{M_{\sigma}}{1-M_{\sigma}M_{g}}$.
		\item\label{it2}  {\bf (Existence)} If in addition ${\rm gph}~ F$ is closed and $\frac{M_{\sigma}(\epsilon/2+\|g(\bar x)\|)}{1-M_{\sigma}M_g}< r$, then the map $\phi$ is single-valued and Lipschitz continuous on $B_{\epsilon/2}$ with constant $\frac{M_{\sigma}}{1-M_{\sigma}M_{g}}$.
		Moreover, the estimate holds:
		$$\|\phi(0)-\bar x\|\leq \frac{M_{\sigma}\|g(\bar x)\|}{1-M_{\sigma}M_g}.$$
	\end{enumerate}
\end{lemma}

\begin{proof}
	We prove uniqueness and regularity first. Consider two points $y_i\in B_{\epsilon/2}$ and $x_i\in \phi(y_i)$ for $i=1,2$. Noting the inclusions $y_i\in (g+F)(x_i)$, we deduce
	\begin{align*}
		\|x_1-x_2\|=\|\sigma(y_1-g(x_1))-\sigma(y_2-g(x_2))\|&\leq M_{\sigma}\|y_1-y_2-(g(x_1)-g(x_2))\|\\
		&\leq
		M_{\sigma} \|y_1-y_2\|+M_{\sigma}M_{g}\|x_1-x_2\|,
	\end{align*}
	Rearranging gives
	$\|x_1-x_2\|\leq \frac{M_{\sigma}}{1-M_{\sigma}M_{g}}\|y_1-y_2\|$, as claimed. In particular, we may set $y_1=y_2$ and deduce $x_1=x_2$, thereby verifying that $\phi$ is at most single-valued on $B_{\epsilon/2}$.

	Next, we prove existence.
	Fix $y\in B_{\epsilon/2}(0)$ and define the map $\Phi(x)=\sigma(y-g(x))$ on ${\rm dom}~ F\cap B_r(\bar x)$. Clearly $\Phi$ is Lipschitz continuous with constant $M_{\sigma}M_g$ and its fixed points $x\in B_r(\bar x)$ solve the system $y\in g(x)+F(x)$. Set $x_0=\bar x$ and consider the sequence $x_{t+1}=\Phi(x_t)$ defined for all $t\in [0,T]$ such that $x_t\in B_r(\bar x)$ for all $t\in [0,T]$. It follows that the length of the path is bounded by $\frac{\|\Phi(\bar x)-\bar x\|}{1-M_{\sigma}M_g}$. Thus as long as $\frac{\|\Phi(\bar x)-\bar x\|}{1-M_{\sigma}M_g}< r$, we may set $T=\infty$ and the sequence $x_t$ will converge to some fixed point $x\in B_r(\bar x)$. Finally, note the estimate $\|\Phi(\bar x)-\bar x\|=\|\sigma(y-g(\bar x))-\sigma(0)\|\leq M_{\sigma}\|y-g(\bar x)\|$. The proof is complete.
\end{proof}

We will apply Lemma~\ref{lem:inverse_func_thm}. To this end,  we may write
$$\nabla L_h(\theta)+\normalcone_{\Theta}(\theta)=\nabla J_h(\theta)+F(\theta),$$
where we set $F(\theta):=\nabla L(\theta)+\normalcone_{\Theta}(\theta)$.
We will apply Lemma~\ref{lem:inverse_func_thm} (Part~\ref{it2}) with $g=\nabla J_h$. To this end, observe that by Assumption~\ref{assump:smoothness} the map $g$ is  Lipschitz continuous on $B_{\delta}(\theta_0)\cap \Theta$ with constant $M_g=O(\|h\|_\Lp)$. Therefore by shrinking $b$, we may be sure that $M_{g}M_{\sigma}<1$ for all $h\in \mathcal{H}_{b}^p$.  Moreover for any $\theta\in B_{\delta}(\theta_0)\cap\Theta$, we have
$g(\theta)=O(\|h\|_\Lp)$. Thus by shrinking $\delta$, then $\epsilon$ so that $M_\sigma\epsilon/2<\delta$, and finally $b$ we may be sure that $g(B_{\delta}(\theta_0))\subset B_{\epsilon/2}(0)$ for all $h\in \mathcal{H}_{b}^p$. Here $g$ is continuous on the whole ball, so the iteration passes to the limit directly, and by shrinking $b$ we may be sure that the inequality $\frac{(\epsilon/2+\|g(\theta_0)\|)M_{\sigma}}{1-M_{\sigma} M_g}< \delta$ holds for all $h\in \mathcal{H}_{b}^p$. An application of  Lemma~\ref{lem:inverse_func_thm} (item \ref{it2}) therefore ensures that the map $\phi(y)=(g+F)^{-1}(y)\cap B_{\delta}(\theta_0)$ is single-valued and Lipschitz continuous on $B_{\epsilon/2}(0)$ with constant $\frac{M_{\sigma}}{1-M_{\sigma}M_g}\leq M_\sigma'$, as claimed.
The tilted loss is convex, so $\theta(h)=\phi(0)$ by definition.
Moreover, the same lemma shows that $\|\theta(h)-\theta_0\|=\|\phi(0)-\theta_0\|\leq\frac{\|g(\theta_0)\|M_{\sigma}}{1-M_{\sigma} M_g}=O(\|h\|_\Lp)$

Next suppose that $\sigma(\cdot)$ is directionally differentiable. A first-order expansion of $\sigma$ (see \eqref{eqn:approx}) yields
\begin{align*}
	\theta(h)=\sigma(-g(\theta(h)))&=\sigma(0)+\nabla \sigma(0;-g(\theta(h)))+o(\|g(\theta(h))\|)\\
	&=\theta_0+\nabla \sigma(0;-\nabla J_h(\theta(h)))+o(\|h\|_\Lp).
\end{align*}
Taking into account $\|\nabla J_h (\theta(h))-\nabla J_h(\theta_0)\|=O(\|\theta(h)-\theta_0\|\cdot\|h\|_\Lp)=O(\|h\|_\Lp^2)$ proves part~(ii).
For part~(iii), since $\sigma$ is $C^2$ and $\|\nabla J_h(\theta(h))\|=O(\|h\|_\Lp)$,
Taylor's theorem implies that the remainder in the expansion of $\sigma$ is $O(\|h\|_\Lp^2)$.

\subsection{Proof of Lemma~\ref{lem:extremal-tilts}} \label{proof:extremal-tilts}
The expression for $\nabla \theta_0$ follows directly from Theorem~\ref{thm:smooth-expand}. We prove the operator norm formula when $p=2$.
Since $\nabla \theta_0$ is a linear map between Hilbert spaces, we have
\begin{align*}
	\|\nabla \theta_0\|_{\rm op}&=\sup_{\|w\|_2=1}\sup_{\|h\|_2=1} P[-\langle \nabla\sigma(0)\nabla \ell_{\theta_0}(Z),w\rangle h(Z)]\\
	&=\sup_{\|w\|_2=1} \|\langle \nabla\sigma(0)\nabla \ell_{\theta_0}(\cdot),w\rangle\|_2.
\end{align*}
Now we compute
$$P[\langle \nabla\sigma(0)\nabla \ell_{\theta_0}(Z),w\rangle^2]=w^{\top}\nabla\sigma(0)P[\nabla \ell_{\theta_0}(Z)\nabla \ell_{\theta_0}(Z)^{\top}]\nabla\sigma(0)^{\top}w.$$
Thus, we deduce
$$\|\nabla \theta_0\|_{\rm op}=\sqrt{\|\nabla\sigma(0)\cov(\nabla \ell_{\theta_0}(Z)) \nabla\sigma(0)^{\top}\|_{\rm op}},$$
as claimed.

\subsection{Proof of Corollary~\ref{cor:if-tilts}} \label{proof:if-tilts}

We prove the uniqueness and existence of $\theta(h)$ by constructing a contraction mapping on $B_\delta(\theta_0)$ for a suitably chosen $\delta >0$, and then invoking the Banach fixed-point theorem. Let
\begin{align*}
	T_h(\theta) = \theta - \nabla^2 L(\theta_0)^{-1} P[(1+h(Z))\nabla \loss_{\theta}( Z)]
\end{align*}
We first observe that if $T_h(\theta)$ has a unique fixed point, the solution is exactly $\theta(h)$. In fact, $T_h(\theta) = \theta$ implies
\begin{align*}
	P[(1+h(Z))\nabla \loss_{\theta}(Z)] = 0,
\end{align*}
which is the stationary condition under the tilting function $h$. Therefore, we will need to show $T_h$ is a contraction and bound the remainder in Corollary~\ref{cor:if-tilts}.

\paragraph{Contraction mapping.} For some $\delta > 0$ and $\theta_1, \theta_2 \in B_\delta(\theta_0)$,
\begin{align}
	& T_h(\theta_1) - T_h(\theta_2) \nonumber \\
	& = \theta_1 - \theta_2 - \nabla^2 L(\theta_0)^{-1} P[(1+h(Z))(\nabla \loss_{\theta_1}( Z) - \nabla \loss_{\theta_2}(Z))] \nonumber \\
	& = \theta_1 - \theta_2 -  \nabla^2 L(\theta_0)^{-1} \Big\{\big(\nabla P \loss_{\theta_1}(Z) - \nabla P\loss_{\theta_2}(Z)\big) + \big(\nabla J_h(\theta_1) - \nabla J_h(\theta_2) \big)\Big\} \nonumber \\
	& = \theta_1 - \theta_2 -  \nabla^2 L(\theta_0)^{-1} \int_0^1 \nabla^2 L((1-t)\theta_1 + t\theta_2)dt \cdot  (\theta_1 - \theta_2) - \nabla^2 L(\theta_0)^{-1}\big(\nabla J_h(\theta_1) - \nabla J_h(\theta_2) \big), \label{eqn:contraction-eqn-1}
\end{align}
where we can interchange integration and differentiation by the dominated convergence theorem, since we have a uniform envelope function $m(z)$ for the gradient and
\begin{align*}
	P |h(Z) m(Z)| \leq \|h\|_\Lp \cdot \|m\|_\Lq < \infty.
\end{align*}
By continuity of $\nabla^2 L$ at $\theta_0$, nonsingularity of $\nabla^2 L(\theta_0)$, and Assumption~\ref{assump:smoothness}, we can pick a small $\delta > 0$ such that for some $M > 0$,
\begin{align*}
	&\left\|\theta_1 - \theta_2 -  \nabla^2 L(\theta_0)^{-1} \int_0^1 \nabla^2 L((1-t)\theta_1 + t\theta_2)dt \cdot (\theta_1 - \theta_2)\right\| \\
	&= \left\|\left\{I - \nabla^2 L(\theta_0)^{-1} \int_0^1 \nabla^2 L((1-t)\theta_1 + t\theta_2)dt \right\} \cdot (\theta_1 - \theta_2)\right\| \leq \frac{1}{2} \|\theta_1 - \theta_2\|,
\end{align*}
and
\begin{align}
	\|\nabla J_h(\theta_1) - \nabla J_h(\theta_2)\| \leq M \|h\|_\Lp \|\theta_1 - \theta_2\|. \label{eqn:contraction-eqn-2}
\end{align}
Taking the above displays together gives
\begin{align*}
	\|T_h(\theta_1) - T_h(\theta_2)\| \leq \Big(\frac{1}{2} +  M \|\nabla^2 L(\theta_0)^{-1}\| \|h\|_\Lp \Big) \cdot \|\theta_1 - \theta_2\|.
\end{align*}
It is then clear that by choosing a sufficiently small $b$, we will have $\|T_h(\theta_1) - T_h(\theta_2)\| \leq \frac{3}{4} \|\theta_1 - \theta_2\|$. Since $T_h(\theta_0) = \theta_0 + O(\|h\|_\Lp)$, $T_h$ is then a contraction mapping on $B_\delta(\theta_0)$. By the Banach fixed-point theorem, it has a unique solution $\theta(h)$.

\paragraph{Controlling the error term.} We now bound the remainder in the expansion of Corollary~\ref{cor:if-tilts}. In fact,
\begin{align*}
	\theta(h) - \theta_0 & = T_h(\theta(h)) - T_h(\theta_0) - \nabla^2 L(\theta_0)^{-1} P[(1+h(Z))\nabla \loss_{\theta_0}( Z)] \nonumber \\
	& = T_h(\theta(h)) - T_h(\theta_0) - \nabla^2 L(\theta_0)^{-1} P[h(Z)\nabla \loss_{\theta_0}(Z)].
\end{align*}
Therefore under the same choice of $\delta$ and $b$ in the previous part, by contraction $\|T_h(\theta(h)) - T_h(\theta_0)\| \leq \frac{3}{4} \|\theta(h) - \theta_0\|$, we have
\begin{align*}
	\norm{\theta(h) - \theta_0} \leq 4 \norm{ \nabla^2 L(\theta_0)^{-1} \nabla J_h(\theta_0)} \leq M' \norm{h}_\Lp,
\end{align*}
where we use Assumption~\ref{assump:smoothness} for the last inequality. Now taking the above inequality and Eq.~\eqref{eqn:contraction-eqn-2} into Eq.~\eqref{eqn:contraction-eqn-1}, it follows that for $t \in [0, 1]$ and $\theta' =(1-t)\theta(h) + t\theta_0$,
\begin{align*}
	& \|\theta(h) - (\theta_0 - \nabla^2 L(\theta_0)^{-1} P[h(Z)\nabla \loss_{\theta_0}( Z)])\|   = \|T_h(\theta(h)) - T_h(\theta_0) \|  \\
	& \leq \left\|\left\{I - \nabla^2 L(\theta_0)^{-1}\int_0^1 \nabla^2 L(\theta')dt \right\}(\theta(h) - \theta_0) \right\| \\
	&\quad {}+ \big\|\nabla^2 L(\theta_0)^{-1}\bigl(\nabla J_h(\theta(h)) - \nabla J_h(\theta_0)\bigr)\big\| \nonumber \\
	& \leq \left\|I - \nabla^2 L(\theta_0)^{-1}\int_0^1 \nabla^2 L(\theta')dt \right\| \cdot   M' \norm{h}_\Lp + M \|h\|_\Lp \|\theta(h) - \theta_0\| \nonumber \\
	& \leq  \left\| \int_0^1 \left(I - \nabla^2 L(\theta_0)^{-1} \nabla^2 L(\theta') \right)dt \right\| \cdot   M' \norm{h}_\Lp + M M' \|h\|_\Lp^2.
\end{align*}
Here we absorb $\|\nabla^2 L(\theta_0)^{-1}\|$ into $M$.
By continuity of $\nabla^2 L$ at $\theta_0$, the integral in the last line is $o(1)$, giving the $o(\|h\|_\Lp)$ remainder in part~(i).
Finally, since $\nabla^2 L(\theta)$ is Lipschitz continuous at $\theta_0$, we have for some constant $M'' > 0$ that $\|I - \nabla^2 L(\theta_0)^{-1} \nabla^2 L(\theta')\| \leq M'' \|\theta(h) - \theta_0\|$, and
\begin{align*}
	& \|\theta(h) - (\theta_0 - \nabla^2 L(\theta_0)^{-1} P[h(Z)\nabla \loss_{\theta_0}( Z)])\|   = \|T_h(\theta(h)) - T_h(\theta_0) \|  \\
	& \leq M'' \|\theta(h) - \theta_0\| \cdot   M' \norm{h}_\Lp + M M' \|h\|_\Lp^2 \leq  M''  M'^2 \norm{h}_\Lp^2 + M M' \|h\|_\Lp^2 = O(\|h\|_\Lp^2).
\end{align*}
The proof is complete.

\subsection{Proof of Lemma~\ref{lemma:basic-self-concordance}}
\label{proof:basic-self-concordance}

Fix $y$ and write $h = \concordloss(\cdot,y)$.
It suffices to prove both bounds when $h''>0$, as we can apply them to
$h(t)+\varepsilon t^2/2$ and let $\varepsilon\downarrow0$.
First, assume that $h$ is self-concordant.
Define $s(t) = h''(t)^{-1/2}$. Then
$s'(t) = \frac{-1}{2 h''(t)^{3/2}} h'''(t) \in [-1, 1]$, and
so integration gives
\begin{equation*}
	\frac{1}{\sqrt{h''(t + \delta)}}
	- \frac{1}{\sqrt{h''(t)}}
	= s(t + \delta) - s(t) = \int_0^\delta s'(t + u) du
	\in [-\delta, \delta].
\end{equation*}
Rearranging yields
$h''(t + \delta)^{-1/2} \le h''(t)^{-1/2} + \delta$
or
$h''(t + \delta) \ge \frac{h''(t)}{(1 + \delta \sqrt{h''(t)})^2}$,
and the upper bound is similar.

When $h$ is $C$-quasi-self-concordant,
define $l(t) = \log h''(t)$, so that
$l'(t) = \frac{h'''(t)}{h''(t)} \in [-C, C]$. Integrating
yields $l(t + \delta) - l(t)
= \int_0^\delta l'(t + u) du
\in [-C \delta, C \delta]$. This gives the second claim.

\subsection{Proof of Proposition~\ref{proposition:tilts-self-concordance}} \label{proof:tilts-self-concordance}

Let
	$\theta_0 = \solmap(0)$, so that $P \nabla^2 {\loss}_{\theta_0}(Z) \succeq \lambda I$
	for some $\lambda > 0$. To facilitate the proof, we simplify the notations using the shorthand
	\begin{align*}
		\dot{\loss}_\theta(\cdot) := \nabla \loss_{\theta}( \cdot), \qquad \ddot{\loss}_\theta(\cdot) := \nabla^2 \loss_{\theta}(\cdot).
	\end{align*}

	Recall that $P_h$ is the distribution with density
	$dP_h = (1 + h)(1+Ph)^{-1}\,dP$.
	Let $v$ be any vector with norm $\norm{v} = t$.
	First, at $\theta=\theta_0$, we observe that
	\begin{align*}
		P_h \loss_{\theta + v}
		&= P_h \loss_\theta
		+ P_h \dot{\loss}_\theta^\top v
		+ \half v^\top P_h \ddot{\loss}_{\theta + s v} v \\
		&= P_h \loss_\theta
		+ (1+Ph)^{-1} (P h \dot{\loss}_\theta)^\top v
		+ \half v^\top P_h \ddot{\loss}_{\theta + s v} v
	\end{align*}
	for some $s \in [0, 1]$, as $P \dot{\loss}_\theta = 0$.  By the
	self-concordance assumption (see
	Lemma~\ref{lemma:basic-self-concordance}), we have $\ddot{\loss}_{\theta +
		s v} \succeq e^{-Ct} \ddot{\loss}_\theta$,
	and so
	we obtain
	\begin{align*}
		P_h \loss_{\theta + v}
		& \ge P_h \loss_\theta
		+ (1+Ph)^{-1} (P h \dot{\loss}_\theta)^\top v
		+ \half e^{-Ct} v^\top P_h \ddot{\loss}_\theta v \\
		& \ge P_h \loss_\theta
		- (1+Ph)^{-1} \norms{P h \dot{\loss}_\theta} t
		+ \frac{1}{4(1+Ph)} e^{-Ct} t^2
		  \lambdamin(P \ddot{\loss}_\theta),
	\end{align*}
	where we have used that $\|h\|_\Linf \le \half$.  By convexity, we see that
	if there exists $t \le \frac{1}{C}$ such that $-\norms{P
		h\dot{\loss}_\theta}t + \frac{\lambdamin(P \ddot{\loss}_\theta)}{4
		e} t^2 \ge 0$,
	then any $v$ satisfying $\norm{v} > t$ necessarily
	satisfies $P_h \loss_{\theta + v} > P_h \loss_\theta$ and is so
	non-optimal. Solving
	for $t = t(h) \defeq \frac{4 e \norms{P h\dot{\loss}_\theta}}{\lambdamin(P\ddot{\loss}_\theta)}$
	gives the first claim.

	Now, consider that $t(h) \le \frac{1}{C}$ guarantees the existence of
	$\theta(h)$ satisfying $P_h \dot{\loss}_{\theta(h)} = 0$, and that $h
	\mapsto t(h)$ is homogeneous, that is, $t(\delta h) = |\delta| t(h)$ for
	any $\delta \in \R$.  We may then more directly Taylor expand the loss to
	solve for $\theta(h)$ when $h$ is near zero. Indeed, let $\theta' =
	\theta(h)$ for shorthand. Then we have
	\begin{equation*}
		0 = P(1 + h) \dot{\loss}_\theta'
		= P (1 + h) \dot{\loss}_\theta
		+ P (1 + h) (\ddot{\loss}_\theta + E) (\theta' - \theta)
		= P h \dot{\loss}_\theta
		+ P (1 + h) (\ddot{\loss}_\theta + E) (\theta' - \theta)
	\end{equation*}
	where the error matrix $E$ satisfies
	\begin{equation}
		\label{eqn:error-matrix-in-between}
		(e^{-C |\<\theta - \theta', x\>|} - 1) \ddot{\loss}_\theta(x, y)
		\preceq E
		\preceq (e^{C |\<\theta - \theta', x\>|} - 1)\ddot{\loss}_\theta(x, y)
	\end{equation}
	by quasi-self-concordance and the fact that we use linear models.
	Now we use that $\ltwo{x}\le 1$ and that
	$t(h)$ is homogeneous in $h$, which
	combined with $-x \le e^{-x} - 1$
	and $e^x - 1 \le \frac{4}{3} x$ for $x \le \half$,
	the first guarantee of the lemma is sufficient
	to give
	$-C t(h) \ddot{\loss}_\theta
	\preceq E \preceq \frac{4}{3} C t(h) \ddot{\loss}_\theta$
	when $C t(h) \le \half$.

	Rearranging, we have
	\begin{align*}
		\theta' - \theta
		& = -(P \ddot{\loss}_\theta
		+ P h \ddot{\loss}_\theta
		+ P(1 + h) E)^{-1} P h \dot{\loss}_\theta.
	\end{align*}
	Consider now inequality~\eqref{eqn:error-matrix-in-between},
	which gives that
	for $\beta(h) \defeq \frac{4}{3} C t(h)$, we have
	\begin{equation*}
		- \left((1 + \beta(h)) \|h\|_\Linf
		+ \beta(h)\right)
		P \ddot{\loss}_\theta
		\preceq P h \ddot{\loss}_\theta
		+ P(1 + h) E
		\preceq
		\left((1 + \beta(h)) \|h\|_\Linf
		+ \beta(h)\right)
		P \ddot{\loss}_\theta.
	\end{equation*}
	Then so long as $\gamma(h) \defeq
	(1 + \beta(h)) \|h\|_\Linf + \beta(h) < 1$,
	we see that
	\begin{equation*}
		\theta' - \theta
		= -\left((1 \pm \gamma(h)) P \ddot{\loss}_\theta\right)^{-1}
		P h \dot{\loss}_\theta,
	\end{equation*}
	as desired. The last conclusion follows from $\gamma(h) = O(\|h\|_\Linf)$.

%% file: proof-estimation.tex
\section{Proofs for estimating distribution shifts}

\subsection{Proof of Lemma~\ref{lem:consistency-nonlocal}}
\label{proof:consistency-nonlocal}

The proof is a more or less standard argument for localization of an
empirical minimizer in convex optimization~\cite{VanDerVaartWe96}.
Because $\linf{h}\le\half$, $L_h-L/2$ is convex.
Then by $C^2$ smoothness,
there exist $R > 0, \lambda > 0$ such that
\begin{align*}
  \nabla^2_\theta \poploss_h(\theta) \succeq \lambda I,
\end{align*}
for all $\theta \in \Theta\cap B_R(\theta_0)$ where the Hessian exists.
This strong convexity is sufficient to guarantee
Assumption~\ref{assump:lipinv} holds,
and thus the bound in Lemma~\ref{lem:inverse_func_thm}(\ref{it2}) with $g=\nabla J_h$ implies
$\norm{\theta(h) - \theta_0} \le M \linf{h}$ for all $\linf{h}$ small.
This implies we may choose $0 < b < \half$ so that $\norm{\theta(h) -
  \theta_0} \le R/2$ for all $h\in\mc{H}_b^\infty$, so that
$B_{R/2}(\theta(h)) \subset B_R(\theta_0)$ for all such $h$.
By strong convexity and the $C^2$-continuity assumption,
we therefore obtain that
\begin{align*}
  \inf_{h\in\mc{H}_b^\infty} \inf_{\theta \in \Theta\cap\bd B_{\frac{r}{2}}(\theta(h))}
  \left\{L_h(\theta) - L_h(\theta(h))\right\}
  \geq  \frac{\lambda r^2}{8},\qquad 0<r\le R.
\end{align*}

By the assumption that the class $\Ltilted$ is Glivenko-Cantelli,
\begin{align}
  \label{eqn:basic-bitch-GC}
  \sup_{h \in \mc{H}_b^\infty} \sup_{\theta \in \Theta}
  |L_{n,h}(\theta) - L_h(\theta)| \leq  \norm{P_n - P}_{\Ltilted},
\end{align}
which immediately implies
\begin{align*}
  \inf_{h \in \mc{H}_b^\infty}
  \inf_{\theta \in \Theta\cap\bd B_{\frac{r}{2}}(\theta(h))}
  \left\{L_{n,h}(\theta) - L_{n,h}(\theta(h)) \right\}
  \geq  \frac{\lambda r^2}{8} - 2\|P_n - P\|_{\Ltilted}.
\end{align*}
Setting $r = \sqrt{17\|P_n - P\|_{\Ltilted} /\lambda}$ (which by assumption
converges in probability to 0) yields
\begin{align*}
  \inf_{h \in \mc{H}_b^\infty}
  \inf_{\theta \in \Theta\cap\bd B_{\frac{r}{2}}(\theta(h))}
  \left\{L_{n,h}(\theta) - L_{n,h}(\theta(h)) \right\}
  \geq \frac{1}{8} \|P_n - P\|_{\Ltilted}.
\end{align*}
On the event that $\norm{P_n - P}_{\Ltilted} = 0$, of course,
$\theta_n(h) = \theta(h)$, and otherwise, if
$\norm{P_n - P}_{\Ltilted} > 0$,
we see via convexity of $L_{n,h}$ and~\eqref{eqn:basic-bitch-GC} that
$L_{n,h}(\theta) > L_{n,h}(\theta(h))$ for all
$\theta$ satisfying $\norm{\theta - \theta(h)} > r/2$.
This gives the first claim of the lemma.

Under the localization condition~\eqref{eqn:local-tilt-probability},
the demonstration of the sharper guarantee is relatively straightforward
by tightening inequality~\eqref{eqn:basic-bitch-GC}.
Indeed, the local tilt regularity assumption~\eqref{eqn:local-tilt-probability}
implies that
\begin{equation*}
  \sup_{h\in\mc{H}_b^\infty} \sup_{\substack{\theta\in\Theta\\\|\theta-\theta(h)\|\le r}}
  \left|L_{n,h}(\theta) - L_h(\theta)
  - (L_{n,h}(\theta(h)) - L_h(\theta(h)))\right|
  \le O_P(c_n) \cdot r \norm{P_n - P}_{\Ltilted}.
\end{equation*}
Then for any $\theta$ satisfying $\norm{\theta - \theta(h)} \le r$,
\begin{align*}
  L_{n,h}(\theta) - L_{n,h}(\theta(h))
  & = L_{n,h}(\theta) - L_h(\theta) -
  (L_{n,h}(\theta(h)) - L_h(\theta(h)))
  + L_h(\theta) - L_h(\theta(h)) \\
  & \ge \frac{\lambda \norm{\theta - \theta(h)}^2}{2}
  - O_P(c_n) \cdot r \norm{P_n - P}_{\Ltilted},
\end{align*}
uniformly in $\theta$ and $h$.
In particular, for an error term $\xi_n = O_P(c_n)$,
\begin{align*}
  \inf_{h \in \mc{H}_b^\infty}
  \inf_{\theta\in\Theta,\,\norm{\theta - \theta(h)} = r/2}
  \left\{L_{n,h}(\theta) - L_{n,h}(\theta(h))\right\}
  & \ge \frac{\lambda  r^2}{8}
  - \xi_n \cdot r \norm{P_n - P}_{\Ltilted}.
\end{align*}
Set $r = 9 \xi_n \norm{P_n - P}_{\Ltilted} / \lambda$,
and proceed with the same argument, \emph{mutatis mutandis},
to obtain that
$\sup_{h\in\mc{H}_b^\infty}\|\theta_n(h) - \theta(h)\| = O_p(c_n) \cdot \norm{P_n - P}_{\Ltilted}$.

\subsection{Proof of Theorem~\ref{thm:consistency-local}}
\label{proof:consistency-local}

Under the conditions of the theorem,
standard results~\cite[Thm.~5.4]{ShapiroDeRu09} imply that
$\theta_n \cas \theta_0$, so that eventually
$\theta_n \in B_r(\theta_0)$.
Therefore
\begin{align*}
  \sup_{h \in \mc{H}_b^p}
  \norm{P_n h \nabla \loss_{\theta_n} - P h \nabla \loss_{\theta_0}}
  & \leq \sup_{h \in \mc{H}_b^p}
  \norm{(P_n - P) h \nabla \loss_{\theta_n}}
  + \sup_{h \in \mc{H}_b^p}
  \norm{P h \nabla (\loss_{\theta_n} - \loss_{\theta_0})} \\
  & \leq \underbrace{\norm{P_n - P}_{\mc{H}_b^p \cdot \mc{G}_r}}_{\cp 0}
  + \underbrace{\sup_{h \in \mc{H}_b^p} \norm{h}_{L^p}}_{\leq b}
  \underbrace{\norm{\nabla \loss_{\theta_n} - \nabla \loss_{\theta_0}}_{L^q}}_{
    \cas 0}
\end{align*}
where the last line uses that $\mc{H}_b^p \cdot \mc{G}_r$ is Glivenko-Cantelli,
the bound $\norm{h}_{L^p}\le b$ on $\mc{H}_b^p$, and the assumed
$L^q$-continuity of $\mc{G}_r$.
Combined with the assumption that $H_n \cp \nabla^2 L(\theta_0)$ and
Slutsky's lemma, there exist an error matrix $E_n$ and an
error vector $e_{n,h}$ indexed by $h$, each satisfying
$\norm{E_n} \cp 0$ and $\sup_{h \in \mc{H}_b^p} \norm{e_{n,h}} \cp 0$,
for which
\begin{align*}
  \lefteqn{\sup_{h \in \mc{H}_b^p} \| \nabla \theta_n[h] - \nabla \theta_0[h] \|}
  \\
  & = \sup_{h \in \mc{H}_b^p} \|(\nabla^2 L(\theta_0)^{-1} + E_n)(P[h(Z)\nabla \ell_{\theta_0}(Z)] + e_{n,h}) - \nabla^2 L(\theta_0)^{-1}P[h(Z)\nabla \ell_{\theta_0}(Z)]\|.
\end{align*}
Each error term converges in probability to 0.

\subsection{Proof of Lemma~\ref{lem:extremal-tilts-general}}
\label{proof:extremal-tilts-general}

\newcommand{\epsargmax}{\epsilon\text{-\!}\argmax}

Define the set
\begin{equation*}
  \what{\mc{H}}_n \defeq \argmax_{h \in \mc{H}} \varphi(\nabla \theta_n[h]).
\end{equation*}
Define the approximate maximizers
\begin{equation*}
  \epsargmax_{h \in \mc{H}} \varphi(\nabla \theta_0[h])
  \defeq \left\{h \in \mc{H} \mid
  \varphi(\nabla \theta_0[h]) \ge
  \sup_{h \in \mc{H}} \varphi(\nabla \theta_0[h]) - \epsilon \right\}.
\end{equation*}
Because $\varphi$ is assumed continuous,
there exists $\delta > 0$ such that
$\norm{\nabla \theta_n[h] - \nabla \theta_0[h]} \le \delta$
implies $|\varphi(\nabla \theta_n[h]) - \varphi(\nabla \theta_0[h])|
\le \epsilon/2$.
Define the event $E_n \defeq \{\sup_{h \in \mc{H}}
\norm{\nabla \theta_n[h] - \nabla \theta_0[h]} \le \delta\}$.
Then Theorem~\ref{thm:consistency-local} implies that
$\P(E_n) \to 1$, so that
\begin{equation*}
  \P\left(\what{\mc{H}}_n \subset \epsargmax_{h \in \mc{H}}
  \varphi(\nabla \theta_0[h])\right)
  \ge \P(E_n) \to 1,
\end{equation*}
and $\epsilon > 0$ was arbitrary.
In particular, there exists a (random) sequence $\epsilon_n \cp 0$
for which $\what{\mc{H}}_n$ consists of $\epsilon_n$-maximizers.

It remains to argue that as a set-valued mapping, $\epsargmax_{h \in \mc{H}}
\varphi(\nabla \theta_0[h])$ is outer semi-continuous as $\epsilon \downarrow
0$.
Note that
$h \mapsto \varphi(\nabla \theta_0[h])$ is continuous
as $\nabla \theta_0$ is a bounded linear function.
If $h_\epsilon$ satisfies $\varphi(\nabla \theta_0[h_\epsilon]) \ge \sup_{h
  \in \mc{H}} \varphi(\nabla \theta_0[h]) - \epsilon$, then for any convergent
sequence $h_\epsilon \to h$, continuity of $\varphi$ implies that
$\varphi(\nabla \theta_0[h]) \ge \sup_{h \in \mc{H}} \varphi(\nabla
\theta_0[h])$.
In particular, as set-valued mappings,
\begin{equation*}
  \limsup_{\epsilon \downarrow 0}
  \epsargmax_{h \in \mc{H}}
  \varphi(\nabla \theta_0[h])
  \subset \argmax_{h \in \mc{H}}
  \varphi(\nabla \theta_0[h]).
\end{equation*}
By compactness of $\mc{H}$ and $\epsilon_n \cp 0$, we conclude that
$\sup_{h \in \what{\mc{H}}_n} \dist(h, \mc{H}_\varphi\opt) \cp 0$.

\subsection{Proof of Lemma~\ref{lem:Hessian-sandwich-equation}}
\label{proof:Hessian-sandwich-equation}

We use that a positive semidefinite matrix $A$
has a unique positive semidefinite square root $A^{\frac{1}{2}}
\succeq 0$ (cf.~\cite[Thm.~7.2.6]{HornJo85}).
We begin with the following helper lemma:
\begin{lemma}
  \label{lemma:sylvester-ish}
  Let $B, C$ be positive semidefinite matrices.
  Then there is a positive semidefinite solution to
  the equation $ABA = C$ if and only if
  $\range(C) \cap \ker(B) = \{0\}$,
  and moreover, there is a unique positive semidefinite
  solution
  with $\range(A) = \range(C)$.
  If $C$ is positive definite, then $A = B^{-1/2} (B^{1/2} C B^{1/2})^{1/2}
  B^{-1/2}$.
\end{lemma}
\begin{proof}
  We begin with the case that $C$ is positive definite.
  Then a solution to $ABA = C$ exists if and only if $B$ is positive definite,
  so we use the unique square root of $B$ to write
  \begin{equation*}
    ABA = C
    ~~ \mbox{iff} ~~
    (B^{1/2} A B^{1/2})^2 = B^{1/2} C B^{1/2}
    ~~ \mbox{iff} ~~
    B^{1/2} A B^{1/2} = (B^{1/2} C B^{1/2})^{1/2}.
  \end{equation*}
  If $B \succ 0$, then the unique solution is evidently
  $A = B^{-1/2} (B^{1/2} C B^{1/2})^{1/2} B^{-1/2}$.

  Now we address the case that $B \succeq 0$.
  If $ABA=C$ and $v=Cx\in\ker(B)$, set $u=BAx$. Then
  $v=Au$ and $u^TAu=x^TABv=0$, so $v=0$ since $A\succeq0$.
  Now assume that $\range(C) \cap \ker(B) = \{0\}$, and
  let $C = U \Lambda U^\top$ and $B = V \Gamma V^\top$ be the eigendecompositions
  of $C$ and $B$, where $U \in \R^{d \times r}$ for some $r \le d$
  and $\Lambda \in \R^{r \times r}$ is positive diagonal.
  Then letting $A = U K U^\top$ for some matrix $K \in \R^{r \times r}$,
  we solve
  $A V \Gamma V^\top A = U \Lambda U^\top$, that is,
  \begin{equation*}
    K U^\top V \Gamma V^\top U K = \Lambda.
  \end{equation*}
  If $\range(C) \cap \ker(B) = \{0\}$, then
  $U^\top V \Gamma V^\top U \succ 0$.
  Then there is a unique solution $K_\star$, and
  we obtain $A = U K_\star U^\top$, which is unique among matrices with
  $\range(A) = \range(C)$.
\end{proof}

With Lemma~\ref{lemma:sylvester-ish} in hand, the
remainder of the proof is straightforward.
Once $\Sigma_n$ and $C_n$ are positive definite (which happens with probability tending to one),
we solve
$H_n^{-1} C_n H_n^{-1} = \Sigma_n$,
so that
$H_n^{-1} = C_n^{-1/2} (C_n^{1/2} \Sigma_n C_n^{1/2})^{1/2} C_n^{-1/2}$,
or
$H_n = C_n^{1/2} (C_n^{1/2} \Sigma_n C_n^{1/2})^{-1/2} C_n^{1/2}$.
The consistency of $H_n$ follows from the continuous mapping theorem,
because all the matrices are positive definite.

\subsection{Proof of Lemma~\ref{lem:Hessian-est-split}}
\label{proof:Hessian-est-split}

We know as in Theorem~\ref{thm:consistency-local} that $\theta_n \cas
\theta_0$.
By Assumption~\ref{assumption:near-differentiability}
and the other conditions of the result,
\citet[Thm.~5.23]{VanDerVaart98} applies,
yielding the asymptotic normality
\begin{align*}
  \sqrt{n}(\theta_n - \theta_0)
  = -\nabla^2 \poploss(\theta_0)^{-1} \frac{1}{\sqrt{n}}
  \sum_{i = 1}^n \nabla \loss_{\theta_0}(Z_i)
  + o_P(1).
\end{align*}
Define the asymptotic covariance
$\Sigma \defeq \nabla^2 \poploss(\theta_0)^{-1} \cov(\nabla
\loss_{\theta_0}(Z)) \nabla^2 \poploss(\theta_0)^{-1}$.

\paragraph{Step I: Convergence of the mean.}
Fix $M < \infty$ and
define the event $\mc{E}_{M,n} \defeq
\{\sqrt{n} \norm{\theta_n - \theta_0} \le M\}$.
As $\E [\|\sqrt{n}(\theta_n - \theta_0)\|^4]$ is bounded, for $G
\sim \normal (0, \Sigma)$, we have
\begin{align*}
  \lefteqn{\E\big[n(\theta_n - \theta_0)(\theta_n-\theta_0)^\top\big]} \\
  & = \E\left[n(\theta_n - \theta_0)(\theta_n-\theta_0)^\top
    \indic{\mc{E}_{M,n}}\right]
  + \E\left[n(\theta_n - \theta_0)(\theta_n-\theta_0)^\top
    \indic{\mc{E}_{M,n}^c}\right].
\end{align*}
Define $\Sigma_n^M \defeq
\E[n (\theta_n - \theta_0)(\theta_n - \theta_0)^\top \indic{\mc{E}_{M,n}}]$,
so that by uniform integrability,
$\Sigma_n^M \to \E[GG^\top \indic{\norm{G} \le M}]$.
Using that
\begin{equation*}
  \left(n \E\left[\norm{\theta_n - \theta_0}^2 \indic{\mc{E}_{M,n}^c}\right]\right)^2
  \le \E[\norm{\sqrt{n}(\theta_n - \theta_0)}^4]
  \P(\mc{E}_{M,n}^c)
  = O(1/M^4),
\end{equation*}
we see that
\begin{align*}
  \E\left[n(\theta_n - \theta_0)(\theta_n-\theta_0)^\top\right]
  = \E[GG^\top \indic{\norm{G} \le M}] + o(1)
  + O(1/M^2).
\end{align*}
Take $M \to \infty$.

\paragraph{Step II: Concentration around the mean of the $k$ sample-splits.} We first consider an oracle estimator by replacing $\theta_n$ in Eq.~\eqref{eqn:asymp-cov-est} with $\theta_0$
\begin{align*}
	\wb{\Sigma}_n &:= \frac{b}{k}\sum_{i=1}^k (\theta_b^i - \theta_0)(\theta_b^i - \theta_0)^\top.
\end{align*}
Setting $C_b=\E[\wb{\Sigma}_n]$, we have from independence of the $k$ blocks and the fourth-moment bound that
\begin{align*}
  \E\|\wb{\Sigma}_n-C_b\|_{\mathrm F}^2
  \le \frac{1}{k}\E\|\sqrt b(\theta_b^1-\theta_0)\|^4=O(k^{-1}).
\end{align*}
We complete this step by bounding $\|\Sigma_n - \wb{\Sigma}_n\|$. Using $\theta_b^i-\theta_n=(\theta_b^i-\theta_0)-(\theta_n-\theta_0)$ and summing over the blocks, we obtain
\begin{align*}
  \|\Sigma_n-\wb{\Sigma}_n\|
  &\le \frac{b}{k}\sum_{i=1}^k
       \Bigl(\|(\theta_b^i-\theta_0)(\theta_n-\theta_0)^\top\|
             +\|(\theta_n-\theta_0)(\theta_b^i-\theta_0)^\top\|\Bigr) + b\|(\theta_n-\theta_0)(\theta_n-\theta_0)^\top\| \\
  &= 2b\|\theta_n-\theta_0\|\,\frac{1}{k}\sum_{i=1}^k\|\theta_b^i-\theta_0\|
       + b\|\theta_n-\theta_0\|^2 \\
  &\le 2\sqrt b\|\theta_n-\theta_0\|
       \left(\frac{b}{k}\sum_{i=1}^k\|\theta_b^i-\theta_0\|^2\right)^{1/2}
       + b\|\theta_n-\theta_0\|^2,
\end{align*}
where the last inequality follows from Cauchy-Schwarz.
The quantity in parentheses equals $\operatorname{tr}(\wb{\Sigma}_n)=O_p(1)$
by the preceding variance bound and Step~I. Since $n=bk$,
$\sqrt b\|\theta_n-\theta_0\|=k^{-1/2}\|\sqrt n(\theta_n-\theta_0)\|=O_p(k^{-1/2})$,
so $\|\Sigma_n-\wb{\Sigma}_n\|=O_p(k^{-1/2})$.
Now we have a nonasymptotic bound of $\|\Sigma_n - C_b\| \cp 0$ as $k \to \infty$, and $C_b \to \Sigma$ as $b \to \infty$, we establish the desired result
\begin{align*}
	\Sigma_n \cp \Sigma.
\end{align*}

%% file: proof-inference.tex
\section{Proofs for inference}

\subsection{Proof of Lemma~\ref{lem:simple-null-test}} \label{proof:simple-null-test}
Assume the null hypothesis is true.
\paragraph{Step I: Consistency of $V_n$ and $\Sigma_n$.} We know  $\theta_n \cas \theta_0$ by convexity (see Appendix~\ref{proof:consistency-local}). Since $\mc{H}_b^p \cdot \mc{G}_r^q$ is Donsker, by Lemma~\ref{lem:GC-product} it follows that $(\mc{H}_b^p \cdot \mc{G}_r^q)^2$ is Glivenko-Cantelli in probability, which immediately implies
\begin{align*}
	\sup_{\theta \in B_r(\theta_0), h \in \mc{H}_b^p} \|P_n[h(Z)^2 \nabla \loss_{\theta}(Z) \nabla \loss_{\theta}(Z)^\top] - P[h(Z)^2 \nabla \loss_{\theta}(Z) \nabla \loss_{\theta}(Z)^\top]\| \cp 0.
\end{align*}
On the other hand,
\begin{align*}
	&\|P[h(Z)^2 \nabla \loss_{\theta_n}(Z) \nabla \loss_{\theta_n}(Z)^\top] - P[h(Z)^2 \nabla \loss_{\theta_0}(Z) \nabla \loss_{\theta_0}(Z)^\top]\| \\
	& = \|P[(h\nabla \loss_{\theta_n}-h\nabla \loss_{\theta_0}) \cdot h\nabla \loss_{\theta_n}^\top] - P[h\nabla \loss_{\theta_0} \cdot (h\nabla \loss_{\theta_0}-h\nabla \loss_{\theta_n})^\top]\| \\
	& \leq \|h\nabla \loss_{\theta_n}-h\nabla \loss_{\theta_0}\|_\Ltwo \cdot \|h\nabla \loss_{\theta_n}\|_\Ltwo + \|h\nabla \loss_{\theta_0}\|_\Ltwo \cdot \|h\nabla \loss_{\theta_0}-h\nabla \loss_{\theta_n}\|_\Ltwo.
\end{align*}
By $\Ltwospace$-seminorm continuity around $h\nabla \loss_{\theta_0}$ and consistency of $\theta_n$, $\|h\nabla \loss_{\theta_n}-h\nabla \loss_{\theta_0}\|_\Ltwo \cas 0$, and $\|h\nabla \loss_{\theta}\|_\Ltwo \leq \|h\|_\Lp \cdot \|\nabla \loss_\theta\|_\Lq \leq b \|m\|_\Lq$ by H\"{o}lder's inequality, we know
\begin{align*}
	\|P[h(Z)^2 \nabla \loss_{\theta_n}(Z) \nabla \loss_{\theta_n}(Z)^\top] - P[h(Z)^2 \nabla \loss_{\theta_0}(Z) \nabla \loss_{\theta_0}(Z)^\top]\| \cas 0.
\end{align*}
Combining with the uniform convergence in probability, it holds
\begin{align*}
	 P_n[h^2 \nabla \loss_{\theta_n} \nabla \loss_{\theta_n}^\top] \cp P[h^2 \nabla \loss_{\theta_0} \nabla \loss_{\theta_0}^\top].
\end{align*}
Similarly, by the exact same proof strategy we have $P_n[\nabla \loss_{\theta_n} \nabla \loss_{\theta_n}^\top] \cp P[\nabla \loss_{\theta_0} \nabla \loss_{\theta_0}^\top]$. Note that $\mc{J}_r^q$ is Glivenko-Cantelli, and $\nabla^2 L(\theta)$ and $\nabla^2 J_h(\theta)$ are continuous around $\theta_0$. We can also conclude with the same argument that $P_n[h\nabla^2 \loss_{\theta_n}] \cp \nabla^2 J_h(\theta_0)$ and $ P_n[\nabla^2 \loss_{\theta_n}] \cp \nabla^2 L(\theta_0)$. Putting these results together, we obtain $V_n \cp V$ and $\Sigma_n \cp \Sigma$.

\paragraph{Step II: Asymptotic normality for $T_n$.} Since $\mc{H}_b^p \cdot \mc{G}_r^q$ is Donsker, $\|h \nabla \loss_{\theta_n} - h \nabla \loss_{\theta_0}\|_\Ltwo + \|\nabla \loss_{\theta_n} - \nabla \loss_{\theta_0}\|_\Ltwo \cas 0$ by $\Ltwospace$-seminorm continuity. Applying~\cite[Thm.~3.7.31]{GineNi21} yields
\begin{align}
\mathbb{G}_n \left\{\begin{bmatrix}
	h \nabla \loss_{\theta_n} \\
	\nabla \loss_{\theta_n}
\end{bmatrix}\right\} = \mathbb{G}_n \left\{\begin{bmatrix}
h \nabla \loss_{\theta_0} \\
\nabla \loss_{\theta_0}
\end{bmatrix}\right\} + o_p(1) \cd \normal\left(0, P \begin{bmatrix}
h^2 \nabla \loss_{\theta_0}\nabla \loss_{\theta_0}^\top & h \nabla \loss_{\theta_0} \nabla \loss_{\theta_0}^\top \\
h \nabla \loss_{\theta_0} \nabla \loss_{\theta_0}^\top & \nabla \loss_{\theta_0} \nabla \loss_{\theta_0}^\top
\end{bmatrix}\right) \label{eqn:simple-null-test-mid-1}
\end{align}
From $P_n \nabla \loss_{\theta_n} = P \nabla \loss_{\theta_0} =0$, it follows for $\theta' := (1-t)\theta_0 + t \theta_n, t \in [0,1]$ that
\begin{align*}
	\mathbb{G}_n \nabla \loss_{\theta_n} & = \sqrt{n}(P_n \nabla \loss_{\theta_n}  - P \nabla \loss_{\theta_n} ) = \sqrt{n}(P \nabla \loss_{\theta_0}  - P \nabla \loss_{\theta_n} ) = \int_0^1 \nabla^2 L(\theta') dt \cdot \sqrt{n}(\theta_0 - \theta_n).
\end{align*}
Then applying continuity of $\nabla^2 L(\theta)$ around $\theta_0$ and $\theta_n \cas \theta_0$ gives
\begin{align}
	\sqrt{n}(\theta_n - \theta_0) = - (\nabla^2 L(\theta_0)^{-1} + o_p(1)) \cdot \mathbb{G}_n \nabla \loss_{\theta_n}. \label{eqn:simple-null-test-mid-2}
\end{align}
From Eqs.~\eqref{eqn:simple-null-test-mid-1} and \eqref{eqn:simple-null-test-mid-2}, we obtain
\begin{align*}
	T_n & =  \sqrt{n} P_n h \nabla \loss_{\theta_n} = \mathbb{G}_n h \nabla \loss_{\theta_n} + \sqrt{n} P h \nabla \loss_{\theta_n} \nonumber \\
	& =  \mathbb{G}_n h \nabla \loss_{\theta_n} + \sqrt{n} (P h \nabla \loss_{\theta_n} - \underbrace{P h \nabla \loss_{\theta_0}}_{=0}) \nonumber \\
	& =  \mathbb{G}_n h \nabla \loss_{\theta_n} + \int_0^1 \nabla^2 J_h(\theta') dt \cdot \sqrt{n}(\theta_n - \theta_0) \nonumber \\
	& =  \mathbb{G}_n h \nabla \loss_{\theta_n} - (\nabla^2 J_h(\theta_0) + o_p(1)) \cdot (\nabla^2 L(\theta_0)^{-1} + o_p(1)) \cdot \mathbb{G}_n \nabla \loss_{\theta_n},
\end{align*}
which finally implies (by Slutsky's lemma)
\begin{align*}
	T_n & = \begin{bmatrix}
		I \\
		- \nabla^2 L(\theta_0)^{-1} \cdot \nabla^2 J_h(\theta_0) + o_p(1)
	\end{bmatrix}^\top \cdot \mathbb{G}_n \left\{\begin{bmatrix}
		h \nabla \loss_{\theta_n} \\
		\nabla \loss_{\theta_n}
	\end{bmatrix}\right\} \nonumber \\
	& = \begin{bmatrix}
		I \\
		V
	\end{bmatrix}^\top \cdot \mathbb{G}_n \left\{\begin{bmatrix}
		h \nabla \loss_{\theta_0} \\
		\nabla \loss_{\theta_0}
	\end{bmatrix}\right\} + o_p(1) \cd \normal(0, \Sigma).
\end{align*}

\paragraph{Step III: Asymptotic confidence level of $1-\alpha$.} This final part is standard. By Slutsky's lemma
\begin{align*}
	\Sigma_n^{-\frac{1}{2}} \cdot T_n \cd \normal(0, I_d),
\end{align*}
and applying Portmanteau's lemma completes the proof.

\subsection{Proof of Theorem~\ref{thm:if-uniform-clt}} \label{proof:if-uniform-clt}
We only need to prove Eq.~\eqref{eqn:if-empirical-expansion}, and the rest follows from Donsker properties of $\mc{H}_b^p \cdot \mc{G}_r^q$ and $\mc{J}_r^q$ by Assumption~\ref{asmp:if-uniform-clt}. Throughout the proof, we will use the notation $o_p(1)$ to represent an $o(1)$ term in probability uniformly in $\mc{H}_b^p$, i.e. $\epsilon_n(h) = o_p(1)$ represents $\sup_{h \in \mc{H}_b^p} |\epsilon_n(h)| \cp 0$.

By convexity (see Appendix~\ref{proof:consistency-local}), $\theta_n \cas \theta_0$. Write the population inverse Hessian as
\begin{align*}
	\Omega = (P[\nabla^2 \loss_{\theta_0}])^{-1} =  \nabla^2 L(\theta_0)^{-1}.
\end{align*}
Recalling the definition of $\nabla \theta_n[h]$ in Eq.~\eqref{eqn:local-h-estimate}, we obtain the following expansion for $\theta' := (1-t)\theta_0 + t \theta_n, t \in [0,1]$,
\begin{align*}
	&\sqrt{n}(\nabla \theta_n[h]-\nabla \theta_0[h]) = \sqrt{n}(-\Omega_n \cdot P_n[h(Z)\nabla \ell_{\theta_n}(Z)] + \Omega \cdot P[h(Z) \nabla \ell_{\theta_0}(Z)]) \\
	&= - \Omega_n \cdot \mathbb{G}_n h\nabla \ell_{\theta_n} - \Omega_n \cdot \sqrt{n}(P[h\nabla \ell_{\theta_n}] - P[h\nabla \ell_{\theta_0}]) - \sqrt{n}(\Omega_n - \Omega) \cdot P[h\nabla \ell_{\theta_0}] \nonumber \\
	&= - \Omega_n \cdot \mathbb{G}_n h\nabla \ell_{\theta_n} - \Omega_n \cdot \int_0^1 \nabla^2 J_h(\theta') dt \cdot \sqrt{n}(\theta_n - \theta_0) - \sqrt{n}(\Omega_n - \Omega) \cdot \nabla J_h(\theta_0).
\end{align*}
We claim that $\Omega_n = \Omega + o_p(1)$ and $\int_0^1 \nabla^2 J_h(\theta') dt = \nabla^2 J_h(\theta_0) + o_p(1)$, and then
\begin{align}
	& \sqrt{n}(\nabla \theta_n[h]-\nabla \theta_0[h]) \nonumber \\
	& = - (\Omega + o_p(1)) \cdot \underbrace{\mathbb{G}_n h\nabla \ell_{\theta_n}}_{\mathrm{(I)}} - (\Omega \cdot \nabla^2 J_h(\theta_0) + o_p(1)) \cdot \underbrace{\sqrt{n}(\theta_n - \theta_0)}_{\mathrm{(II)}} - \underbrace{\sqrt{n}(\Omega_n - \Omega) \cdot \nabla J_h(\theta_0)}_{\mathrm{(III)}} \label{eqn:if-uniform-clt-mid-1}
\end{align}
In the next steps, we establish the preceding claims and analyze terms (I), (II) and (III) separately.

\paragraph{Step I: Uniform consistency of $\Omega_n$ and $\int_0^1 \nabla^2 J_h(\theta') dt$.} We establish this claim that we used without proof. By Assumption~\ref{asmp:if-uniform-clt}, we know $\mc{J}_r^q$ and $\mc{H}_b^p \cdot \mc{J}_r^q$ are Glivenko-Cantelli. Thus
\begin{align*}
	\|\Omega_n^{-1} - \Omega^{-1} \| & \leq \|P_n [\nabla^2 \loss_{\theta_n}] -   P [\nabla^2 \loss_{\theta_n}] \| + \|P [\nabla^2 \loss_{\theta_n}] - P [\nabla^2 \loss_{\theta_0}] \| \nonumber \\
	& \leq \|P_n - P\|_{\mc{J}_r^q} + \|\nabla^2 L(\theta_n) - \nabla^2 L(\theta_0)\| = o_p(1),
\end{align*}
where in the last bound we use $\theta_n \cp \theta_0$ and that $\nabla^2 L(\theta)$ is continuous at $\theta_0$. Hence $\Omega_n^{-1} \cp \Omega^{-1}$ and by the continuous mapping theorem, we establish $\Omega_n = \Omega + o_p(1)$. $\int_0^1 \nabla^2 J_h(\theta') dt = \nabla^2 J_h(\theta_0) + o_p(1)$ follows from the consistency of $\theta_n$ and continuity of $\nabla^2 J_h(\theta)$ at $\theta_0$, uniformly over $h \in \mc{H}_b^p$.

\paragraph{Step II: Asymptotic expansion for (I), (II) and (III).}
We computed the asymptotic expansions for (I) and (II) in the proof of Lemma~\ref{lem:simple-null-test} (cf.~Appendix~\ref{proof:simple-null-test}), namely
\begin{align} \label{eqn:if-uniform-clt-mid-2}
	\mathrm{(I)} = \mathbb{G}_n h \nabla \loss_{\theta_0} + o_p(1), \qquad \mathrm{(II)} = - \Omega \cdot \mathbb{G}_n \nabla \loss_{\theta_0} + o_p(1).
\end{align}
For (III), it holds
\begin{align*}
	\mathrm{(III)} & = - \Omega_n \cdot \sqrt{n} (\Omega_n^{-1} - \Omega^{-1}) \cdot \Omega \nabla J_h(\theta_0) \\
	& = - (\Omega + o_p(1)) \cdot \sqrt{n}(P_n \nabla^2 \loss_{\theta_n} - P \nabla^2 \loss_{\theta_0}) \cdot \Omega \nabla J_h(\theta_0) \\
	& = - (\Omega + o_p(1)) \cdot \left\{\mathbb{G}_n \nabla^2 \loss_{\theta_n} + \sqrt{n}(P \nabla^2 \loss_{\theta_n} - P \nabla^2 \loss_{\theta_0})  \right\} \cdot \Omega \nabla J_h(\theta_0) \\
	& = - (\Omega + o_p(1)) \cdot \left\{\mathbb{G}_n \nabla^2 \loss_{\theta_n} + \left( \int_0^1 \nabla^3 L(\theta') dt \right)[\sqrt{n}(\theta_n - \theta_0)]  \right\} \cdot \Omega \nabla J_h(\theta_0).
\end{align*}
By $\Ltwospace$-seminorm continuity of $\nabla^2 \loss_\theta$ at $\theta_0$ and~\cite[Thm.~3.7.31]{GineNi21}, $\mathbb{G}_n \nabla^2 \loss_{\theta_n}  = \mathbb{G}_n \nabla^2 \loss_{\theta_0}  + o_p(1)$. On the other hand, by $C^3$-smoothness of $L(\theta)$ at $\theta_0$ and Eq.~\eqref{eqn:if-uniform-clt-mid-2}, we have
\begin{align*}
	&\left( \int_0^1 \nabla^3 L(\theta') dt \right)[\sqrt{n}(\theta_n - \theta_0)] \cdot \Omega \nabla J_h(\theta_0) \nonumber \\
	& \stackrel{\mathrm{(i)}}{=}  \left( \int_0^1 \nabla^3 L(\theta') dt \right)[\Omega \nabla J_h(\theta_0)] \cdot \sqrt{n}(\theta_n - \theta_0) \nonumber \\
	& = -(\nabla^3 L(\theta_0) + o_p(1))[\Omega \nabla J_h(\theta_0)] \cdot \prn{ \Omega \cdot \mathbb{G}_n \nabla \loss_{\theta_0} + o_p(1)},
\end{align*}
and in (i) we use symmetry of the tensor $\nabla^3 L(\theta')$. Substituting into (III) yields
\begin{align} \label{eqn:if-uniform-clt-mid-3}
	\mathrm{(III)} & = - \Omega  \cdot \mathbb{G}_n \nabla^2 \loss_{\theta_0} \cdot \Omega \nabla J_h(\theta_0) + \Omega \nabla^3 L(\theta_0)[\Omega \nabla J_h(\theta_0)]\Omega \cdot  \mathbb{G}_n \nabla \loss_{\theta_0} + o_p(1) \nonumber \\
	& =  - \Omega  \cdot \mathbb{G}_n \nabla^2 \loss_{\theta_0} \cdot V[h] + \Omega \nabla^3 L(\theta_0)[V[h]] \Omega \cdot  \mathbb{G}_n \nabla \loss_{\theta_0} + o_p(1)
\end{align}

\paragraph{Step III: Combining the pieces.} We can then take Eqs.~\eqref{eqn:if-uniform-clt-mid-2} and \eqref{eqn:if-uniform-clt-mid-3} into Eq.~\eqref{eqn:if-uniform-clt-mid-1},
\begin{align*}
	& \sqrt{n}(\nabla \theta_n[h]-\nabla \theta_0[h]) \nonumber \\
	& = - \Omega \cdot \mathbb{G}_n h\nabla \ell_{\theta_0} + \Omega \nabla^2 J_h(\theta_0) \Omega \cdot \mathbb{G}_n \nabla \loss_{\theta_0}  + \Omega  \cdot \mathbb{G}_n \nabla^2 \loss_{\theta_0} V[h] \nonumber \\
	& \qquad  - \Omega \nabla^3 L(\theta_0)[V[h]]\Omega \cdot  \mathbb{G}_n \nabla \loss_{\theta_0} + o_p(1) \nonumber \\
	& =  \begin{bmatrix}
		\nabla^2 L(\theta_0)^{-1} \\
		-\nabla^2 L(\theta_0)^{-1} \\
		W[h] \\
	\end{bmatrix}^\top \cdot \mathbb{G}_n  \left\{\begin{bmatrix}
		\nabla^2 \loss_{\theta_0}  V[h] \\
		h \nabla \loss_{\theta_0} \\
		\nabla \loss_{\theta_0}
	\end{bmatrix} \right\} + o_p(1).
\end{align*}
The proof is complete.

%% file: proof-examples.tex
\section{Proofs for function class examples}

\subsection{Proof of Lemma~\ref{lem:GC-product}} \label{proof:GC-product}

To prove the first part, assume $\mc{A}$ has an $\Lone$ envelope function $F(z)$, and clearly $\mc{A}\cdot \mc{B} = \{h = fg \mid f \in \mc{A}, g \in \mc{B}\}$ has an $\Lone$ envelope function $H(z) := MF(z)$, and the uniform covering number for $\mc{A} \cdot \mc{B}$
\begin{align*}
	\sup_Q N(\epsilon \|H\|_{L^1(Q)}, \mc{A} \cdot \mc{B}, \|\cdot\|_{L^1(Q)}) \leq |\mc{B}| \sup_Q N(\epsilon \|F\|_{L^1(Q)}, \mc{A}, \|\cdot\|_{L^1(Q)}) < \infty,
\end{align*}
implying $\mc{A} \cdot \mc{B}$ is also Glivenko-Cantelli.

For the second part, we apply \cite[Lemma~2.10.14]{VanDerVaartWe96} which establishes GC properties in probability for $\mc{A}^2, \mc{B}^2$ and $(\mc{A} + \mc{B})^2$. Hence, combining
\begin{align*}
	|P_n fg - Pfg| \leq \frac{1}{2} (|P_n(f+g)^2 - P(f+g)^2| + |P_nf^2 - Pf^2| + |P_n g^2 - Pg^2|),
\end{align*}
we have
\begin{align*}
	\|P_n - P\|_{\mc{A} \cdot \mc{B}} \leq \frac{1}{2} (\|P_n - P\|_{(\mc{A} + \mc{B})^2} + \|P_n - P\|_{\mc{A}^2} + \|P_n - P\|_{\mc{B}^2}) \cp 0.
\end{align*}

\subsection{Proof of Lemma~\ref{lem:Donsker-product}} \label{proof:Donsker-product}

For the first condition, we refer to~\cite[Example~2.10.10]{VanDerVaartWe96} and use the preservation of the Donsker property under finite unions. The second condition is a direct consequence of the preservation of the Donsker property under Lipschitz transformations~\cite[Thm.~2.10.6]{VanDerVaartWe96}, since $(x,y) \mapsto xy$ is Lipschitz in $[-M, M]^2$.

Finally the last condition is in~\cite[Example~2.10.23]{VanDerVaartWe96}.

\subsection{Proof of Lemma~\ref{lem:subgradient-donsker}}
\label{proof:subgradient-donsker}

We construct an
appropriate bracketing of the class for each of the dimensions $\nabla \loss_\theta(z)
= [\nabla \loss_\theta^{(1)}(z) ~ \dots ~ \nabla \loss_\theta^{(d)}(z)]^\top$ separately. Consider
the first coordinate $\nabla \loss_\theta^{(1)}(z)$ of $\nabla \loss_\theta(z)$. Take $\smoothfunc$
as in Assumption~\ref{asmp:uniform-smoothness} and define its
inverse
\begin{equation*}
	\smoothfunc^{-1}(\epsilon) \defeq \sup \{
	\delta \mid \smoothfunc(\delta) \leq \epsilon\}
	= C^{-\frac{1}{\alpha}} \epsilon^\frac{1}{\alpha}
\end{equation*}
Let $\epsilon > 0$, set $\delta = \smoothfunc^{-1}(\epsilon/2)$, and
let $\{\theta_1, \dots, \theta_N\}$
be a minimal $\delta$-cover
of the (compact convex) set $\Theta = B_r(\theta_0)$, where
a standard volume argument shows that we may take
\begin{equation*}
	N \leq \max\{1,(4r/\delta)^d\},
\end{equation*}
and we have $N = 1$ whenever $\epsilon \ge
2\smoothfunc(4r)$.

For each point $\theta_i$, we construct lower and upper functions
\begin{equation*}
	l_{\theta_i}(z) \defeq
	\inf_{\norm{\theta' - \theta_i} \le \delta}
	\nabla \loss_{\theta'}^{(1)}(z)
	~~~ \mbox{and} ~~~
	u_{\theta_i}(z) \defeq \sup_{\norm{\theta' - \theta_i} \le \delta}
	\nabla \loss_{\theta'}^{(1)}(z),
\end{equation*}
where implicitly the infimum is over $\theta' \in B_r(\theta_0)$. Recall that where $\loss_\theta(z)$ is not differentiable in $\theta$, we assign
 $$\nabla \loss_{\theta}^{(1)}(z) \in \big[\liminf_{\theta' \to \theta} \nabla \loss_{\theta'}^{(1)}(z), \limsup_{\theta' \to \theta} \nabla \loss_{\theta'}^{(1)}(z)\big].$$  It is evident
that $\{[l_{\theta_i}, u_{\theta_i}] \mid 1 \leq i \leq N\}$ form a
bracketing of $\mc{G}_r^{q,(1)} \defeq \{\nabla \loss_{\theta}^{(1)} \mid \nabla \loss_{\theta} \in \mc{G}_r^q\}$.
We can bound the $L^{q'}(P)$ difference in elements of the bracketing by applying Assumption~\ref{asmp:uniform-smoothness} at $\theta_i$
\begin{equation*}
	\norm{u_{\theta_i}-l_{\theta_i}}_{L^{q'}(P)}
	\leq 2\smoothfunc(\delta) = \epsilon.
\end{equation*}
In particular,
we obtain the following bound on the bracketing entropy of
the first coordinate $\mc{G}_1$:
\begin{align*}
	J_{[\, ]} (\mc{G}_r^{q,(1)} , \|\cdot\|_{L^{q'}(P)}) & \defeq
	\int_0^\infty \sqrt{\log N_{[\, ]}(\epsilon, \mc{G}_r^{q,(1)}, \|\cdot\|_{L^{q'}(P)})}
	d\epsilon \nonumber \\
	& \leq \int_0^{2\smoothfunc(4r)}
		\sqrt{d\log\frac{4r}{\smoothfunc^{-1}(\epsilon/2)}}\,d\epsilon \\
	& = \sqrt{\frac{d}{\alpha}}\int_0^{2\smoothfunc(4r)}
		\sqrt{\log\frac{2\smoothfunc(4r)}{\epsilon}}\,d\epsilon < \infty.
\end{align*}

Repeating this argument for each individual coordinate $j = 1, 2, \ldots, d$
of the vectors in $\mc{G}_r^q$ gives the lemma.

\subsection{Proof of Lemma~\ref{lem:two-norms-smooth}}

\label{proof:two-norms-smooth}

Fix $\theta \in B_r(\theta_0)$ and $0 < \delta \le 1$. Without loss of generality
by recentering our entire argument with $\theta$, we may assume $\theta = 0$.
Define the set $V = \{z \mid \ltwo{z} \le 2 \sqrt{\delta}\}$.
Then for $z \in V$ and any $\theta'$, we have
\begin{equation*}
	\ltwo{\nabla \loss_{\theta'}(z) - \nabla \loss_0(z)} \le 2,
\end{equation*}
while if $z \in V^c$ so that $\norm{z} > 2 \sqrt{\delta}$,
then for all $\theta'$ satisfying $\norm{\theta'} \le \delta$ we have
$\norm{\theta' - z} \ge \norm{z} - \norm{\theta'} > \sqrt{\delta}$ and
\begin{align*}
	\nabla \loss_{\theta'}(z) - \nabla \loss_0 (z)
	& = \frac{\theta' - z}{\norm{\theta' - z}}
	+ \frac{z}{\norm{z}}
	= \frac{\norm{\theta' - z} - \norm{z}}{\norm{\theta' - z}} \cdot \frac{z}{\norm{z}}
	+ \frac{\theta'}{\norm{\theta' - z}}.
\end{align*}
An application of the triangle inequality gives
\begin{equation*}
	\ltwo{\nabla \loss_{\theta'}(z) - \nabla \loss_0(z)}
	\le 2 \frac{\norm{\theta'}}{\norm{\theta' - z}}
	\le 2 \sqrt{\delta}.
\end{equation*}
Letting $f$ denote the density of $Z$,
we thus see that for $\delta \le 1$ and any $\theta$, we have
\begin{align*}
	P\left[\sup_{\norm{\theta' - \theta} \le \delta}
	\norm{\nabla \loss_{\theta'}(Z) - \nabla \loss_{\theta}(Z)}^{q'}\right]
	& \le 2^{q'} P(\norm{\theta - Z} \le 2 \sqrt{\delta})
	+ 2^{q'} \delta^{q'/2} P(\norm{\theta - Z} \ge 2 \sqrt{\delta}) \\
	& \le 2^{q'} \linf{f}\operatorname{vol}(B_{2\sqrt{\delta}}(0))
	+ 4^{q'} \delta^{q'/2},
\end{align*}
as desired.

\subsection{Proof of Lemma~\ref{lemma:piecewise-linear}}
\label{sec:proof-piecewise-linear}

Fix $\delta > 0$, $z \in \mc{Z}$, and
let $a \in A(\theta, z) = \argmax_a \{\phi_a(z)^\top \theta + h_a(z)\}$.  Then the
quantity
\begin{align*}
	& \sup_{\norm{\theta' - \theta} \le \delta}
	\norm{\nabla \loss_{\theta'}(z) - \nabla \loss_\theta (z)} \nonumber \\
	& \le \begin{cases} 0 & \mbox{if}~
		\phi_a(z)^\top \theta' + h_a(z) > \phi_{a'}(z)^\top \theta' + h_{a'}(z)
		~ \mbox{for all } a'\ne a,\ \norm{\theta' - \theta} \le \delta \\
		2 \lipobj(z) & \mbox{always}.
	\end{cases}
\end{align*}
For the first condition to hold (so that the difference in subgradients
is 0), it is certainly sufficient that
\begin{equation*}
	(\phi_a(z) - \phi_{a'}(z))^\top \theta + h_a(z) - h_{a'}(z)
	> \norm{\phi_a(z)-\phi_{a'}(z)} \delta
\end{equation*}
for all $a' \in A$ with $a' \neq a$, and for this in turn it is
sufficient that
\begin{equation*}
	\left|(\phi_a(z) - \phi_{a'}(z))^\top \theta + h_a(z) - h_{a'}(z)\right|
	> 2\lipobj(z) \delta
\end{equation*}
for all pairs $a \neq a'$.

Fixing $\theta$, define the shorthand $V_a(z)
= \phi_a(z)^\top \theta + h_a(z)$. Then
as $A$ is finite, we obtain for any $\gamma > 0$
\begin{align*}
	\lefteqn{P\left[\sup_{\norm{\theta' - \theta} \le \delta}
		\norm{\nabla \loss_{\theta'}(Z) - \nabla \loss_\theta(Z)}^{q'}\right]} \\
	& \le
	P\left[2^{q'} \lipobj^{q'}(Z)
	\ind\{\mbox{exists~} a \neq a'
		~ \mbox{s.t.} ~
		|V_a(Z) - V_{a'}(Z)| \le 2\lipobj(Z) \delta\} \right] \\
	& \stackrel{\rm{(i)}}{\le}
	2^{q'} P[\lipobj^{q' + \gamma}(Z)]^\frac{q'}{q' + \gamma}
	\P\left(\mbox{exists~} a \neq a'
	~ \mbox{s.t.} ~
	|V_a(Z) - V_{a'}(Z)| \le 2\lipobj(Z) \delta \right)^\frac{\gamma}{q' + \gamma} \\
	& \le 2^{q'} P[\lipobj^{q' + \gamma}(Z)]^\frac{q'}{q' + \gamma}
	\binom{\card(A)}{2}^\frac{\gamma}{q' + \gamma}
	O\left(\delta^\frac{\beta \gamma}{q' + \gamma}\right),
\end{align*}
where (i) uses H\"{o}lder's inequality and the last line uses~\eqref{eqn:piecewise-linear-uniqueness} at $2\delta$. Taking $q'$-th roots gives the $L^{q'}$-H\"{o}lder continuity as desired.